\documentclass[11pt,reqno]{amsart}
\usepackage[letterpaper,margin=27mm,top=25mm,bottom=25mm]{geometry}
\usepackage{amsmath,amssymb,mathtools}
\usepackage{xpatch}
\usepackage[hidelinks]{hyperref}
\hypersetup{
  pdftitle={Sharp Upper Bounds and Critical Thresholds for the Measure of the Nodal Sets of Robin Eigenfunctions},
  pdfauthor={Hairong Liu, Long Tian, Xiaoping Yang}
}
\newtheorem{theorem}{Theorem}[section]
\newtheorem{proposition}{Proposition}[section]
\newtheorem{lemma}[proposition]{Lemma}

\theoremstyle{remark}\newtheorem{remark}[proposition]{Remark}
\xpatchcmd{\proof}{\itshape}{\bfseries\boldmath}{}%
  {\PackageError{robin}{Could not set the proof heading font}{}}
\newcommand{\proofstep}[2]{\noindent\textit{\bfseries\boldmath Step #1. #2.}}
\numberwithin{equation}{section}
\newcommand{\Sphere}{\mathbb S}
\newcommand{\supp}{\operatorname{supp}}
\newcommand{\calN}{\mathcal N}
\newcommand{\R}{\mathbb R}
\newcommand{\HH}{\mathcal H}
\newcommand{\diver}{\operatorname{div}}

\newcommand{\dist}{\operatorname{dist}}
\newcommand{\re}{\operatorname{Re}}
\newcommand{\D}{\mathcal D}

\newcommand{\T}{\mathcal T}
\newcommand{\calS}{\mathcal S}
\newcommand{\calP}{\mathcal P}
\newcommand{\calL}{\mathcal L}
\newcommand{\eps}{\varepsilon}
\newcommand{\tr}{\operatorname{tr}}
\newcommand{\dd}{\,d}
\newcommand{\Gr}{\mathcal G}
\newcommand{\Rz}{\mathcal R}
\newcommand{\J}{\mathcal J}
\title[Measure of the Nodal Sets of Robin Eigenfunctions]{Sharp Upper Bounds and Critical Thresholds for the\\ Measure of the Nodal Sets of Robin Eigenfunctions}
\author{Hairong Liu}
\address{School of Mathematics and Statistics, Nanjing University of Science and Technology, Nanjing 210094, P.R. China}
\email{hrliu@njust.edu.cn}
\author{Long Tian}
\address{School of Mathematics and Statistics, Nanjing University of Science and Technology, Nanjing 210094, P.R. China}
\email{tianlong19850812@163.com}
\author{Xiaoping Yang}
\address{School of Mathematics, Nanjing University, Nanjing 210093, P.R. China}
\email{xpyang@nju.edu.cn}
\subjclass[2020]{35B05, 35J25, 35P05}

\keywords{Robin eigenfunctions, nodal sets, boundary Carleman estimates, sign-changing Robin functions}
\date{}
\begin{document}
\begin{abstract}
We estimate the measure of the nodal sets of real eigenfunctions $u$ satisfying
\begin{equation*}
 \begin{cases}
  -\Delta u=\lambda u & \text{in }\Omega,\\
  \partial_\nu u+\mu(x)u=0 & \text{on }\partial\Omega,
 \end{cases}
\end{equation*}
where $\Omega\subset\R^n$, $n\ge3$, is a bounded connected $C^{1,1}$ domain,
$\nu$ is the outward unit normal, and the Robin function $\mu$ may change sign.
The integrability of the negative part $\mu_-$ determines three regimes
for the measure of the nodal sets. The critical exponent is $p=n-1$, as predicted by
scaling and the Sobolev trace embedding.

In the subcritical range $n-1<p\le\infty$, we bound the measure of the nodal sets in terms of $|\lambda|$ and $\|\mu_-\|_{L^p(\partial\Omega)}$.
For each fixed eigenvalue, the exponent of this norm is optimal.
At the critical exponent $p=n-1$, we identify a sharp threshold $M_n$ for $\|\mu_-\|_{L^{n-1}(\partial\Omega)}$ below which the measure of the nodal sets is uniformly bounded for all eigenvalues $\lambda<0$.
At the threshold, the measure of the nodal sets can tend to infinity as $\lambda\to-\infty$ even for smooth $\mu<0$.
For fixed $\lambda$, however, a bound on $\|\mu\|_{L^{n-1}(\partial\Omega)}$ suffices to control the measure of the nodal sets.
In the supercritical range $1\le p<n-1$, the measure of the nodal sets can tend to infinity
at any prescribed real eigenvalue even as smooth strictly negative Robin
functions converge to zero in $L^p(\partial\Omega)$.
In particular, we obtain the sharp uniform bound of order $\sqrt{\lambda}$ for every nonnegative $\mu\in L^1(\partial\Omega)$.
For Steklov eigenfunctions with eigenvalue $\sigma$, we establish the sharp linear upper bound
$C_{\Omega,n}\sigma$ for the interior nodal measure, as conjectured by 
Girouard and Polterovich \cite[Open Problem~11(i)]{GP17}.
\end{abstract}
\maketitle

\section{Introduction and main results}\label{sec:intro}
Let $\Omega\subset\R^n$, $n\ge3$, be a bounded connected $C^{1,1}$ domain. We consider real eigenfunctions $u\not\equiv0$ of
\begin{equation}\label{eq:model}
 \begin{cases}
  -\Delta u=\lambda u & \text{in }\Omega,\\
  \partial_\nu u+\mu(x)u=0 & \text{on }\partial\Omega,
 \end{cases}
\end{equation}
where $\nu$ is the outward unit normal and the real-valued Robin function $\mu$ may change sign.

In diffusion problems, a sign-changing Robin function can arise when one linearizes a nonlinear boundary flux.
The boundary is partially absorbing where $\mu>0$~\cite{Grebenkov} and supplies energy where $\mu<0$.
Negative eigenvalues correspond to exponentially growing modes.

For bounded $\mu$, Daners~\cite{Daners} proved that the first eigenvalue is simple and has a positive eigenfunction, and Nittka~\cite{Nittka} established H\"older continuity of all eigenfunctions up to the boundary.
Li and Wang~\cite{LW}
proved quantitative unique continuation at the boundary of $C^{1,1}$ domains for Lipschitz Robin functions $\mu$ of arbitrary sign.
Li~\cite{Li} showed that every eigenfunction is H\"older continuous on $\overline\Omega$ and that its boundary zero set has Hausdorff dimension at most $n-2$, provided that $\mu\in L^p(\partial\Omega)$ for some $p>n-1$.

For a real function or number $f$, let $f_\pm=\max\{\pm f,0\}$. 
We set $\|f\|_{p;E}=\|f\|_{L^p(E)}$ and omit $E$ when the domain of integration is clear. 
For $\mu_+\in L^1(\partial\Omega)$ and $\mu_-\in L^{n-1}(\partial\Omega)$, we set
\begin{equation*}
 \mathcal V=\{w\in H^1(\Omega):\left.w\right|_{\partial\Omega}\in L^2(\partial\Omega,\mu_+\,dS)\}.
\end{equation*}
A function $u\in\mathcal V$ is a weak solution of \eqref{eq:model} if
\begin{equation}\label{eq:weakform}
 \int_\Omega\nabla u\cdot\nabla\varphi+\int_{\partial\Omega}\mu u\varphi
 =\lambda\int_\Omega u\varphi\qquad(\varphi\in\mathcal V).
\end{equation}
The form in \eqref{eq:weakform} is closed and bounded below on $\mathcal V$, and the associated Robin operator has compact resolvent.
If $\mu\in L^{n-1}(\partial\Omega)$, then $\mathcal V=H^1(\Omega)$.
For $1\le p<n-1$, we consider classical solutions $u\in C^\infty(\overline\Omega)$ of \eqref{eq:model}.

For each solution $u$ of \eqref{eq:model}, we call
\begin{equation*}
 Z(u)=\{x\in\Omega:u(x)=0\}
\end{equation*}
its interior nodal set.
We investigate how upper bounds for the nodal measure depend on the eigenvalue $\lambda$ and the Robin function $\mu$.

Several authors have studied the nodal measure of solutions to \eqref{eq:model} when $\mu$ is a nonnegative constant.
For $\mu=0$, Fazliani~\cite{Faz} and Chen and Yang~\cite{CY} proved the sharp upper bound of order $\sqrt{\lambda}$ for the nodal measure on $C^{1,1}$ domains.
For a positive constant $\mu$, Zhu~\cite{Zhu} obtained the bounds $C(\sqrt\lambda+\mu)$ on analytic domains and $C(\sqrt\lambda+\mu)^{\beta(n)}$, $\beta(n)>1$, on smooth domains in the large-parameter regime.
Liu, Tian and Yang~\cite{LTY24} proved a bound $C_{\Omega,n}\sqrt\lambda$ on analytic domains for sufficiently large $\lambda$.
We proved the sharp bound $C_{\Omega,n}\sqrt\lambda$ on $C^{1,1}$ domains uniformly for all constants $\mu>0$~\cite{LTY}.

For $\sigma>0$, the choices $\lambda=0$ and $\mu\equiv-\sigma$ in \eqref{eq:model} yield the Steklov eigenvalue problem
\begin{equation}\label{eq:steklov}
 \begin{cases}
  \Delta u=0 & \text{in }\Omega,\\
  \partial_\nu u=\sigma u & \text{on }\partial\Omega.
 \end{cases}
\end{equation}
Girouard and Polterovich~\cite[Open Problem~11(i)]{GP17} asked whether the bounds 
$$c\sigma\le\HH^{n-1}(Z(u))\le C\sigma$$ 
hold on compact Riemannian manifolds with boundary (see also~\cite[Open Question~10.7]{CGGS24}).
For real-analytic metrics and boundaries, Polterovich, Sher and Toth~\cite{PST19} proved both bounds on surfaces, and Zhu~\cite{ZhuSteklov} established the upper bound in all dimensions.
On smooth surfaces, Xie and Zhang~\cite{XZ26} improved Zhu's upper bound~\cite{Zhu16} from $C\sigma^{3/2}$ to $C\sigma$ and showed that the linear lower bound can fail.
On smooth compact manifolds with boundary, Georgiev and Roy-Fortin~\cite{GRF} obtained the polynomial upper bound $C\sigma^{\alpha(n)}$.
On bounded $C^2$ domains in $\R^n$, Decio~\cite{Decio} proved
\begin{equation*}
 \HH^{n-1}(Z(u))\le C_\Omega\sigma\log(\sigma+e).
\end{equation*}
For nodal sets of harmonic functions, Laplace eigenfunctions and solutions of more general second-order elliptic equations, see~\cite{Han07,Lin}, \cite{CM,Dong,DF88,Logunov,LogunovLower,LMNN} and~\cite{Gallegos,HL94,HardtSimon}, respectively.

%For a negative constant the harmonic polynomials $\operatorname{Re}(x_1+i x_2)^m$ in the unit ball satisfy \eqref{eq:model} with $\lambda=0$, $\mu=-m$ and have $m$ nodal hyperplanes. For a variable coefficient an additional issue is concentration. Under $x=z+ry$ the coefficient becomes $g(y)=r\mu(z+ry)$. For finite $p$,
%\begin{equation}\label{eq:scale-intro}
% \int_{B_1\cap\partial((\Omega-z)/r)} |g|^p\,dS_y
% =r^{p-n+1}\int_{B_r(z)\cap\partial\Omega}|\mu|^p\,dS_x .
%\end{equation}
%The three results below distinguish the three signs of this scaling exponent.

\vspace{3mm}

Less is known about the nodal measure when the Robin function $\mu$ may change sign.
We establish sharp upper bounds with optimal dependence on $\|\mu_-\|_{L^p(\partial\Omega)}$ for $p>n-1$, uniformly in $\mu_+\in L^1(\partial\Omega)$.
At $p=n-1$, we determine the sharp universal threshold for a uniform bound over all negative eigenvalues and show that the bound can fail at the threshold.
For any prescribed $\lambda\in\R$, we construct smooth strictly negative Robin functions $\mu_m$ and corresponding eigenfunctions $u_m$ with eigenvalue $\lambda$ such that $\mu_m\to0$ in $L^p$ for every $1\le p<n-1$, while the measure of the nodal set of $u_m$ tends to infinity.

\filbreak
\begin{theorem}[Subcritical range]\label{th:multi}
Suppose $\mu_+\in L^1(\partial\Omega)$ and $\mu_-\in L^p(\partial\Omega)$ with $n-1<p\le\infty$. 
Every real eigenfunction of \eqref{eq:model} satisfies
\begin{equation}\label{eq:target}
 \HH^{n-1}(Z(u))\le C_{\Omega,n,p}
 \left(\sqrt{\lambda_+}+\sqrt{\lambda_-}+\|\mu_-\|_{L^p(\partial\Omega)}^{\gamma_p}\right),
\end{equation}
 where
 \begin{equation*}
 \gamma_p=
 \begin{cases}
 p/(p-n+2),&p<\infty,\\
 1,&p=\infty .
 \end{cases}
\end{equation*}
The exponent $1/2$ of $\lambda_+$ is optimal, and the exponent $\gamma_p$ of $\|\mu_-\|_p$ is optimal for every fixed $\lambda\in\R$. When $p=\infty$, we may omit $\sqrt{\lambda_-}$ from \eqref{eq:target}.
\end{theorem}

\begin{remark}
For the Steklov problem~\eqref{eq:steklov}, Theorem~\ref{th:multi} with $p=\infty$, $\lambda=0$, and $\mu\equiv-\sigma$ gives
\begin{equation*}
 \HH^{n-1}(Z(u))\le C_{\Omega,n}\sigma.
\end{equation*}
On bounded $C^{1,1}$ domains in $\R^n$, $n\ge3$, this removes the logarithmic factor in Decio's estimate~\cite{Decio} and proves the sharp upper bound conjectured by Girouard and Polterovich~\cite[Open Problem~11(i)]{GP17} (see also~\cite[Open Question~10.7, (10.3)]{CGGS24}).
\end{remark}

\begin{remark}
If $\mu(x)\in L^1(\partial\Omega)$ is nonnegative, then Theorem~\ref{th:multi} yields
\begin{equation*}
 \HH^{n-1}(Z(u))\le C_{\Omega,n}\sqrt{\lambda}.
\end{equation*}
This bound is uniform in $\mu$. The exponent $\frac{1}{2}$ is optimal, as it is for positive constant Robin functions~\cite{LTY}.
\end{remark}

\begin{theorem}[Critical exponent]\label{main}
Fix $M\ge0$ and define
\begin{equation}\label{radius}
 M_n=\frac{n-2}{2}\big(2|\Sphere^{n-1}|\big)^{\frac{1}{n-1}}.
\end{equation}

\noindent\textup{\bfseries (i) Uniform estimate below the threshold.}
Suppose $M<M_n$, $\mu_+\in L^1(\partial\Omega)$ and $\|\mu_-\|_{L^{n-1}(\partial\Omega)}\le M$.
Then every real eigenfunction of \eqref{eq:model} satisfies
\begin{equation}\label{below}
 \HH^{n-1}(Z(u))\le C_{\Omega,n}\sqrt{\lambda_+}+C_{\Omega,n,M}.
\end{equation}

\noindent\textup{\bfseries (ii) Failure of the uniform estimate above the threshold.}
If $M>M_n$, there exists a fixed round annulus $\Omega\subset\R^n$ such that for every sufficiently large $k$
there is a smooth Robin function $\mu_k<0$ on $\partial\Omega$ admitting a real eigenpair $(-k^2,u_k)$ with
\begin{equation}\label{eq:critical-sharp}
 \|\mu_k\|_{L^{n-1}(\partial\Omega)}\le M,\qquad
 \HH^{n-1}(Z(u_k))\ge c_n k^{2/3}\longrightarrow\infty
 \qquad(k\to\infty),
\end{equation}
where $c_n>0$ depends only on $n$.

\noindent\textup{\bfseries (iii) Failure of the uniform estimate at the threshold.}
If $M=M_n$, there exist a fixed smooth bounded connected domain $\Omega\subset\R^n$,
a compact set $K\Subset\Omega$ and $c_n>0$ such that for arbitrarily large $k$
there is a smooth Robin function $\mu_k<0$ on $\partial\Omega$ admitting a real eigenpair
$(-k^2,u_k)$ with
\begin{equation*}
 \|\mu_k\|_{L^{n-1}(\partial\Omega)}=M_n,\qquad
 \HH^{n-1}(Z(u_k)\cap K)\ge c_n k^{2/3}.
\end{equation*}
For $n\ge4$, the conclusion holds on a fixed round annulus for every sufficiently large $k$.
For $n=3$, it holds on a fixed smoothly deformed annulus along a sequence $k_j\to\infty$.
\end{theorem}

\begin{theorem}[Supercritical range]\label{th:small}
Let $B=B_1(0)\subset\R^n$ and fix $\lambda\in\R$.
There exists a sequence of smooth strictly negative Robin functions $\mu_m$ on $\partial B$ and corresponding real eigenfunctions $u_m\in C^\infty(\overline B)$ with eigenvalue $\lambda$, indexed by all sufficiently large integers $m$, such that, as $m\to\infty$,
\begin{align}
 \|\mu_m\|_{L^p(\partial B)}&\longrightarrow 0
    &&\text{for every }1\le p<n-1,\label{eq:vanishing}\\
 \HH^{n-1}(Z(u_m)\cap B_r(0))&=m\omega_{n-1}r^{n-1}\longrightarrow\infty
    &&\text{for every fixed }0<r\le1.\label{eq:divergence}
\end{align}
Here $\omega_{n-1}$ is the volume of the unit ball in $\R^{n-1}$.
\end{theorem}

% Organization of the paper
In Section~\ref{sec:carleman}, we prove two boundary Carleman estimates for signed Robin coefficients.
The variable-scale estimate controls growth for $p=\infty$ and, away from concentration points, for $p=n-1$.
The annular estimate accounts for concentrations of $\mu_-$ when $n-1<p<\infty$.
In Section~\ref{sec:proof1}, we use Carleman estimates to derive three-ball inequalities for $p>n-1$ and hence control the doubling index at boundary centers.
We then combine these bounds with the subdivision argument of~\cite{LTY,LMNN} to prove Theorem~\ref{th:multi}.
In Section~\ref{sec:proof2}, we prove Theorem~\ref{main}\textup{(i)} by combining a blow-up argument, the variable-scale Carleman estimate and the sharp trace inequality applied separately to $u_+$ and $u_-$.
In Section~\ref{sec:annulus}, we prove Theorem~\ref{main}\textup{(ii) and (iii)}.
For $M>M_n$, we use a fixed round annulus. To attain $\|\mu_k\|_{n-1}=M_n$, we keep the same annulus for $n\ge4$ and smoothly deform its inner boundary for $n=3$.
In Section~\ref{sec:proof3}, we prove Theorem~\ref{th:small} by constructing eigenfunctions on the unit ball whose nodal sets have arbitrarily large measure at any prescribed $\lambda\in\R$.

\section{Carleman estimates}\label{sec:carleman}\label{sec:choice}
In this section, we prove two boundary Carleman estimates for the Robin problem.

For $z\in\overline\Omega$ and $r>0$, set $G=(\Omega-z)/r$, $U(x)=u(z+rx)$ for $x\in G$, and $g(x)=r\mu(z+rx)$ for $x\in\partial G$.
Then $\partial_\nu U+gU=0$ on $\Gamma=\mathcal O\cap\partial G$, where $\mathcal O$ is a ball or annulus. We use a larger set $\mathcal U$ for cutoffs. Let $B_r=B_r(0)$ and $B_r^+=B_r\cap\{x_n>0\}$.

Assume $g$ is real, $g_+\in L^1(\Gamma)$ and $g_-\in L^{n-1}(\Gamma)$.
Let $f_0\in L^2(G)$ and extend $q_0\in L^2(\Gamma)$ by zero to $\partial G$.
We consider the following problem in the weak sense of \eqref{eq:weakform}, with $w$ and the test functions compactly supported in $\overline G\cap\mathcal O$.
\begin{equation*}
 \begin{cases}
  (\Delta+r^2\lambda)w=f_0 & \text{in }G,\\
  \partial_\nu w+gw=q_0 & \text{on }\Gamma.
 \end{cases}
\end{equation*}

For positive scale functions $P,Q$ and a smooth weight $\phi$, set $e=\nabla\phi/|\nabla\phi|$, $H=D^2\phi$ and $\calL_\phi=e^\phi(\Delta+r^2\lambda)e^{-\phi}$.
Fix $0<c\le C$. Choose $c_0>0$ small in terms of $c,C$, then $D$ large and $L$ sufficiently large in terms of $D$. Assume on $\mathcal U$ that
\begin{align}
 &P\ge1,\qquad cP\le|\nabla\phi|\le CP,\qquad cP\le Q\le \frac{C P^2}{L},\qquad
 r^2|\lambda|\le c_0 P^2,\label{eq:pq}\\
 &|H|+|\nabla P|\le C Q,\qquad
 |\nabla H|+|\nabla Q|+|\nabla^2P|\le \frac{C Q^{\frac{3}{2}}}{\sqrt L},\qquad
 |\nabla^2H|\le \frac{C Q^2}{L},\label{eq:pqd}\\
 &H(e,e)+H(f,f)\ge c Q \qquad\text{for every unit } f\perp e .
 \label{eq:two}
\end{align}
We require $\mathcal U$ to contain $B_{10/P(x)}(x)$ for $x\in\supp w$ and $B_{10D/\sqrt{Q(x)}}(x)$ for $x\in\Gamma$, including the parts outside $G$. On the first ball, \eqref{eq:pq}--\eqref{eq:pqd} give $P\asymp P(x)$ and $Q\asymp Q(x)$.

\begin{theorem}[Variable-scale boundary Carleman estimate]\label{thm:carleman}
Assume that \eqref{eq:pq}--\eqref{eq:two} hold on $\mathcal U$ and that $\partial_\nu\phi\le-cP$ on $\Gamma$. There exists $\epsilon_*>0$ such that if, for every $x\in\Gamma$,
\begin{equation}\label{eq:smallballs}
 \|g_-\|_{L^{n-1}(B_{1/P(x)}(x)\cap\partial G)}\le\epsilon_* ,
\end{equation}
then $w$ satisfies
\begin{equation}\label{eq:bc}
 \|\sqrt Q\,e^\phi w\|_2+\|\sqrt Q\,P^{-1}\nabla(e^\phi w)\|_2
 \le C\left(\|P^{-1}e^\phi f_0\|_2+
             \|P^{-\frac{1}{2}}e^\phi q_0\|_{2;\partial G}\right).
\end{equation}
The constants depend only on $n$, the bounds on $\phi,P,Q$, and the $C^{1,1}$ character of $\partial G$.
\end{theorem}

Fix annuli $\mathcal O=\mathcal U'\Subset\mathcal U=\{a<|x|<b\}$.

\begin{theorem}[Annular boundary Carleman estimate]\label{thm:carleman-annulus}
Fix $n-1<p<\infty$ and set $\alpha=p-n+1$. Let $\varphi_0$ be smooth on $\mathcal U$ with $|\nabla\varphi_0|\asymp1$ and $\partial_\nu\varphi_0\le-c$ on $\partial G\cap\mathcal U$. Assume that \eqref{eq:two} holds with $\phi=\varphi_0$ and $Q=1$.
For each $\epsilon_4>0$, there are $c_*>0$, $\tau_0\ge1$ and $C_{\epsilon_4}>0$ such that if $\tau\ge\tau_0$ and
\begin{equation}\label{eq:carleman-mass}
 \int_{\mathcal U\cap\partial G}g_-^p\le c_*\tau^{1+\alpha},
 \qquad r^2|\lambda|\le c_*\tau^2 ,
\end{equation}
every solution $w$ of the local Robin problem above satisfies
\begin{equation}\label{eq:annbc}
 \|e^{\tau\varphi_0}w\|_2
 \le C_{\epsilon_4}e^{\epsilon_4\tau}
 \left(\|e^{\tau\varphi_0}f_0\|_2+
       \|e^{\tau\varphi_0}q_0\|_{2;\partial G}\right).
\end{equation}
The constants depend only on $n,p,\epsilon_4,\mathcal U',\mathcal U$, the bounds on $\varphi_0$, and the $C^{1,1}$ character of $\partial G$.
\end{theorem}

\begin{lemma}\label{lem:bulk}
Assume \eqref{eq:pq}--\eqref{eq:two} on $\mathcal U$. Let $W\in H^1(\R^n)$ have compact support in $\mathcal U$ and satisfy $B_{10/P(x)}(x)\subset\mathcal U$ for $x\in\supp W$. If $\calL_\phi W=f+\diver F$ with $f,F\in L^2$, then for all sufficiently large $L$,
\begin{equation}\label{eq:bulk}
 \|\sqrt Q\,W\|_2+\|\sqrt Q\,P^{-1}\nabla W\|_2
 \le C\big(\|P^{-1}f\|_2+\|F\|_2\big).
\end{equation}
\end{lemma}
\begin{proof}
Write $\calL_\phi=S+B$ with symmetric part $S=\Delta+V$, $V=|\nabla\phi|^2+r^2\lambda$, and skew-symmetric part $B=-2\nabla\phi\cdot\nabla-\Delta\phi$. Since $r^2\lambda$ commutes with $B$, integrating the identity in~\cite{BNO} with $k=0$ and $\sigma=\Delta\phi$ gives, for real $w\in C_c^\infty(\mathcal U)$,
\begin{equation*}
 \|\calL_\phi w\|_2^2=\|Sw\|_2^2+\|Bw\|_2^2+
 4\int\{H(\nabla w,\nabla w)+H(\nabla\phi,\nabla\phi)w^2\}-\int\Delta^2\phi\,w^2 .
\end{equation*}
Set $a=H(e,e)-cQ/2$. By \eqref{eq:pq}--\eqref{eq:two}, $H+a\,\mathrm{Id}\ge cQ/2$ on $e^\perp$ and $H(\nabla\phi,\nabla\phi)-aV\gtrsim QP^2$.
Since $|a|\lesssim Q$ and $|\nabla a|\lesssim Q^{3/2}/\sqrt L$, integrating $awSw$ by parts gives
\begin{equation*}
 \left|\int a(|\nabla w|^2-Vw^2)\right|
 \lesssim L^{-1/2}\|\sqrt Q(Pw,\nabla w)\|_2\|Sw\|_2+L^{-1}\|\sqrt Q(Pw,\nabla w)\|_2^2 .
\end{equation*}
For sufficiently large $L$ and real or complex $w$, a direct calculation gives
\begin{equation}\label{eq:l2bulk}
 \|\sqrt Q\nabla w\|_2+\|P\sqrt Q\,w\|_2\le C\|\calL_\phi w\|_2 .
\end{equation}

For $v\in H^2_c(\mathcal U)$, the bounds $|\nabla P^{-1}|\lesssim Q/P^2$ and $|\Delta P^{-1}|\lesssim Q/P$ give
\begin{equation*}
 \|[\calL_\phi,P^{-1}]v\|_2\lesssim L^{-1/2}\|\sqrt Q(v,P^{-1}\nabla v)\|_2 .
\end{equation*}
Applying \eqref{eq:l2bulk} to $P^{-1}v$ and absorbing the commutator proves \eqref{eq:bulk} when $W=v$ and $F=0$.

A cover of $\supp W$ by balls $B_{1/P(x)}(x)$ whose doubles have bounded overlap yields $\chi\in C_c^\infty(\mathcal U)$ with $\chi=1$ near $\supp W$ and $|D^j\chi|\lesssim P^j$ for $j\le2$.
Following the elliptic splitting in~\cite{GFR}, we solve $(\Delta-P^2)v=f+\diver F$ in $H_0^1(U_0)$, where $\supp\chi\subset U_0\Subset\mathcal U$. Then
\begin{equation*}
 \calL_\phi(W-\chi v)=\chi(\Delta-P^2-\calL_\phi)v-[\calL_\phi,\chi]v .
\end{equation*}
By \eqref{eq:pq}--\eqref{eq:pqd} and the energy estimate for $v$,
\begin{equation*}
 \|\sqrt Q(\chi v,P^{-1}\nabla(\chi v))\|_2+\|P^{-1}\calL_\phi(W-\chi v)\|_2
 \lesssim\|Pv\|_2+\|\nabla v\|_2\lesssim\|P^{-1}f\|_2+\|F\|_2 .
\end{equation*}
Elliptic regularity gives $W-\chi v\in H^2_c(\mathcal U)$, so the case $F=0$ yields \eqref{eq:bulk}.
\end{proof}

After a rigid motion and dilation, we write $\partial G$ locally as $Y(y)=(y,\psi(y))$, with $\psi(0)=0$ and $G$ above the graph.
For small $\theta>0$, we extend $\psi$ from a smaller chart to $\R^{n-1}$ by a cutoff so that $\|\nabla\psi\|_\infty+\operatorname{Lip}(\nabla\psi)\le\theta$.
For $x=(x',x_n)$, the vertical height and outward unit normal are
\begin{equation*}
 \widetilde s(x)=x_n-\psi(x'),\qquad
 \nu(Y(y))=\frac{(\nabla\psi(y),-1)}{\sqrt{1+|\nabla\psi(y)|^2}}.
\end{equation*}
For normal coordinates, see~\cite{LW}.
For $z=(y,s)$ with $0<|s|<2$, let $G_s(y)=(4\pi s^2)^{-\frac{n-1}{2}}e^{-|y|^2/(4s^2)}$ and set
\begin{equation*}
 \Phi(y,s)=(G_s*Y)(y)-s\big(G_s*(\nu\circ Y)\big)(y),\qquad \Phi(y,0)=Y(y).
\end{equation*}

\begin{lemma}[Regularized normal coordinates]\label{lem:vol-chart}
\textup{(i)} $\Phi$ is a bi-Lipschitz $C^{1,1}$ chart with
\begin{equation*}
 |D\Phi-I|+|D^2\Phi|\le C\theta,\qquad \widetilde s\circ\Phi=(1+O(\theta))s.
\end{equation*}
With $J=\det D\Phi$ and $A=J(D\Phi)^{-1}(D\Phi)^{-T}$, the pullback of $\Delta_x$ is
\begin{equation}\label{eq:vol-pull}
 \Delta_\Phi=J^{-1}\diver_z(A\nabla_z)
 =\sum_{m,i}\frac{A_{mi}}{J}\partial_{mi}+\sum_i b^i\partial_i,\qquad
 b^i=J^{-1}\sum_m\partial_m A_{mi}.
\end{equation}
At $s=0$, we have
\begin{equation}\label{eq:vol-pull-bd}
 \partial_s\Phi=-\nu\circ Y,\qquad J=\sqrt{1+|\nabla\psi|^2},\qquad A e_n=J e_n.
\end{equation}

\textup{(ii)} For $0<s<3/2$, $k=|\alpha|$ and $q\in\{1,J,A_{nn}\}$, we have
\begin{align}
 |D^\alpha(A/q,J/q)|&\le C^{k+1}\alpha!\,\theta s^{1-k} &&(k\ge1),\label{eq:vol-analytic-a}\\
 |D^\alpha(Jb^i/q)|&\le C^{k+1}\alpha!\,\theta s^{-k} &&(k\ge0).\notag
\end{align}
\end{lemma}

\begin{proof}
For real $s$ with $0<|s|<2$, the Gaussian kernel extends holomorphically to the polydisk of radius $c|s|$ about $(y,s)$, where
$|G_\sigma(\zeta-\xi)|\lesssim |s|^{1-n}e^{-c'|y-\xi|^2/s^2}$.
The Gaussian reproduces affine functions. Since $\operatorname{Lip}(DY)+\operatorname{Lip}(\nu\circ Y)\lesssim\theta$,
on the concentric polydisk of half the radius, Taylor's formula and Cauchy's estimates give
\begin{align*}
 \Phi(\zeta,\sigma)&=Y(y)+DY(y)(\zeta-y)-\sigma\nu(Y(y))+O(\theta s^2),\\
 D\Phi&=(DY(y),-\nu(Y(y)))+O(\theta|s|),\qquad |D^2\Phi|\lesssim\theta.
\end{align*}
Thus $D\Phi$ is Lipschitz across $s=0$ and $D\Phi=I+O(\theta)$ on the real strip. In particular, $\partial_s(\widetilde s\circ\Phi)=1+O(\theta)$.
A change of variables in the Dirichlet form gives \eqref{eq:vol-pull}, and the identity $DY^T(\nu\circ Y)=0$ gives \eqref{eq:vol-pull-bd}.

On the smaller polydisk, $|J-1|+|A_{nn}-1|+|D(A,J)|+|b^i|\lesssim\theta$.
For $0<s<3/2$, Cauchy's estimates for $D(A/q,J/q)$ and $Jb^i/q$ at $(y,s)$ give the bounds in \textup{(ii)}.
\end{proof}

For $z=(y,s)\in\R^{n-1}\times(0,\infty)$, we use the unitary Fourier transform in $y$ with phase $-y\cdot\xi/h$, where $0<h\le1$. Set $\langle\xi\rangle=(1+|\xi|^2)^{1/2}$ and $\|f\|_{H_h^a}=\|\langle\xi\rangle^a\widehat f\|_2$.

\begin{lemma}\label{lem:flat}
Let $\beta=(\beta',\beta_n)$ be a constant vector with $\beta_n\ge c>0$ and $|\beta|\le C_0$. Let $A_0$ be a constant, symmetric, uniformly elliptic matrix whose mixed tangential-normal entries vanish. Set $L_0=h\nabla-\beta$. Suppose that $W\in H^1$ has compact support up to the boundary plane and that
\begin{equation*}
 L_0\cdot(A_0 L_0 W-F)+c_* W=f,\qquad
 q=-e_n\cdot(A_0 L_0 W-F)|_{s=0},\qquad v=W|_{s=0},
\end{equation*}
where $c_*$ is a bounded real constant and $f,F\in L^2$ have compact support. We define $q$ by Green's formula. For $R\ge0$ and sufficiently small $\sigma_0\ge0$, assume that
\begin{equation}\label{eq:sign}
 \re\langle q,v\rangle\le\sigma_0\|v\|_{H_h^{1/2}}^2+R\|v\|_{H_h^{1/2}} .
\end{equation}
There exist constants $a>0$ and $C$, depending only on $c,C_0$, the ellipticity bounds, an upper bound for $|c_*|$, and the dimension, such that
\begin{align}
 \sqrt h\big(\|v\|_{H_h^{1/2}}+\|q\|_{H_h^{-1/2}}\big)
 &\le C\big(\|e^{-as/h}(f,F)\|_2+\sqrt h R\big),\label{eq:tr}\\
 \|e^{-as/h}(W,h\nabla W)\|_2&\le C\big(\sqrt h\|v\|_{H_h^{1/2}}+\|(f,F)\|_2\big).
 \label{eq:layer}
\end{align}
\end{lemma}

\begin{proof}
After dividing by the normal entry, we may assume that $A_0=\operatorname{diag}(B,1)$. In the tangential Fourier variables, we set
$\gamma^2=(\xi+i\beta')^tB(\xi+i\beta')-c_*$, $\re \gamma\ge0$, and $D_s=h\partial_s-\beta_n$.
With $V=D_s\widehat W-\widehat F_n$, Green's formula gives
\begin{equation}\label{eq:system}
 \begin{aligned}
 D_s\widehat W&=V+\widehat F_n,\qquad &D_sV&=\gamma^2\widehat W+G_\xi,\\
 V(0)&=-\widehat q, &G_\xi&=\widehat f+(i\xi-\beta')\cdot\widehat F'.
 \end{aligned}
\end{equation}
Set $a=c/8$.
By ellipticity, the frequencies in $\mathcal L=\{\re \gamma<c/2\}$ are bounded. There the backward kernel for \eqref{eq:system}, in units of $h$, is bounded by $C(1+t)e^{-ct/2}$, even at $\gamma=0$. Thus
\begin{equation*}
 \sqrt h\,(|\widehat W(0)|+|V(0)|)\le C\|e^{-as/h}(\widehat f,\widehat F)\|_{L^2_s}.
\end{equation*}
On the complement $\mathcal H$, we have $\re \gamma\gtrsim\langle\xi\rangle$, and $V_\gamma=V+\gamma\widehat W$ satisfies $(D_s-\gamma)V_\gamma=G_\xi+\gamma\widehat F_n$. The backward exponential kernel and the Cauchy--Schwarz inequality at the boundary give
\begin{equation*}
 \sqrt{h/\langle\xi\rangle}\,|V_\gamma(0)|\le C\|e^{-as/h}(\widehat f,\widehat F)\|_{L^2_s},\qquad \|V_\gamma\|_{L^2_s}\le C\|(\widehat f,\widehat F)\|_{L^2_s} .
\end{equation*}
Since $\gamma \widehat W(0)=V_\gamma(0)+\widehat q$ on $\mathcal H$, applying \eqref{eq:sign} to the full trace and adding the low frequencies gives
\begin{equation*}
 h\|v\|_{H_h^{1/2}}^2\lesssim\|e^{-as/h}(f,F)\|_2^2+h\sigma_0\|v\|_{H_h^{1/2}}^2+\big(\sqrt h\,\|e^{-as/h}(f,F)\|_2+hR\big)\|v\|_{H_h^{1/2}} .
\end{equation*}
Using Young's inequality and taking $\sigma_0$ small, we have
\begin{equation*}
 h\|v\|_{H_h^{1/2}}^2\le \tfrac h2\|v\|_{H_h^{1/2}}^2+C\big(\|e^{-as/h}(f,F)\|_2^2+hR^2\big).
\end{equation*}
Since $\widehat q=-V(0)$ on $\mathcal L$ and $\widehat q=\gamma\widehat v-V_\gamma(0)$ on $\mathcal H$,
\begin{equation*}
 \sqrt h\,\|q\|_{H_h^{-1/2}}
 \lesssim \|e^{-as/h}(f,F)\|_2+\sqrt h\,\|v\|_{H_h^{1/2}}
 \lesssim \|e^{-as/h}(f,F)\|_2+\sqrt h\,R,
\end{equation*}
which proves \eqref{eq:tr}.

To prove \eqref{eq:layer}, note that for $\re\gamma<\beta_n-a/2$,
\begin{equation*}
 |\xi|\lesssim1,\qquad
 \left\|\exp\!\left[-t\begin{pmatrix}\beta_n&1\\ \gamma^2&\beta_n\end{pmatrix}\right]\right\|
 \lesssim (1+t)e^{-at/2}\in L^1(0,\infty).
\end{equation*}
For $\re \gamma\ge\beta_n-a/2$, $\widehat W_a=e^{-as/h}\widehat W$ satisfies
$(h\partial_s+\gamma-\beta_n+a)\widehat W_a=e^{-as/h}(V_\gamma+\widehat F_n)$ with $\re(\gamma-\beta_n+a)\gtrsim\langle\xi\rangle$. The forward exponential kernel gives
\begin{equation*}
 \|(\langle\xi\rangle\widehat W_a,h\partial_s\widehat W_a)\|_{L^2_s}
 \le C\big(\sqrt{h\langle\xi\rangle}|\widehat W(0)|+\|(\widehat f,\widehat F)\|_{L^2_s}\big).
\end{equation*}
Integrating in $\xi$ proves the claim.
\end{proof}

\begin{proof}[Proof of Theorem~\ref{thm:carleman}]
Set $P_i=P(x_i)$, $Q_i=Q(x_i)$, $h_i=P_i^{-1}$ and $\ell_i=D/\sqrt{Q_i}$ for $x_i\in\Gamma$. By \eqref{eq:pqd}, $P\asymp P_i$ and $Q\asymp Q_i$ on $B_{2\ell_i}(x_i)$ for $L\gg D^2$. Cover $\Gamma$ by $U_i=B_{\ell_i}(x_i)$ with bounded overlap and set $G_i=G\cap U_i$, $\Gamma_i=\Gamma\cap U_i$. As in~\cite{KU19}, take cutoffs $\chi_i$ in $U_i$ with $\sum_i\chi_i^2=1$, $\partial_\nu\chi_i=0$ on $\Gamma$ and $|D^k\chi_i|\lesssim\ell_i^{-k}$ for $k=1,2$.

In the coordinates of Lemma~\ref{lem:vol-chart}, set $g_{\rm ch}=J(\cdot,0)(g\circ Y)$. We cover $\Gamma_i$ by balls of radius $c h_i$ whose enlargements have bounded overlap and satisfy \eqref{eq:smallballs}. For a trace $v$ supported in $Y^{-1}(\Gamma_i)$, let $\widehat V(\xi,s)=e^{-s\langle\xi\rangle/h_i}\widehat v(\xi)$. H\"older's inequality and the scaled Sobolev trace inequality on these balls give
\begin{equation}\label{eq:weaksign}
 h_i\int(g_{\rm ch})_-|v|^2
 \le C\epsilon_*h_i\int\big(|\nabla V|^2+h_i^{-2}|V|^2\big)
 \le C\epsilon_*\|v\|_{H^{1/2}_{h_i}}^2 .
\end{equation}
We impose $C\epsilon_*\le\sigma_0$ as in Lemma~\ref{lem:flat}. Set $W=e^\phi w$. Then $\calL_\phi W=e^\phi f_0$ in $G$ and $r_\partial=\partial_\nu W+(g-\partial_\nu\phi)W=e^\phi q_0$ on $\Gamma$.

We set $\widetilde\phi=\phi\circ\Phi$, $h=h_i$, and
\begin{equation*}
 \beta=h\nabla_z\widetilde\phi,\qquad L_\beta=h\nabla_z-\beta,\qquad
 c_h=(hr)^2\lambda J,\qquad \calP=L_\beta\cdot A L_\beta+c_h .
\end{equation*}
We freeze $\beta,A,c_h$ at $\Phi^{-1}(x_i)$, denote these values by $\beta_i,A_i,c_i$, and set $L_i=h\nabla_z-\beta_i$. By \eqref{eq:vol-pull-bd}, the mixed tangential-normal entries of $A_i$ vanish and $(\beta_i)_n=-h\partial_\nu\phi(x_i)\ge c$.
For $W_i=(\chi_iW)\circ\Phi$, the equation in Lemma~\ref{lem:flat} holds with
\begin{equation*}
 F_i=(A_i-A)L_\beta W_i+A_i(\beta-\beta_i)W_i,\qquad
 f_i=\calP W_i+(\beta-\beta_i)\cdot A L_\beta W_i+(c_i-c_h)W_i .
\end{equation*}
As in Lemma~\ref{lem:flat}, we have
\begin{equation*}
 q_i=-e_n\cdot(A_iL_iW_i-F_i)|_{s=0}
 =-e_n\cdot A L_\beta W_i|_{s=0}\in H^{-1/2}.
\end{equation*}
Set $v_i=W_i|_{s=0}$ and $r_{\rm ch}=J(\cdot,0)(r_\partial\circ Y)$.
Testing $(\Delta+r^2\lambda)w=f_0$ in $G$ with $\chi_i^2 e^{2\phi}w$ and using $\partial_\nu w+gw=q_0$ on $\Gamma$, we obtain
\begin{equation}\label{eq:patch}
 \re\langle q_i,v_i\rangle=-h\int g_{\rm ch}|v_i|^2+
 h\re\int(\chi_i\circ Y)r_{\rm ch}\overline{v_i}.
\end{equation}
Thus \eqref{eq:weaksign} and \eqref{eq:patch} give \eqref{eq:sign} with $R\lesssim h\|\chi_i r_\partial\|_2$.

Put $t_i=\ell_i Q_i/P_i$. The coefficients vary by $O(t_i)$, and the cutoff commutator is of order $h/\ell_i$ as in~\cite{KU19}. The coefficient errors in \eqref{eq:tr} are bounded by $Ct_i\|e^{-as/h}(W_i,h\nabla W_i)\|_2$. By \eqref{eq:layer},
\begin{align*}
 \|e^{-as/h}(W_i,h\nabla W_i)\|_2
 &\lesssim\sqrt h\,\|v_i\|_{H_h^{1/2}}+h^2\|\calL_\phi W\|_{2;G_i}\\
 &\quad+h^{3/2}\,\|r_\partial\|_{2;\Gamma_i}
 +(h/\ell_i+t_i)\|(W,h\nabla W)\|_{2;G_i}.
\end{align*}
Substituting in \eqref{eq:tr}, we absorb the trace term since $t_i\lesssim D/\sqrt L$. The remaining error is of order $h/\ell_i+t_i^2$. Multiplying by $P_i=h_i^{-1}$ gives
\begin{equation}\label{eq:freeze}
 \begin{aligned}
 \sqrt{P_i}\big(\|v_i\|_{H_{h_i}^{1/2}}+\|q_i\|_{H_{h_i}^{-1/2}}\big)
 &\lesssim h_i\|\calL_\phi W\|_{2;G_i}+\sqrt{h_i}\,\|r_\partial\|_{2;\Gamma_i}\\
 &\quad+(D^{-1}+D^2/\sqrt L)\sqrt{Q_i}\,\|(W,h_i\nabla W)\|_{2;G_i}.
 \end{aligned}
\end{equation}

Let $W^-$ be the sum of the semiclassical Poisson extensions of $v_i$ to $s<0$, weighted by $\chi_i(\Phi(y,-s))$. Then $W^-=W$ on $\Gamma$ and
\begin{equation*}
 \|(PW^-,\nabla W^-)\|_2\lesssim\Big(\sum_i P_i\|v_i\|_{H_{h_i}^{1/2}}^2\Big)^{1/2}.
\end{equation*}
For a test function $v$, the trace inequality and bounded overlap give
\begin{equation*}
 \sum_i h_i^{-1}|\langle q_i,(\chi_i v)\circ Y\rangle|
 \lesssim\Big(\sum_i P_i\|q_i\|_{H_{h_i}^{-1/2}}^2\Big)^{1/2}\|(Pv,\nabla v)\|_2 .
\end{equation*}
Extend $W$ by $W^-$. By $L^2$ duality, $\calL_\phi W=\mathbf1_G e^\phi f_0+f+\diver F$, and summing \eqref{eq:freeze} in $\ell^2$ gives
\begin{equation*}
 \|(P^{-1}f,F)\|_2\lesssim
 \|P^{-1}e^\phi f_0\|_{2;G}+\|P^{-1/2}r_\partial\|_{2;\Gamma}
 +(D^{-1}+D^2/\sqrt L)\|\sqrt Q(W,P^{-1}\nabla W)\|_{2;G}.
\end{equation*}
Applying Lemma~\ref{lem:bulk} and taking $D$ and then $L$ sufficiently large to absorb the last term, we obtain \eqref{eq:bc}.
\end{proof}

To prove Theorem~\ref{thm:carleman-annulus}, we construct a common Carleman weight $\phi$ with larger $-\partial_\nu\phi$ where $g_-$ concentrates (Proposition~\ref{prop:boundary-comparison}).
Lemma~\ref{lem:vol-mixed} and Proposition~\ref{prop:vnobulk} then control the interior term.

In the physical coordinates $x=(y,t)$ of Lemma~\ref{lem:vol-chart}, set $\Gamma_\psi=Y(\R^{n-1})$, $K=\overline B_1\cap\{\widetilde s\ge0\}$ and $\widetilde s_z=\widetilde s(z)$. Here $\widetilde s=t-\psi(y)$ and $\nabla_y$ is taken at fixed $t$.
In Proposition~\ref{prop:slope} and its proof, set $B_r(y)=B_r(Y(y))$ for $y\in\R^{n-1}$ and let $\Gr$ be the set of rank-two orthogonal projections on $\R^n$.

\begin{proposition}\label{prop:slope}
Fix $a_*>0$ and assume that $\theta$ is sufficiently small.
Let $0<h_0<1$ and suppose that $f\in C(K)$ satisfies
\begin{equation*}
 0\le f\le\sup_i H_i\mathbf1_{B_{r_i}(y_i)}\quad\text{on }K,\qquad
 y_i\in\R^{n-1},\quad r_i>0,\quad H_i\ge0.
\end{equation*}
Then for every $\epsilon'>0$ there exists a smooth function $F$ on a neighborhood of $K$ satisfying
\begin{equation*}
 0\le F\le C_{n,a_*}\left(\sum_i(r_i+h_0)H_i^{1+a_*}\right)^{1/(1+a_*)}+\epsilon'
 \quad\text{on }K
\end{equation*}
and, for every $\Pi\in\Gr$,
\begin{equation}\label{eq:gradcone}
 \tr(\Pi D^2F)\ge0,\qquad
 \partial_t F\ge f+c|\nabla_y F|+\sum_{j=2}^4 \ell_*(\widetilde s)^{j-1}|D^jF|
 \quad\text{on }K .
\end{equation}
Here $\ell_*(\widetilde s)=c_{\ell}(\widetilde s+h_0)$, and the positive constants $c,c_{\ell},C_{n,a_*}$ depend only on $n$ and $a_*$.
\end{proposition}

The proof of Proposition~\ref{prop:slope} is given in Appendix~\ref{app:slope}.

We construct a local weight on a ball. We use it in Proposition~\ref{prop:boundary-comparison} and in Section~\ref{sec:proof2}.
Fix $0<\eta<\min(1,\alpha)$ and $a_*=\alpha-\eta$, where $\alpha=p-n+1$. Use the coordinates of Lemma~\ref{lem:vol-chart} with $\nu(0)=-e_n$ and $\partial G\cap B_4=\Gamma_\psi\cap B_4$. Choose a quadratic $\psi_1$ satisfying $|\nabla\psi_1|\asymp1$ and \eqref{eq:two} with $Q=1$ near $K$, and $\partial_\nu\psi_1\le-c$ on $K\cap\partial G$. For large $N$, assume
\begin{equation}\label{eq:microhyp}
 \int_{\partial G\cap B_4}g_-^p\le c_*'N^{1+a_*},\qquad r^2|\lambda|\le c_*'N^2 .
\end{equation}
For each $\epsilon_1>0$, taking $c_*'$ sufficiently small gives \eqref{eq:bc} on $B_1$ with weight $N\psi_1+\Psi$ up to an additive constant, where
\begin{equation}\label{eq:microbounds}
 0\le\Psi\le\epsilon_1 N,\qquad N\le P,Q\le C N^C .
\end{equation}

For each $x\in\partial G\cap B_2$ where \eqref{eq:smallballs} fails at radius $1/N$, let $\rho(x)$ be the first radius at which the norm equals $\epsilon_*$. For fixed data, absolute continuity of the integral bounds $\rho$ away from zero. We select disjoint balls $B_{\rho_j}(x_j)$ maximally in successive dyadic classes, starting with the smallest radii. Each $B_{\rho(x)}(x)$ meets a selected ball with $\rho_j\le2\rho(x)$. By H\"older's inequality and disjointness, we obtain
\begin{equation}\label{eq:charge}
 \sum_j\rho_j^{-\alpha}\le C\epsilon_*^{-p}
 \int_{\partial G\cap B_4} g_-^p\le C\epsilon_*^{-p} c_*' N^{1+a_*}.
\end{equation}
We place $y_j=x_j+\rho_j\nu(x_j)$ outside $G$ and set $R_j=|x-y_j|$. We fix $0<\kappa_0\ll\eta^2$ and put
\begin{align}
 F_j&=R_j^\eta-\kappa_0\nu(x_j)\cdot(x-y_j)R_j^{\eta-1},
 \quad B_j=L_0\rho_j^{-\eta},\quad \Psi=\sum_j B_j F_j,\label{eq:psi}\\
 P&=N+\sum_j B_j R_j^{\eta-1},\qquad
 Q=N+\sum_j B_j R_j^{\eta-2}.\label{eq:scales}
\end{align}
For each such $x$, we have $R_j(x)\le5\rho(x)$ for some $j$. Hence $P(x)\gtrsim L_0/\rho(x)$. For large $L_0$, this proves \eqref{eq:smallballs} at these centers. At all other centers, $P\ge N$ suffices. Since $R_j\lesssim1$ and $\eta<\alpha$, \eqref{eq:charge} gives
$\Psi\lesssim\sum_j B_j\le L_0N^{\eta-\alpha}\sum_j\rho_j^{-\alpha}\lesssim L_0\epsilon_*^{-p}c_*' N$.
The bounds on $\rho_j^{-1}$ give $P,Q\le CN^C$ in \eqref{eq:microbounds}.

Set $e_j=(x-y_j)/R_j$. For every rank-two orthogonal projection $\Pi$,
\begin{equation*}
 \tr(\Pi D^2F_j)
 =R_j^{\eta-2}\bigl(2\eta-\eta(2-\eta)|\Pi e_j|^2+O(\kappa_0)\bigr)
 \ge \tfrac12\eta^2 R_j^{\eta-2}.
\end{equation*}
Near $\partial G$, extend $\nu$ by $\nu(x)=\nu(Y(x'))$. Then
\begin{equation*}
 -\frac{\partial_\nu(F_j-R_j^\eta)}{\kappa_0 R_j^{\eta-1}}
 =\nu(x_j)\cdot\nu+(\eta-1)(e_j\cdot\nu(x_j))(e_j\cdot\nu)\ge\eta-C\theta^2 .
\end{equation*}
Taylor's theorem for $\psi$ gives $e_j\cdot\nu\le C(\theta+c')$ near $\partial G$, including points up to $c'\min_j R_j$ outside $G$. Thus $-\partial_\nu(N\psi_1+\Psi)\gtrsim P$ there for small $\theta,c'$. Away from $\partial G$, $R_j\gtrsim1$ and $\sum B_j\ll N$ give the gradient comparison.

If $Q-N\ge C_2N$, the Hessian of the correction dominates that of the quadratic term. Otherwise
$|\nabla\Psi|^2\lesssim(\sum B_jR_j^\eta)(Q-N)\lesssim C_2N\sum B_j$. Thus the gradient direction stays close to that of $\psi_1$. Both cases give \eqref{eq:two}. Inside the domain, $R_j^2\ge\rho_j^2+(1-C\theta\rho_j)|x-x_j|^2$. At each $x_0\in\partial G\cap B_1$, $Q(x_0)R_j(x_0)^2\gtrsim L_0$, so the exterior neighborhood of radius $10D/\sqrt{Q(x_0)}$ has depth at most $c'\min_j R_j$ and $R_j\ge\rho_j/2$ there when $L_0\gg D^2/(c')^2$. Hence $PR_j,QR_j^2\gtrsim L_0$. By summing and differentiating the expressions in \eqref{eq:scales}, we obtain $Q\lesssim P^2/L_0$ and \eqref{eq:pqd} for $N\ge L_0$. We fix $D$ and $L_0$ in that order, choose $\epsilon_*$ in \eqref{eq:smallballs} and then decrease $c_*'$ in \eqref{eq:microhyp}. If no balls are selected, $P=Q=N$.

We construct a common weight adapted to concentrations of $g_-$ (see~\cite{KT01} for related interior perturbations). Assume \eqref{eq:carleman-mass} and set $\eta=\min(1,\alpha)/2$. With $c,c_{\ell}$ as in Proposition~\ref{prop:slope}, fix $e_0$ with $|e_0|\lesssim1$ and $e_0\cdot e_n\ge c_0>0$. Choose $a>0$ and then $\delta_0>0$ sufficiently small, independently of the length scales, and set
\begin{equation*}
 \psi_0(x)=e_0\cdot x+a(-t+t^2/8-\delta_0|x|^2).
\end{equation*}
If $(v_1)_t\ge c|(v_1)_y|$, then $v=\nabla\psi_0+v_1$ satisfies $v\cdot e_n\asymp |v|\asymp1+|v_1|$ on $K$, even under small perturbations of $v$. For $\Pi\in\Gr$ with $\Pi v=v$, we have $|\Pi e_n|\gtrsim1$, so
\begin{equation*}
 \tr(\Pi D^2\psi_0)=a\bigl(|\Pi e_n|^2/4-4\delta_0\bigr)\gtrsim a.
\end{equation*}

We fix a large $\Lambda$, set $h=\Lambda^3/\tau$, $S=\Lambda/\tau$ and take $h_0=h$ in Proposition~\ref{prop:slope} with $\tau$ sufficiently large in terms of $\Lambda$. Near $\partial G$, we set
\begin{equation*}
 Q=\tau+Q_0,\qquad Q_0=c_2\tau h/Z^2,\qquad
 F_0=-c_2\tau h\log(Z/h),
\end{equation*}
where $c_2>0$ is small. We choose an even standard mollifier $\omega$ and define the regularized distance $Z\asymp h+\widetilde s$ implicitly by
\begin{equation*}
 Z(x)=h+\int (t-\psi(y-c_3 Z(x)z))\,\omega(z)\,dz .
\end{equation*}
For small $c_3>0$, this is a contraction on $[(h+\widetilde s)/2,2(h+\widetilde s)]$. Subtracting the affine Taylor polynomial of $\psi$ before differentiating the kernel and the implicit equation gives
\begin{equation*}
 |Z-h-\widetilde s|\le C\theta Z^2,\quad
 |\nabla Z-\nabla \widetilde s|\le C\theta Z,\quad
 |D^j Z|\le C_j\theta Z^{2-j}\quad (2\le j\le4).
\end{equation*}
Hence
\begin{align}
 |F_0|&\le C c_2\tau(h+\widetilde s),\qquad |\nabla F_0|\le C c_2\tau,\notag\\
 D^2F_0&=Q_0\nabla Z\otimes\nabla Z+O(c_2\theta\tau),\qquad
 |D^j F_0|\le C Q_0 Z^{2-j}\quad(j=3,4),\label{eq:mastercollar}\\
 Q_0&\asymp c_2 c_{\ell}^2 \Lambda^3/\ell_*(\widetilde s)^2,\qquad |\nabla Q|\le C Q^{3/2}.\notag
\end{align}

We choose a maximal $1/\tau$-separated family of points $z_i\in\partial G\cap B_{3/4}$ and let
\begin{equation*}
 b_i=S^\alpha\int_{\partial G\cap B_{4S}(z_i)} g_-^p,\qquad
 H_i=C_4 S^{-1}b_i^{1/(1+a_*)}.
\end{equation*}
The gradient bounds for the quadratic weights and the constant $c_*'$ in \eqref{eq:microhyp} determine $C_4$ independently of $\Lambda$. Since $h/S=\Lambda^2$, $\alpha-a_*=\eta$ and the balls of radius $4S$ have overlap $O(\Lambda^{n-1})$, \eqref{eq:carleman-mass} gives
\begin{equation}\label{eq:newcount}
 \sum_i(2S+h) H_i^{1+a_*}
 \le C_{\Lambda} \tau^{-\eta}\int g_-^p\le C_{\Lambda} c_*\,\tau^{1+a_*}.
\end{equation}

For $\phi=\tau\psi_0+F_0+F$ and $P=|\nabla\phi|$, we seek the following bounds on $B_{2/3}\cap K$.
\begin{equation}\label{eq:mastergradient}
 P\asymp\tau+\partial_t F,\qquad P\le C\tau^2,\qquad
 \partial_\nu\phi\le-c'P\quad\text{on }\partial G\cap B_{2/3}.
\end{equation}
\begin{equation}\label{eq:scales-strong}
 \begin{gathered}
 P\ge c\tau,\quad \partial_t\phi\ge cP,\quad
 Q\asymp\tau+\Lambda^3/(\widetilde s+h)^2,\quad
 \sqrt Q\le\epsilon P,\quad |\nabla Q|\le C Q^{3/2},\\
 |D^2\phi|\le\min\{CP/(\widetilde s+h),\epsilon P\sqrt Q\},\qquad
 |D^j\phi|\le\epsilon P^{j-2}Q\quad(j=3,4).
 \end{gathered}
\end{equation}
Retain the centers with $B_S(z_i)\cap B_{1/6}\ne\varnothing$ and set $P_i=P(z_i)$ and $N_i=SP_i$.

\begin{proposition}[Common Carleman weight and local boundary estimate]\label{prop:boundary-comparison}
Assume \eqref{eq:carleman-mass} and let $w$ solve the local Robin problem of Theorem~\ref{thm:carleman-annulus} with $\supp w\subset B_{1/8}\cap\overline G$.
Given $\epsilon,\epsilon_3>0$, take $\Lambda$ large, then $\epsilon_2=\epsilon_2(\epsilon_3,\Lambda)$ and $c_*$ successively small.
For all sufficiently large $\tau$, there is a smooth $F$ near $K$ with $0\le F\le\epsilon_2\tau$ on $K$ such that \eqref{eq:two}, \eqref{eq:mastergradient} and \eqref{eq:scales-strong} hold.
For each $z_i$,
\begin{equation}\label{eq:Ni}
 P\asymp P_i\quad\text{on }B_{4S}(z_i)\cap K,\qquad
 c'\Lambda\le N_i\le C(\Lambda+\epsilon_2\tau/\Lambda^2),
\end{equation}
\begin{equation}\label{eq:microestimate}
 \begin{aligned}
 \|(P e^\phi w,\nabla(e^\phi w))\|_{2;G\cap B_{60/\tau}(z_i)}
 &\le C N_i^C e^{-c_6 N_i}\|(P e^\phi w,\nabla(e^\phi w))\|_{2;G\cap B_S(z_i)}\\
 &\quad + C N_i^C e^{C N_i}\big(\|e^\phi f_0\|_2+\|e^\phi q_0\|_{2;\partial G}\big).
 \end{aligned}
\end{equation}
The constants are independent of $i,\Lambda,\tau$ and $g_+$.
\end{proposition}

\begin{proof}
Apply Proposition~\ref{prop:slope} to the maximum of continuous functions supported in $B_{2S}(z_i)$, each between $0$ and $H_i$ and equal to $H_i$ on $B_S(z_i)$. By \eqref{eq:newcount}, $0\le F\le C_\Lambda c_*^{1/(1+a_*)}\tau+\epsilon'$. Choosing $c_*$ and $\epsilon'$ sufficiently small gives $F\le\epsilon_2\tau$.

The inequality $\partial_t F\ge c|\nabla_y F|$ in \eqref{eq:gradcone}, the choice of $\psi_0$ and \eqref{eq:mastercollar} give $P\asymp\tau+\partial_t F\asymp\partial_t\phi$. For $\|\nabla\psi\|_\infty$ sufficiently small, this gives $-\partial_\nu\phi\gtrsim P$ on $\partial G\cap B_{2/3}$. For $x\in B_{2/3}\cap K$, we integrate $|\partial_t^2 F|\le \partial_t F/(c_{\ell} h)$ on the upward segment of length $h$ in $K$ to get
$e^{-1/c_{\ell}}h\partial_t F(x)\le F(x+he_n)-F(x)\le\epsilon_2\tau$.
Thus $P\lesssim\tau+\epsilon_2\tau/h$, giving \eqref{eq:mastergradient} and \eqref{eq:Ni} since $S/h=\Lambda^{-2}$. Integrating $|\nabla\log(\tau+\partial_t F)|\lesssim1/h$ along paths of length $O(S)$ in $K$ gives $P\asymp P_i$ on $B_{4S}(z_i)\cap K$. Since $\partial_t F(z_i)\ge H_i$, we have $N_i\gtrsim C_4 b_i^{1/(1+a_*)}$.

On a two-plane containing the gradient of $\phi$, $\tau D^2\psi_0$ contributes $c'\tau$ and \eqref{eq:mastercollar} contributes $c'Q_0-O(c_2\theta\tau)$. Since the trace of $D^2F$ on this plane is nonnegative, \eqref{eq:two} follows. Equations \eqref{eq:mastercollar} and \eqref{eq:gradcone} give $|D_x^j\phi|\lesssim P/(\widetilde s+h)^{j-1}$ for $2\le j\le4$ and $Q\asymp\tau+\Lambda^3/(\widetilde s+h)^2$. Now $(\widetilde s+h)\sqrt Q\gtrsim\Lambda^{3/2}$, $(\widetilde s+h)P\gtrsim \Lambda^3$ and $\sqrt Q/P\lesssim\tau^{-1/2}+\Lambda^{-3/2}$. These estimates give the smallness conditions in \eqref{eq:scales-strong} if we first increase $\Lambda$ and then $\tau$.

Put $X'=(x-z_i)/S$, $t'=-X'\cdot\nu(z_i)$ and $e_i=\nabla\phi(z_i)/P_i$. For $|X'|\le1$, we integrate the difference of the gradients along a path of length $O(S|X'|)$ in $B_{4S}(z_i)\cap K$. The bound $|D^2\phi|\lesssim P_i/h$ gives
$\phi(x)=\phi(z_i)+N_i e_i\cdot X'+O(\Lambda^{-2}N_i|X'|^2)$.
On the rescaled ball, we use
\begin{equation*}
 \phi_i=\phi(z_i)+N_i\big(e_i\cdot X'+a'(-t'+(t')^2/8-\delta_0'|X'|^2)\big)+\Psi_i .
\end{equation*}
Since $-e_i\cdot\nu(z_i)\ge c'$, we choose $a'>0$ and then $\delta_0'>0$ sufficiently small. In $G$, $t'\ge-C\theta S|X'|^2$, so the quadratic perturbation is at most $-c_4N_i|X'|^2$ for $|X'|\le1$.
Take $\epsilon_1<c_4/16$ and fix $c_*'$ as in \eqref{eq:microhyp}--\eqref{eq:microbounds}. For $C_4$ large and $c_*$ small, \eqref{eq:microhyp} holds after rescaling since
\begin{equation*}
 b_i\le C(N_i/C_4)^{1+a_*}\le c_*'N_i^{1+a_*},\qquad
 (rS)^2|\lambda|\le c_*\Lambda^2\le c_*'N_i^2 .
\end{equation*}
Thus Theorem~\ref{thm:carleman} applies with $\phi_i$, where $0\le\Psi_i\le\epsilon_1N_i$. For large $\Lambda$, the Taylor estimate and $|X'|\le60/\Lambda$ on the smaller ball give
\begin{align}
 \phi_i-\phi&\le-c_5 N_i &&(1/2\le |X'|\le1),\label{eq:annsmall}\\
 \phi_i-\phi&\le C N_i &&(|X'|\le1),\notag\\
 \phi-\phi_i&\le C N_i/\Lambda &&(|x-z_i|\le60/\tau).\notag
\end{align}
Set $B_S=B_S(z_i)$ and take $\chi_i\in C_c^\infty(B_S)$ equal to one on $B_{S/2}(z_i)$. Following the cutoff argument in~\cite{DZ26}, we apply \eqref{eq:bc} to $\chi_i w$ in the $X'$ coordinates. By \eqref{eq:microbounds} and \eqref{eq:annsmall}, replacing $\phi_i$ by $\phi$ introduces a factor $CN_i^C e^{CN_i/\Lambda}$ on the smaller ball and $e^{-c_5N_i}$ on the transition region. The energy rescales by $S^{n/2-1}$, and the interior and boundary data acquire factors $S$ and $S^{1/2}$, respectively. The cutoff errors are bounded by
\begin{equation*}
 C\|(\nabla(e^\phi w),(P_i+S^{-1})e^\phi w)\|_{2;G\cap B_S}
 +CS^{-1/2}\|e^\phi w\|_{2;\partial G\cap\supp\nabla\chi_i} .
\end{equation*}
The transition region is compactly contained in $B_S$. The scaled trace inequality and $SP_i\gtrsim \Lambda$ bound these terms by $C\|(P e^\phi w,\nabla(e^\phi w))\|_{2;G\cap B_S}$. For sufficiently large $\Lambda$, we obtain \eqref{eq:microestimate}. By \eqref{eq:Ni}, $e^{CN_i}\le C_{\Lambda} e^{\epsilon_3\tau}$ after choosing $\epsilon_2$ in terms of $\epsilon_3$ and $\Lambda$.
\end{proof}

To control the norm over $G\cap B_S(z_i)$ in \eqref{eq:microestimate}, we transform the equation in the normal variable. Put $\kappa=r\sqrt{|\lambda|}$. In the chart $x=\Phi(y,s)$, let $\widetilde\phi=\phi\circ\Phi$ and retain $P,Q$ for $P\circ\Phi,Q\circ\Phi$.
Since $\widetilde s\circ\Phi\asymp s$, $\partial_s\Phi=e_n+O(\theta)$ and $|D^2\Phi|\le C\theta$, the bounds \eqref{eq:scales-strong} give, for $0<s<1$ and $\Phi(y,s)\in B_{2/3}\cap K$,
\begin{equation}\label{eq:vol-chart-phase}
 |\nabla_z\widetilde\phi|\asymp\partial_s\widetilde\phi\asymp P,\qquad
 |D_z^2\widetilde\phi|+|\nabla_z P|\le CP/(h+s).
\end{equation}
In particular, if $0<s\le t<1$ and $\Phi(\{y\}\times[s,t])\subset B_{2/3}\cap K$, then
\begin{align}
 \widetilde\phi(y,t)-\widetilde\phi(y,s)&\ge c'\int_s^t P(y,\rho)\,d\rho\ge c''\tau(t-s),\label{eq:vol-chart-growth}\\
 \left|\log\frac{P(y,t)}{P(y,s)}\right|
 &\le C\log\frac{h+t}{h+s}.\label{eq:vol-chart-ratio}
\end{align}

We write $w$ for $w\circ\Phi$ and work in the cylinder $|y|<1/4$, $0<s<s_*=1/2$. For small $\theta$, its image lies in $B_{2/3}\cap K$, and the support of $w$ and the segments joining it to $s=0$ lie in $|y|<1/6$, $0\le s<1/6$. Extending by zero above the cylinder, we set
\begin{equation*}
 \mathcal B w(y,s)=s\int_s^\infty w(y,t)\,dt,\qquad
 T_\pm=\exp(\pm r^2\lambda \mathcal B/2),\qquad T=T_-,\quad v=Tw .
\end{equation*}
We denote the identity operator by $I$. The operators $\mathcal B,T,T^{-1}=T_+$ are bounded on $L^2$ and $H^1$ of the cylinder. For the constant principal part, we have in distributions on the open cylinder
\begin{equation}\label{eq:vintertwine}
 [\partial_s^2,\mathcal B]=-2I,\qquad
 (\Delta_y+\partial_s^2)T=T(\Delta_y+\partial_s^2+r^2\lambda).
\end{equation}
Iterating the integral gives
\begin{equation}\label{eq:vseries}
 \begin{aligned}
 (T_\pm-I)w(y,s)&=\int_s^\infty K_\pm(s,t)w(y,t)\,dt,\\
 K_\pm(s,t)&=\frac{\pm r^2\lambda s}{2}
 \sum_{j\ge0}\frac{(\pm r^2\lambda (t^2-s^2)/4)^j}{j!(j+1)!}.
 \end{aligned}
\end{equation}
The factor $s$ gives $v(y,0)=w(y,0)$. Differentiating the integral in \eqref{eq:vseries} for smooth $w$ contributes $\int\partial_s K_-(0,t)w(y,t)\,dt$ to $\partial_s v(y,0)$. We use the Robin boundary condition for $w$ and estimate $v$ after cutting it off away from $s=0$. The bound
$\sum_{j\ge0}u^{2j}/(4^j(j!)^2)\le e^u$ for $u\ge0$ gives
\begin{align}
 |K_\pm(s,t)|&\le C\kappa^2s\,e^{\kappa\sqrt{t^2-s^2}},\notag\\
 |\partial_sK_\pm(s,t)|&\le C\kappa^2(1+\kappa^2s^2)e^{\kappa\sqrt{t^2-s^2}} .
 \label{eq:vkernel}
\end{align}

Since $T$ commutes with tangential derivatives, it suffices to conjugate multiplication and normal differentiation. For $0<s<t\le s_*$, put $d=t-s$ and $\mathfrak D=\partial_s+\partial_t$. All kernels act in $t$ over $(s,s_*)$ on functions vanishing near $s_*$. The constants depend only on $C_0$ and the dimension.

\begin{samepage}
\begin{lemma}[Conjugation in the normal variable]\label{lem:vol-mixed}
\textup{(i)} Let $a$ be a bounded scalar or matrix coefficient, smooth in $s>0$, with
\begin{equation}\label{eq:vol-analytic}
 \max\{|\partial_s^j a|,s|\nabla_y\partial_s^j a|\}\le BC_0^j j!\,s^{1-j},\qquad j\ge1.
\end{equation}
Then
\begin{equation}\label{eq:vol-ident}
 TaT^{-1}=a+\mathcal K_a,\qquad
 (\mathcal K_a w)(y,s)=\int_s^{s_*}K_a(y,s,t)w(y,t)\,dt .
\end{equation}
The kernel vanishes at $t=s$ and at $s=0$ for fixed $t>0$, and satisfies
\begin{gather}
 \frac{|K_a|}{sd}+\frac{|\nabla_y K_a|}{s\log(t/s)}
 +\frac{|\partial_s K_a|}{t}+\frac{|\partial_t K_a|}{s}
 \le CB\kappa^2 e^{C\kappa d},\label{eq:vol-kern}\\
 \frac{|\mathfrak D K_a|}{d}+|\mathfrak D\partial_t K_a|+|\nabla_y\partial_t K_a|
 \le CB\kappa^2 e^{C\kappa d}.\label{eq:vol-joint}
\end{gather}

\textup{(ii)} If $a$ also satisfies $|a|\le Bs$ and $|\nabla_y a|\le B$, then
\begin{equation}\label{eq:vol-mixed}
 T\partial_s T^{-1}=\partial_s+\mathcal U_T,\qquad Ta\partial_s T^{-1}=a\partial_s+\mathcal M_a .
\end{equation}
The kernels $U_T(d)$ and $M_a(y,s,t)$ satisfy
\begin{equation}\label{eq:vol-mixed-bounds}
 |U_T(d)|\le C\kappa^2 e^{C\kappa d},\qquad
 \frac{|M_a|}{s}+|\mathfrak D M_a|+|\nabla_y M_a|\le CB\kappa^2 e^{C\kappa d}.
\end{equation}

\textup{(iii)} If $b$ is bounded and $|\partial_s^j b|\le BC_0^j j!\,s^{-j}$ for $j\ge1$, then $TbT^{-1}=b+\mathcal K_b$ with
\begin{equation}\label{eq:weak-coefficient}
 |K_b|\le CB\kappa^2 s\log(t/s)e^{C\kappa d}\le CB\kappa^2 d e^{C\kappa d}.
\end{equation}
\end{lemma}
\end{samepage}
The proof of Lemma~\ref{lem:vol-mixed} is given in Appendix~\ref{app:vol-mixed}.

To apply Lemma~\ref{lem:vol-mixed} to \eqref{eq:vol-pull}, we set
\begin{equation*}
 a_0=\frac{A_{nn}}{J},\qquad c^{i\ell}=\frac{A_{i\ell}}{A_{nn}},\qquad
 \widetilde b^i=\frac{b^i}{a_0},\qquad m=\frac{1}{a_0}.
\end{equation*}
By Lemma~\ref{lem:vol-chart}\textup{(ii)}, $c^{i\ell}$ and $m$ satisfy \eqref{eq:vol-analytic}, and $\widetilde b^i$ satisfies the hypothesis of Lemma~\ref{lem:vol-mixed}\textup{(iii)}, with $B=C\theta$. For $i<n$, \eqref{eq:vol-pull-bd} also gives $c^{in}(y,0)=0$, so $|c^{in}(y,s)|\le C\theta s$.
We divide $(\Delta_\Phi+r^2\lambda)w=f_0\circ\Phi$ by $a_0$, apply $T$ and multiply by $a_0$. Lemma~\ref{lem:vol-mixed} gives, for $v=Tw$,
\begin{equation}\label{eq:intertwined}
 (\Delta_\Phi+U_\lambda)v+\mathcal E v+\mathcal R v=a_0 T f_*,
 \qquad U_\lambda=r^2\lambda (1-a_0),\qquad f_*=(f_0\circ\Phi)/a_0,
\end{equation}
where the principal integral terms are
\begin{align}
 \mathcal E v&=a_0\left[
 \sum_{i,\ell<n}\mathcal K_{c^{i\ell}}\partial_{i\ell}v
 +2\sum_{i<n}\mathcal M_{c^{in}}\partial_i v+
 r^2\lambda \mathcal K_m v\right],\label{eq:Ev}\\
 \mathcal R v&=a_0\left[
 \sum_{i\le n}\mathcal K_{\widetilde b^i}\partial_i v+
 (\widetilde b^n+\mathcal K_{\widetilde b^n})\mathcal U_T v\right].\label{eq:Rv}
\end{align}
The term $U_\lambda$ comes from \eqref{eq:vintertwine} and $a_0m=1$. Since $a_0(y,0)=1$, Lemma~\ref{lem:vol-chart} gives $|U_\lambda|\lesssim\theta\kappa^2s$ and $|\nabla U_\lambda|\lesssim\theta\kappa^2$. For weak solutions, these identities follow from interior $H^2$ regularity on $s>s_0>0$.

In $L^2(\dd y\,\dd s)$, we set
\begin{equation}\label{eq:transformed-operator}
 \mathcal T_{\widetilde\phi}
 =J^{1/2}e^{\widetilde\phi}(\Delta_\Phi+U_\lambda+\mathcal E+\mathcal R)e^{-\widetilde\phi}J^{-1/2}.
\end{equation}
For a real $H^2$ function $W$ compactly supported in this cylinder with $10/\tau\le s\le1/5$, we set
\begin{equation*}
 \mathcal W=(W,P^{-1}\nabla_z W,P^{-2}D_z^2W),\qquad \eta_0=\kappa/\tau .
\end{equation*}

\begin{proposition}[Interior estimate for the transformed equation]\label{prop:vnobulk}
Assume \eqref{eq:two} and \eqref{eq:scales-strong} with $\epsilon$ sufficiently small. For $\Lambda$ sufficiently large, $\eta_0$ sufficiently small and $\tau$ sufficiently large, we have
\begin{equation*}
 \|\sqrt Q(PW,\nabla_z W)\|_2+\sqrt\tau\|P\mathcal W\|_2\le C\|\mathcal T_{\widetilde\phi} W\|_2 .
\end{equation*}
The norm on the right is over the entire cylinder, and $C$ is uniform in $\Lambda,\eta_0,\tau$.
\end{proposition}

\begin{proof}
\proofstep{1}{The integral operators $E$ and $E^\flat$}
By density, we may assume that $W$ is smooth. Let $\mathcal D$ denote the differential part of \eqref{eq:transformed-operator}. We obtain its adjoint $\mathcal D^*$ by replacing $\widetilde\phi$ by $-\widetilde\phi$. Let $K_B^0$ denote the coefficient of $\partial_y^B$ in \eqref{eq:Ev}, including the factor $a_0$. In this proof, a subscript $s$ or $t$ denotes evaluation at that height, as in $W_s=W(y,s)$ and $P_t=P(y,t)$. We write derivatives explicitly, as in $\partial_s W$. Set
\begin{equation*}
 L_B(s,t)=e^{\widetilde\phi_s-\widetilde\phi_t}(J_s/J_t)^{1/2}K_B^0(s,t),\qquad
 D^\pm=\nabla_y\pm\nabla_y\widetilde\phi ,
\end{equation*}
\begin{equation*}
 (EW)_s=\sum_B\int_s^{s_*} L_B(s,t)(D^-)^B W_t\dd t,\qquad
 (E^\flat W)_s=\sum_B\int_0^s L_B(t,s)(-D^+)^B W_t\dd t .
\end{equation*}
We obtain $E^\flat$ from the formal adjoint of $E$ by omitting terms in which tangential derivatives fall on $L_B$.
With $S_0=(\mathcal D+\mathcal D^*)/2$, $B_0=(\mathcal D-\mathcal D^*)/2$, $E_\pm=(E\pm E^\flat)/2$, $S_1=S_0+E_+$ and $B_1=B_0+E_-$, we have
\begin{align*}
 \|(\mathcal D+E)W\|_2^2
 ={}&\|S_1W\|_2^2+\|B_1W\|_2^2+2(S_0W,B_0W)\\
 &+(\mathcal D W,EW)-(\mathcal D^*W,E^\flat W)
 +\tfrac12\big(\|EW\|_2^2-\|E^\flat W\|_2^2\big).
\end{align*}
Let $V$ be a family of commuting constant vector fields tangent to the integration boundary on the support. For $|\alpha|,|\beta|\le2$ and $m'=|\alpha|+|\beta|$, integration by parts gives
\begin{equation}\label{eq:exchange-rule}
 \begin{aligned}
 &\left|\int F\big(V^\alpha u\,V^\beta v-(-1)^{m'}V^\beta u\,V^\alpha v\big)\right|\\
 &\qquad\lesssim
 \sum_{\substack{|\gamma|+|\delta|=m'-1\\|\gamma|,|\delta|\le2}}
 \int |VF|\,|V^\gamma u|\,|V^\delta v| .
 \end{aligned}
\end{equation}

\smallskip
\proofstep{2}{Weighted kernel bounds}
For $j=|B|$, put $d_0=d_2=2$ and $d_1=1$. By \eqref{eq:vol-chart-phase}--\eqref{eq:vol-chart-growth} and Lemma~\ref{lem:vol-mixed}, for $d=t-s>0$ and some $a>0$,
\begin{equation}\label{eq:volterra-joint}
 \frac{|L_B|}{s}+|\nabla_y L_B|+|\mathfrak D L_B|
 \lesssim\theta\kappa^{2+d_j-j}d^{d_j-1}e^{-aI(s,t)},
 \qquad I(s,t)=\int_s^t P_v\dd v .
\end{equation}

Set $G_N(s,d)=(1+P_s d)^{-N}$. On intervals of length $2d$ containing $s$, all scale ratios are $O((1+\tau d)^C)$ by \eqref{eq:vol-chart-ratio}. Over subintervals of total length $d$, the integrals of $P$ thus sum to at least $c(\tau d+P_s d/(1+\tau d)^C)$. Hence products of the exponentials in \eqref{eq:volterra-joint} are $O_N(G_N(s,d))$ even with fixed powers of the scale ratios. Schur's test for $\sqrt{P_sP_t}\,G_N(s,|s-t|)$ gives
\begin{equation}\label{eq:volterra-Schur}
 \iiint G_N(s,|s-t|)|\mathcal W_s||\mathcal W_t|\dd s\dd t\dd y
 \lesssim\int P^{-1}|\mathcal W|^2 .
\end{equation}
For $E$ and $E^\flat$, we use $\min(s,t)/(s+h)\le1$ in \eqref{eq:volterra-joint} and estimate the derivatives of $W_t$ in terms of $|\mathcal W_t|$. The kernel is bounded in absolute value by
\begin{equation*}
 C_N\theta\kappa^2d^{d_j-1}P_s^{d_j}G_N(s,d)\lesssim C_N\theta\kappa^2P_sG_{N-d_j}(s,d).
\end{equation*}
Thus, for $a\in\R$,
\begin{equation}\label{eq:energy-E}
 \|P^a(s+h)^{-1}(EW,E^\flat W)\|_2\le C_a\theta\kappa^2\|P^a\mathcal W\|_2 .
\end{equation}
Derivatives falling on $J^{-1/2}$ cost one power less of $P$ since $|\nabla J|\lesssim\theta$ and $|D^2J|\lesssim\theta/s\lesssim P$ on the support. By \eqref{eq:vol-mixed-bounds} and \eqref{eq:weak-coefficient}, the weighted kernels of $\mathcal U_T$ and $\mathcal K_{\widetilde b^i}$ are bounded by $C_N\kappa^2G_N(s,d)$ and $C_N\theta\kappa^2dG_N(s,d)$, respectively. Applying Schur's test to these errors and \eqref{eq:Rv} yields
\begin{equation}\label{eq:remainder-t}
 \|(\mathcal T_{\widetilde\phi}-\mathcal D-E)W\|_2
 \lesssim\kappa^2\|P^{-1}\mathcal W\|_2\lesssim\|P\mathcal W\|_2 .
\end{equation}

Retaining the factor $s$ in \eqref{eq:volterra-joint} gives
\begin{equation}\label{eq:forward-low}
 \left\|\sum_B\int_s^{s_*}|L_B(s,t)(D^-)^B W_t|\dd t\right\|_{2;\{s\le40/\tau\}}
 \lesssim\theta\kappa^2\tau^{-1}\|\mathcal W\|_2 .
\end{equation}

\smallskip
\proofstep{3}{Estimate of the cross terms}
We prove
\begin{equation}\label{eq:cross-main}
 |(\mathcal D W,EW)-(\mathcal D^*W,E^\flat W)|
 \lesssim\theta\kappa^2\int P|\mathcal W|^2\lesssim\theta\eta_0^2\tau\|P\mathcal W\|_2^2 .
\end{equation}

We expand the principal terms of $\mathcal D$ and $(D^-)^B$ as polynomials in the derivatives,
\begin{align*}
 \sum_\alpha p_\alpha\xi^\alpha
 &=J^{-1}A(\xi-\nabla\widetilde\phi)\cdot(\xi-\nabla\widetilde\phi)+U_\lambda,\\
 \sum_\beta c_{B,\beta}\xi_y^\beta&=(\xi_y-\nabla_y\widetilde\phi)^B .
\end{align*}
For $\mathcal D^*$ and $(-D^+)^B$, we replace $\xi$ by $-\xi$. By \eqref{eq:vol-analytic-a} and \eqref{eq:vol-chart-phase},
\begin{equation*}
 |p_\alpha|+(s+h)|\nabla p_\alpha|\lesssim P_s^{2-|\alpha|},\qquad
 |c_{B,\beta}|+(s+h)|\nabla c_{B,\beta}|\lesssim P_s^{j-|\beta|}.
\end{equation*}
At height $s$, the omitted terms in $\mathcal D,\mathcal D^*$ are $O(P_s|\mathcal W_s|/(s+h))$ and the omitted Hessian terms for $j=2$ have the same bound. As in Step~2, we use $\min(s,t)/(s+h)\le1$ in \eqref{eq:volterra-joint}. The omitted terms thus contribute at most $C\theta\kappa^2\int P|\mathcal W|^2$.

For $s<t$, interchanging $p_\alpha(t)c_{B,\beta}(s)$ with $p_\alpha(s)c_{B,\beta}(t)$ in $(\mathcal D^*W,E^\flat W)$ costs a factor $O(d/(s+h))$ relative to the scale bounds. The sign $(-1)^{m'}$ allows us to apply \eqref{eq:exchange-rule} to $W_s,W_t$ with $V=(\nabla_y,\mathfrak D)$ tangent to $s=t$ and $F=L_B(s,t)p_\alpha(s)c_{B,\beta}(t)$. By \eqref{eq:volterra-joint},
\begin{equation*}
 |VF|\le C_N\theta\kappa^2d^{d_j-1}P_s^{2+d_j-m'}G_N(s,d).
\end{equation*}
Estimating the derivatives of $W_s$ and $W_t$, we bound the sum of the error kernels by
\begin{equation*}
 C_N\theta\kappa^2\big(d^{d_j}P_s^{2+d_j}+d^{d_j-1}P_s^{1+d_j}\big)G_N(s,d)
 \lesssim C_N\theta\kappa^2P_s^2G_{N-d_j}(s,d).
\end{equation*}
Applying \eqref{eq:volterra-Schur} to $P\mathcal W$ proves \eqref{eq:cross-main}.

\smallskip
\proofstep{4}{Difference of the squared norms}
In $\|EW\|_2^2$, we change variables from $\rho<\min(s,t)$ to $\rho'=s+t-\rho$. In $\|E^\flat W\|_2^2$, we interchange $B$ and $B'$. Since $s,t\le1/5$ on the support of $W$, we have $s+t<s_*$. Set
\begin{equation*}
 K=L_B(\rho,s)L_{B'}(\rho,t),\quad
 d_\rho=|s+t-2\rho|,\quad j=|B|,\quad l=|B'|,\quad d_*=d_j+d_l .
\end{equation*}
Translating $[\rho,s]$ by $t-\rho$ and $[\rho,t]$ by $s-\rho$ in \eqref{eq:volterra-joint} gives, with $C_N'=C_N\theta^2\kappa^4$,
\begin{align}
 |K|+\rho|\nabla_y K|
 &\le C_N'\rho^2 d_\rho^{d_*-2}P_s^{d_*-j-l}G_N(s,d_\rho),\notag\\
 |K-L_B(t,\rho')L_{B'}(s,\rho')|
 &\le C_N' d_\rho^{d_*-1}P_s^{d_*-j-l}G_N(s,d_\rho).\label{eq:volterra-reflection}
\end{align}
On the remaining range $\rho'\ge s+t$, the reflected product alone satisfies the second bound with $d_{\rho'}=2\rho'-s-t\ge s+t$ in place of $d_\rho$.

As in Step~3, the Hessian errors and the interchange of coefficients cost factors $1/(P_s(\rho+h))$ and $d_\rho/(\rho+h)$, respectively, up to scale ratios. For the common kernel, we use \eqref{eq:exchange-rule} with $V=\nabla_y$ and $F=Kc_{B,\alpha}(s)c_{B',\beta}(t)$. By \eqref{eq:volterra-reflection},
\begin{equation*}
 |\nabla_y F|\le C_N' d_\rho^{d_*-2}P_s^{d_*-m'}G_N(s,d_\rho).
\end{equation*}
The derivative bounds for $W_s$ and $W_t$ give an error of at most
$C_N' d_\rho^{b-1}P_s^bG_N(s,d_\rho)|\mathcal W_s||\mathcal W_t|$
with $b=d_*-1$ or $d_*$. Since $b>0$ and $d_\rho\ge|s-t|$, integrating in $\rho$ or $\rho'$ gives
\begin{equation*}
 \int_{|s-t|}^\infty v^{b-1}P_s^b G_N(s,v)\dd v\lesssim G_{N-b}(s,|s-t|).
\end{equation*}
Thus \eqref{eq:volterra-Schur} yields
\begin{equation}\label{eq:volterra-self}
 \left|\|EW\|_2^2-\|E^\flat W\|_2^2\right|
 \lesssim\theta^2\kappa^4\int P^{-1}|\mathcal W|^2
 \lesssim\theta^2\eta_0^4\tau\|P\mathcal W\|_2^2 .
\end{equation}

\smallskip
\proofstep{5}{The differential part and absorption}
Under $w_0\circ\Phi=J^{-1/2}W$, the operators $S_0,B_0$ become $S_x=\Delta+P^2+U_\lambda$ and $B_x=-2\nabla\phi\cdot\nabla-\Delta\phi$. The norms in the two coordinate systems are equivalent by \eqref{eq:vol-analytic-a} and $s^{-1}\lesssim P$ on the support. Integration by parts using $|\nabla P^{-2}|\lesssim P^{-1}$ gives
$\|P^{-1}D^2w_0\|_2\lesssim\|P^{-1}\Delta w_0\|_2+\|\nabla w_0\|_2$.
Since $|U_\lambda|\lesssim P^2$, $Q\gtrsim\tau$ and $S_0=S_1-E_+$, absorbing $\|P^{-1}E_+W\|_2\lesssim\eta_0^2\|P\mathcal W\|_2$ from \eqref{eq:energy-E} gives
\begin{equation}\label{eq:vell}
 \sqrt\tau\|P\mathcal W\|_2\le C\big(\|\sqrt Q(PW,\nabla_z W)\|_2+\tau^{-1/2}\|S_1 W\|_2\big).
\end{equation}

We repeat the commutator calculation in Lemma~\ref{lem:bulk} with $H=D^2\phi$ and $a=H(e,e)-cQ/2$. By \eqref{eq:scales-strong}, $|\nabla U_\lambda|\lesssim\theta\kappa^2$ and $PQ\gtrsim\tau^2$,
\begin{equation}\label{eq:va}
 \begin{gathered}
 |a|+|H|\lesssim\min\{\epsilon P\sqrt Q,\,P/(s+h)\},\qquad
 |\nabla a|\lesssim\epsilon PQ,\\
 |\Delta^2\phi|+2|\nabla\phi\cdot\nabla U_\lambda|\lesssim(\epsilon+\eta_0^2)QP^2 .
 \end{gathered}
\end{equation}
Since $|U_\lambda|\lesssim\theta\kappa^2s$, \eqref{eq:two} gives $H+aI\ge cQI/2$ on $e^\perp$ and
\begin{equation*}
 H(\nabla\phi,\nabla\phi)-a(P^2+U_\lambda)
 \ge cQP^2/2-C\kappa^2P\ge cQP^2/4 .
\end{equation*}
To bound the errors, we integrate $aw_0S_xw_0$ by parts and use $2Pe\cdot\nabla w_0=-B_xw_0-\Delta\phi\,w_0$. Substituting $S_0=S_1-E_+$ and $B_0=B_1-E_-$, we obtain from \eqref{eq:va} and \eqref{eq:energy-E}
\begin{align*}
 \left|\int a\big(|\nabla w_0|^2-(P^2+U_\lambda)w_0^2\big)\right|
 &\lesssim\epsilon\big(\|\sqrt Q(PW,\nabla_z W)\|_2^2+\|S_1W\|_2^2\big)\\
 &\quad+\eta_0^2\sqrt\tau\|\sqrt Q\,PW\|_2\|P\mathcal W\|_2,\\
 \left\|\frac{|H|+Q}{\sqrt Q}\,e\cdot\nabla w_0\right\|_2
 &\lesssim\epsilon\|B_1W\|_2+\eta_0^2\sqrt\tau\|P\mathcal W\|_2
   +\epsilon^2\|\sqrt Q\,PW\|_2 .
\end{align*}
Completing the square in the $e$-direction and using \eqref{eq:cross-main} and \eqref{eq:volterra-self} in Step~1 gives
\begin{align*}
 \|(\mathcal D+E)W\|_2^2
 &\ge\tfrac12\big(\|S_1W\|_2^2+\|B_1W\|_2^2\big)
   +(c'-C\epsilon-C\eta_0^2)\|\sqrt Q(PW,\nabla_z W)\|_2^2\\
 &\quad -C\eta_0^2\tau\|P\mathcal W\|_2^2.
\end{align*}
Choose $\epsilon$ and then $\eta_0$ small enough to absorb the last term by \eqref{eq:vell}. The remainder in \eqref{eq:remainder-t} is bounded by $C\|P\mathcal W\|_2$ and is absorbed for large $\tau$.
\end{proof}

\begin{proof}[Proof of Theorem~\ref{thm:carleman-annulus}]
We first work in the chart of Proposition~\ref{prop:boundary-comparison} with $\supp w\subset B_{1/8}\cap\overline G$ and let $v=Tw$ solve \eqref{eq:intertwined}. Set $\Sigma_d=\{s\le d\}$ and identify physical sets with their pullbacks under $\Phi$. By \eqref{eq:vol-chart-phase}, on each measurable subset $D'$ of the cylinder,
\begin{equation}\label{eq:strip-norms}
 \|P e^{\widetilde\phi}(Pw,\nabla_z w)\|_{2;D'}\asymp
 \|P(Pe^\phi w,\nabla(e^\phi w))\|_{2;\Phi(D')} .
\end{equation}
Given $\epsilon_3>0$, we choose the parameters as in Proposition~\ref{prop:boundary-comparison}. In Steps~1--3, we prove
\begin{equation}\label{eq:vfinish}
 \begin{aligned}
 &\|\sqrt Q\, e^{\widetilde\phi}(Pv,\nabla_z v)\|_2+\|P e^{\widetilde\phi}(Pw,\nabla_z w)\|_{2;\Sigma_{40/\tau}}\\
 &\qquad\le C_{\Lambda}\tau^C e^{\epsilon_3\tau+C\kappa^2/\tau}
 \big(\|e^\phi f_0\|_2+\|e^\phi q_0\|_{2;\partial G}\big).
 \end{aligned}
\end{equation}
We then pass from this estimate to \eqref{eq:annbc} on the annulus.

\smallskip
\proofstep{1}{Cutoff in the transformed equation}
Let $\chi(s)$ be nondecreasing, equal to zero for $s\le10/\tau$ and one for $s\ge40/\tau$, with $|\chi^{(j)}|\lesssim\tau^j$, $j=1,2$. We apply Proposition~\ref{prop:vnobulk} to $W=J^{1/2}e^{\widetilde\phi}\chi v$. Above the strip, only $J^{1/2}e^{\widetilde\phi}a_0Tf_*$ remains, since the kernels vanish for $t<s$. The local cutoff errors are bounded by $C\|P e^{\widetilde\phi}(Pv,\nabla_z v)\|_{2;\Sigma_{40/\tau}}$.
Since $|\chi(t)-\chi(s)|\le\chi(t)$ for $t\ge s$, the tangential commutators are bounded by the absolute kernels applied to derivatives of $\chi v$. By \eqref{eq:remainder-t} and \eqref{eq:forward-low}, their contribution is $O(\kappa^2\tau^{-1}\|\mathcal W\|_2+\|P\mathcal W\|_2)=O(\|P\mathcal W\|_2)$.
For $[\mathcal R,\chi]$, the intermediate variables lie in $[s,t]$, and $\chi\partial_t v=\partial_t(\chi v)-\chi'v$ adds at most $C\tau\|e^{\widetilde\phi}v\|_{2;\Sigma_{40/\tau}}$. For large $\tau$, we absorb the commutator error into $\sqrt\tau\|P\mathcal W\|_2$ and use $\sqrt Q\lesssim P$ to restore the contribution of the strip. We obtain
\begin{equation}\label{eq:vsplit}
 \|\sqrt Q\, e^{\widetilde\phi}(Pv,\nabla_z v)\|_2\le C\left(\|e^{\widetilde\phi} T f_*\|_2+\|P e^{\widetilde\phi}(Pv,\nabla_z v)\|_{2;\Sigma_{40/\tau}}\right).
\end{equation}

\smallskip
\proofstep{2}{Comparison with the original solution}
For fixed $C_0\ge1$, $s\le C_0S$ and $t\ge s$, \eqref{eq:scales-strong} and \eqref{eq:vol-chart-ratio} give
\begin{equation}\label{eq:vscales}
 \frac{\tau}{\sqrt{Q(y,t)}}\le C_\Lambda(1+\tau(t-s)),\qquad
 \left|\log\frac{P(y,t)}{P(y,s)}\right|\le C(t-s)/h .
\end{equation}
We claim that
\begin{equation}\label{eq:vsmall}
 \|P e^{\widetilde\phi}(P(w-v),\nabla_z (w-v))\|_{2;\Sigma_{C_0 S}}\le C_{\Lambda}\eta_0^2\|\sqrt Q\, e^{\widetilde\phi}(Pv,\nabla_z v)\|_2 .
\end{equation}
Since $w-v=(T_+-I)v$ and $\kappa s\le C_0\Lambda$ on $\Sigma_{C_0 S}$, \eqref{eq:vkernel} gives
\begin{equation*}
 |K_+|+\tau^{-1}|\partial_sK_+|\le C_{\Lambda}\eta_0^2\tau e^{\kappa(t-s)} .
\end{equation*}
The diagonal term $-K_+(s,s)v$ from normal differentiation satisfies \eqref{eq:vsmall}. With $P_s=P(y,s)$ and $I(s,t)$ as in \eqref{eq:volterra-joint}, \eqref{eq:vol-chart-growth} and \eqref{eq:vscales} bound the remaining kernels acting on $\sqrt Q\,e^{\widetilde\phi}(Pv,\nabla_z v)$ by
\begin{equation*}
 C_\Lambda\eta_0^2\frac{P_s}{P_t}(P_s+P_t)e^{-cI(s,t)/2}.
\end{equation*}
For large $\Lambda$, both scale ratios are at most $e^{C(t-s)/h}\le e^{cI(s,t)/8}$. Integration against $P_t\,dt$ and $P_s\,ds$ bounds the row and column integrals, respectively, proving \eqref{eq:vsmall} by Schur's test.

On the whole cylinder, completing the square in $\sqrt{t-s}$ in \eqref{eq:vkernel} and using \eqref{eq:vol-chart-growth} gives
\begin{equation}\label{eq:vdata}
 \|e^{\widetilde\phi} T f_*\|_2\le C(1+\tau^2)e^{C\kappa^2/\tau}\|e^{\widetilde\phi} f_*\|_2 .
\end{equation}

\smallskip
\proofstep{3}{Summation over the boundary balls}
On $B_i=B_S(z_i)$, we have $P\asymp P_i$, $\sqrt Q\gtrsim\tau/\Lambda^{3/2}$ and $s\le C_0 S$. Since $P_i/\tau=N_i/\Lambda$, the triangle inequality gives
\begin{equation}\label{eq:vmicro}
 \begin{aligned}
 \|P e^{\widetilde\phi}(Pw,\nabla_z w)\|_{2;B_i}
 &\le C\Lambda^{1/2}N_i\|\sqrt Q\, e^{\widetilde\phi}(Pv,\nabla_z v)\|_{2;B_i}\\
 &\quad +\|P e^{\widetilde\phi}(P(w-v),\nabla_z (w-v))\|_{2;B_i} .
 \end{aligned}
\end{equation}
By Lemma~\ref{lem:vol-chart}\textup{(i)}, $|\Phi(y,s)-Y(y)|\le(1+C\theta)s$. Thus the $B_{60/\tau}(z_i)$ cover $\supp w\cap\Sigma_{40/\tau}$. Using \eqref{eq:strip-norms}, we multiply \eqref{eq:microestimate} by $P_i$ and sum in $\ell^2$ over $O(\tau^{n-1})$ centers. By the $O(\Lambda^{n-1})$ overlap of the $B_i$, \eqref{eq:vmicro}, \eqref{eq:mastergradient} and \eqref{eq:Ni}, we obtain
\begin{align*}
 \|P e^{\widetilde\phi}(Pw,\nabla_z w)\|_{2;\Sigma_{40/\tau}}&\le\delta_\Lambda \|\sqrt Q\, e^{\widetilde\phi}(Pv,\nabla_z v)\|_2
 + C_\Lambda \|P e^{\widetilde\phi}(P(w-v),\nabla_z (w-v))\|_{2;\Sigma_{C_0 S}}\\
 &\quad + C_{\Lambda}\tau^C e^{\epsilon_3\tau}
 \big(\|e^\phi f_0\|_2+\|e^\phi q_0\|_{2;\partial G}\big),\\
 \delta_\Lambda&=C\Lambda^{(n+2)/2}\sup_{N\ge c'\Lambda}N^{C+1}e^{-c_6N}\longrightarrow0 .
\end{align*}
Take $C_0S\ge40/\tau$. By \eqref{eq:vsmall} and the triangle inequality, the strip norm of $v$ satisfies the same estimate with an error bounded by $C_\Lambda\eta_0^2$ times the left side of \eqref{eq:vsplit}, even outside $\supp w$. Substitution into \eqref{eq:vsplit}, together with \eqref{eq:vdata} for $f_*=(f_0\circ\Phi)/a_0$, leaves a multiple $C\delta_\Lambda+C_\Lambda\eta_0^2$ of its left side. We choose $\Lambda$ large, $\epsilon_2$ small for \eqref{eq:Ni}, then $c_*$ small so that this coefficient is below $1/2$, and finally $\tau$ large. Absorption gives \eqref{eq:vfinish}. For complex functions, we apply the estimate to the real and imaginary parts.

\smallskip
\proofstep{4}{Passage to the annulus}
Set $W_0=e^{\tau\varphi_0}w$. For small $c_*$ and large $\tau$, we apply \eqref{eq:l2bulk} with $\phi=\tau\varphi_0$, $P=Q=\tau$ to $W_0$ cut off between distances $10/\tau$ and $20/\tau$ from $\partial G$. Estimating the cutoff commutator and dividing by $\tau$ gives
\begin{equation}\label{eq:annular-strong}
 \begin{aligned}
 \sqrt\tau\|(W_0,\tau^{-1}\nabla W_0)\|_2
 &\le C\big(\|e^{\tau\varphi_0}f_0\|_2+\|e^{\tau\varphi_0}q_0\|_{2;\partial G}\big)\\
 &\quad +C\|(\tau W_0,\nabla W_0)\|_{2;\{\dist(x,\partial G)<20/\tau\}} .
 \end{aligned}
\end{equation}
We take a $1/\tau$-net of the nearest-point projection of $\supp w\cap\{\dist(x,\partial G)<20/\tau\}$ onto $\partial G$. At each center $z$, we rotate $\nu(z)$ to $-e_n$ and set $x=z+r_0X$, $\tau'=r_0\tau$, $\kappa'=r_0\kappa$ with $0<4r_0<\dist(\mathcal U',\partial\mathcal U)$ fixed and sufficiently small. By \eqref{eq:carleman-mass}, $r_0^\alpha\int_{B_{4r_0}(z)\cap\partial G}g_-^p\le r_0^\alpha c_*\tau^{1+\alpha}=(c_*/r_0)(\tau')^{1+\alpha}$ and $(\kappa')^2\le c_*(\tau')^2$. Thus \eqref{eq:vfinish} applies to cutoffs in $B_{1/8}$ after decreasing $c_*$ and increasing $\tau_0$ in terms of $r_0$. With $e_0=\nabla\varphi_0(z)$, the local weight $\phi$ shifted by $\tau\varphi_0(z)$ differs from $\tau\varphi_0(x)$ by
\begin{equation*}
 a\tau'(-t+t^2/8-\delta_0 |X|^2)+O(r_0\tau' |X|^2)+F_0+F,
 \qquad t=X_n .
\end{equation*}
For $X\in K$ with $|X|\le1/8$, $t=\widetilde s+O(\theta |X|^2)$. The quadratic contribution is at most $-c\tau'(\widetilde s+|X|^2)$ for sufficiently small $\theta$. By \eqref{eq:mastercollar} and $0\le F\le\epsilon_2\tau'$, we choose $r_0,c_2,\epsilon_2$ sufficiently small to obtain a gap $-c'\tau'$ on $1/16\le|X|\le1/8$ and an upper bound $\epsilon_4\tau/8$ on $K\cap\overline B_{1/8}$. On $|x-z|\le30/\tau$, we have $\widetilde s+|X|\lesssim1/\tau'$, $|F_0|\lesssim c_2\tau'(h+\widetilde s)\lesssim C_{\Lambda}$, and $F\ge0$, so the difference is at least $-C_{\Lambda}$.
We use a cutoff equal to one in $B_{1/16}$. By Lemma~\ref{lem:vol-chart}\textup{(i)}, $B_{30/\tau}(z)\cap G$ lies in the rescaled strip $s\le40/\tau'$. We choose $\epsilon_3\ll\min(c',\epsilon_4)$, then $c_*$ so small that $C(\kappa')^2/\tau'\le\epsilon_3\tau'$. As in \eqref{eq:microestimate}, the cutoff and trace estimates at scale $r_0$ give
\begin{align*}
 \|(\tau W_0,\nabla W_0)\|_{2;B_{30/\tau}(z)}
 &\le C\tau^C e^{-c'\tau'/2}\|(\tau W_0,\nabla W_0)\|_2\\
 &\quad+C\tau^C e^{\epsilon_4\tau/2}
 \big(\|e^{\tau\varphi_0}f_0\|_2+\|e^{\tau\varphi_0}q_0\|_{2;\partial G}\big).
\end{align*}
We sum over $O(\tau^{n-1})$ centers and substitute into \eqref{eq:annular-strong}. The factor $e^{-c'\tau r_0/2}$ allows us to absorb the first term, and the polynomial loss in the second is absorbed by $e^{\epsilon_4\tau/2}$. This proves \eqref{eq:annbc}.
\end{proof}

\section{Proof of Theorem~\ref*{th:multi}}\label{sec:proof1}
Set
\begin{equation*}
 N=1+\sqrt{|\lambda|}+\|\mu_-\|_p^{\gamma_p},\qquad
 \delta_p=1-\frac{1}{p-n+2},\qquad
 \calS(r)=1+r^{\delta_p} N
\end{equation*}
with $\delta_p=1$ when $p=\infty$. For $0<r\le1$, set $a=\frac{1}{2}(1+\frac{n-1}{p})$.
In the coordinates of Section~\ref{sec:carleman}, H\"older's inequality and interpolation between the multiplicative $L^2$ trace inequality and the critical Sobolev trace inequality give
\begin{equation*}
 \int_{\partial G}g_-|w|^2
 \le C\|g_-\|_p\|w\|_{H^1(G)}^{2a}\|w\|_2^{2-2a},
 \qquad \|g_-\|_p^{\frac{1}{1-a}}
 =r^2\|\mu_-\|_p^{2\gamma_p/\delta_p}\le\calS(r)^{2/\delta_p}.
\end{equation*}
Thus, for $w$ in the form domain, Young's inequality gives
\begin{equation}\label{eq:coerce}
 \int_G|\nabla w|^2+\int_{\partial G}g|w|^2
 \ge \tfrac12\|\nabla w\|_2^2-C\calS(r)^{2/\delta_p}\|w\|_2^2 .
\end{equation}
Testing the rescaled equation with $\chi^2U$ and applying \eqref{eq:coerce} to $\chi U$, we obtain
\begin{equation}\label{eq:cac}
 \|\nabla(\chi U)\|_2\le C\big(\|U\nabla\chi\|_2+\calS(r)^{1/\delta_p}\|\chi U\|_2\big)
\end{equation}
for every localized Lipschitz cutoff.

For $z\in\overline\Omega$, set
\begin{equation*}
 M_z(r)=\|u\|_{L^2(B_r(z)\cap\Omega)},\qquad
 D_z(r)=\log\frac{M_z(2r)}{M_z(r)}.
\end{equation*}
We call $D_z(r)$ the \emph{doubling index} of $u$ at $z$.
Using the Carleman estimates from Section~\ref{sec:carleman}, we establish the following three-ball inequalities.

\begin{proposition}\label{prop:growth}
As in Theorem~\ref{th:multi}, assume that $\mu_+\in L^1(\partial\Omega)$ and $\mu_-\in L^p(\partial\Omega)$ for some $n-1<p\le\infty$.
Let $u\in\mathcal V\setminus\{0\}$ be a real-valued weak solution of \eqref{eq:model} with $\lambda\in\R$.

For each $\epsilon>0$, there exist $r_\epsilon,C_\epsilon>0$ depending only on $\Omega,n,p,\epsilon$ such that for every $z\in\partial\Omega$ and $0<r\le r_\epsilon$,
\begin{equation}\label{eq:near}
 D_z(r)\le(1+\epsilon)D_z(2r)+C_\epsilon\calS(r).
\end{equation}
Given $0<a_1<a_2<a_3$ and $\iota>0$, there exist $r_0,C>0$ and $\theta\in(0,1)$ depending only on $\Omega,n,p,a_1,a_2,a_3,\iota$ such that for every $0<r\le r_0$ and $z\in\Omega$ with $\dist(z,\partial\Omega)\ge\iota r$,
\begin{equation}\label{eq:off}
 M_z(a_2r)\le e^{C\calS(r)} M_z(a_1r)^\theta M_z(a_3r)^{1-\theta}.
\end{equation}
\end{proposition}
\begin{proof}
We rescale by $r$ about $z$, taking $(a_1,a_2,a_3)=(1,2,4)$ when $z\in\partial\Omega$. On $\mathcal U=\{a<|x|<a_3\}$ with $0<a<a_1$, set
\begin{equation*}
 \varphi_0=t+\zeta t^2,\qquad t=-\log|x-x_*|,\qquad
 x_*=\begin{cases}
 -\xi_0\nu(0), & z\in\partial\Omega,\\
 0, & z\in\Omega,
 \end{cases}
\end{equation*}
where $0<\xi_0<a/2$ and $\zeta>0$ is sufficiently small. Then $|\nabla\varphi_0|\asymp1$ and the left side of \eqref{eq:two} equals $2\zeta/|x-x_*|^2$. On $\partial G\cap\mathcal U$, $C^{1,1}$ regularity gives $(x-x_*)\cdot\nu(x)\ge\xi_0-Cr$ for boundary centers and $\ge\iota-Cr$ for interior centers. Hence $\partial_\nu\varphi_0\le-c<0$ for small $r$.

Let $\chi$ be a radial cutoff supported in $a_1-2h<|x|<a_3-h$ and equal to one on $a_1-h\le|x|\le a_3-2h$, with $h>0$ small. Let $m_1,m_3$ be the respective maxima of $\varphi_0$ on the two transition regions, each enlarged by $h/4$ on both sides, and let $m_*$ be its minimum on $a_1\le|x|\le a_2$.

Take $\tau\ge C\calS(r)$ with $C$ sufficiently large. For $p=\infty$, set $\phi=\tau\varphi_0$ and $P=Q=\tau$. Then
\begin{equation*}
 \|g_-\|_{L^{n-1}(B_{1/\tau}(x)\cap\partial G)}
 \le \frac{C_\Omega}{\tau}\|g_-\|_\infty
 \le \frac{C_\Omega r}{\tau}\|\mu_-\|_\infty\le\epsilon_*
 \qquad (x\in\Gamma).
\end{equation*}
Thus \eqref{eq:smallballs} holds and Theorem~\ref{thm:carleman} gives \eqref{eq:bc}.
For $p<\infty$, scaling gives \eqref{eq:carleman-mass}, so we apply \eqref{eq:annbc} with $\epsilon_4=\epsilon_1>0$. If the annulus is disjoint from $\partial G$, we use \eqref{eq:bulk}.

For $w=\chi U$, we have $f_0=[\Delta,\chi]U$ and $q_0=U\partial_\nu\chi$.
Following the cutoff argument in~\cite{DZ26}, we use \eqref{eq:cac} on the two transition regions and the $L^2$ trace inequality to control $q_0$.
Dividing by $e^{\tau m_*}$ and using $\calS(r)^{1/\delta_p}\le C_{\epsilon_1}e^{\epsilon_1\tau}$ gives
\begin{equation*}
 M_z(a_2r)\le C\big(e^{A\tau}M_z(a_1r)+e^{-B\tau}M_z(a_3r)\big),
\end{equation*}
where $A=m_1-m_*+2\epsilon_1$ and $B=m_*-m_3-2\epsilon_1$. As $h,|x_*|,\zeta,\epsilon_1\to0$, the gaps $A,B$ tend to $\log(a_2/a_1),\log(a_3/a_2)$, respectively. We choose the parameters so that both gaps are positive and, at boundary centers, $A/B\le1+\epsilon$. The choice
$\tau=C\calS(r)+\frac{1}{A+B}\log\frac{M_z(a_3r)}{M_z(a_1r)}$
gives \eqref{eq:off} with $\theta=B/(A+B)$ in both cases. At boundary centers, taking logarithms yields \eqref{eq:near}.
\end{proof}

We subdivide the boundary columns in the coordinates of Lemma~\ref{lem:vol-chart}. For a closed cube $Q'\subset\R^{n-1}$ of side length $\ell$ and center $y_Q$, set
\begin{equation*}
 Q=\Phi(Q'\times(0,\ell]),\qquad z_Q=\Phi(y_Q,0).
\end{equation*}
Fix $A_0$ large enough that $B_{A_0\ell/4}(z_Q)$ contains a fixed enlargement of the column $Q$. Set
\begin{equation*}
 I(Q)=\sup_{y\in Q'}D_{\Phi(y,0)}(A_0\ell),\quad
 B_Q=\ell^{\delta_p} N,\quad S=M_{z_Q}(2A_0\ell).
\end{equation*}
For a dyadic integer $m\ge2$, we partition $Q'$ into cubes $q'$ of side length $\ell/m$ and form the subcolumns $q=\Phi(q'\times(0,\ell/m])$. At boundary centers $z$, we iterate \eqref{eq:near} with $(1+\epsilon)^{\log_2m}\le1+\varrho$ and use $\calS(s)\le C(1+B_Q)$ for $s\le A_0\ell$. This gives
\begin{align}
 D_z(A_0\ell/m)&\le(1+\varrho) D_z(2^j A_0\ell/m)+C_{m,\varrho}(1+B_Q),
 \qquad 0\le j\le\log_2m,\label{eq:finite}\\
 I(q)&\le(1+\varrho)I(Q)+C_{m,\varrho}(1+B_Q).\label{eq:child}
\end{align}
Telescoping at $z_Q$ over the fixed radii between $c\ell$ and $2A_0\ell$ gives, for each sufficiently small fixed $c>0$ and some $C_c$ independent of $m$,
\begin{equation}\label{eq:mass}
 M_{z_Q}(c\ell)\ge e^{-C_c(1+I(Q)+B_Q)} S .
\end{equation}

\begin{lemma}[Interior nodal measure]\label{lem:row}
For fixed $m$, the nodal measure in the part of $Q$ above height $\ell/m$ is at most
$C_m\ell^{n-1}(1+I(Q)+B_Q)$.
\end{lemma}
\begin{proof}
For $B=B_r(z)$ with $16B\Subset\Omega$, $H(x,t)=u(x)F_\lambda(t)$ is harmonic, where $F_\lambda(t)=e^{\sqrt{\lambda_+}t}\cos(\sqrt{\lambda_-}t)$.
Integration gives $\frac{s}{2}\le\int_{-s}^s F_\lambda(t)^2\,dt\le 2s e^{2s\sqrt{|\lambda|}}$ for $s>0$.
Since $(Z(u)\cap B)\times(-r,r)\subset Z(H)\cap B_{2r}(z,0)$, the interior nodal estimate of Donnelly and Fefferman, as stated in~\cite{LMNN}, gives
\begin{equation*}
 \HH^{n-1}(Z(u)\cap B)\le C r^{n-1}
 \left(1+r\sqrt{|\lambda|}+\log\frac{M_z(16r)}{M_z(r)}\right).
\end{equation*}
The part of $Q$ above height $\ell/m$ can be covered by $O_m(1)$ such balls with $r=c_m\ell$ and $256B\Subset\Omega\cap B_{A_0\ell}(z_Q)$.
Applying \eqref{eq:off} at the radii $r,A_0\ell/2,A_0\ell$ and using \eqref{eq:mass}, we obtain $\log(S/M_z(r))\le C_m(1+I(Q)+B_Q)$.
The result follows by summing over this cover, since $M_z(16r)\le S$ and $\ell\sqrt{|\lambda|}\le B_Q$.
\end{proof}

\begin{lemma}[Large doubling index]\label{lem:high}
There exist a dyadic integer $m_1$ and a constant $N_*>0$ such that, whenever $I(Q)>N_*(1+B_Q)$, we have $I(q)\le I(Q)/2$ for at least one subcolumn $q$ of side length $\ell/m_1$.
\end{lemma}
\begin{proof}
We use the cutoff argument of~\cite{LTY} for Logunov's hyperplane lemma~\cite{Logunov}. We rescale by $\ell$ about $z_Q$ and let $d_G$ denote the signed distance to $\partial G$, positive in $G$. For fixed small $b,c_2>0$, set
\begin{equation*}
 E_m=B_{4b}\cap\{c_2/(2m)<d_G<4c_2/m\},\qquad
 W_m=B_{2b}\cap\{d_G>c_2/m\}.
\end{equation*}
Fix a ball $B_*\Subset B_b\cap G$ whose radius and distance to $\partial G$ are comparable to $b$. For sufficiently large $m$, if $\|U\|_{2;W_m}\le1$ and $m^2\|U\|_{2;E_m}\le1$, then
\begin{equation}\label{eq:band-transfer}
 \|U\|_{2;B_*}\le C e^{C\ell\sqrt{|\lambda|}}
 \big(m^2\|U\|_{2;E_m}\big)^\beta
\end{equation}
with $C,\beta>0$ independent of $m$.

To prove \eqref{eq:band-transfer}, we extend $H_0=\chi U(x)F_\lambda(\ell t)$ by zero to $B_{2b}\subset\R^{n+1}$, where $\chi$ increases from zero to one on $c_2/m<d_G<2c_2/m$ and $|\nabla\chi|\le Cm$. We solve $\Delta w=\Delta H_0$ with zero Dirichlet data in $B_{2b}$. The interior Caccioppoli inequality on the band gives
\begin{equation*}
 \|w\|_{H^1}\le C\|\Delta H_0\|_{H^{-1}}
 \le C e^{C\ell\sqrt{|\lambda|}}m^2\|U\|_{2;E_m}.
\end{equation*}
We apply the three-ball inequality to $H_0-w$ along a fixed chain of balls from an exterior ball where $H_0=0$ to $B_*\times(-c,c)$ for a small fixed $c>0$. Since $\|H_0\|_2\le Ce^{C\ell\sqrt{|\lambda|}}$, we add back $w$ and use $\int_{-c}^c F_\lambda(\ell t)^2\,dt\ge c/2$ from the proof of Lemma~\ref{lem:row} to obtain \eqref{eq:band-transfer}.

We normalize so that $\|U\|_{2;B_{2A_0}\cap G}=1$. Set $I=I(Q)$ and suppose $I(q)>I/2$ for every subcolumn $q$. Then each base contains a point $z$ with $D_z(A_0\ell/m)>I/2$. For $I\ge4C_{m,1}(1+B_Q)$, \eqref{eq:finite} with $\varrho=1$ gives a lower bound of $I/8$ for each intermediate index. Telescoping yields $M_z(A_0\ell/m)\le m^{-c_1I}S$ with $c_1=\frac{1}{8\log 2}$. The $m^{n-1}$ rescaled balls cover $E_m$, so $\|U\|_{2;E_m}\le m^{(n-1)/2-c_1I}$. For $c_1I>(n+3)/2$, \eqref{eq:mass}, \eqref{eq:off} and \eqref{eq:band-transfer} give
\begin{equation*}
 e^{-C(1+I+B_Q)}\le\|U\|_{2;B_*}
 \le C e^{CB_Q}m^{\beta((n+3)/2-c_1I)} .
\end{equation*}
We first choose a dyadic integer $m=m_1$ such that $\beta c_1\log m_1>2C+1$ and then take $N_*$ sufficiently large. This contradicts $I>N_*(1+B_Q)$.
\end{proof}

\begin{lemma}[Persistence of sign in a thin layer]\label{lem:thin}
Let $D_R$ denote a tangential disk and set $C(R,h)=D_R\times(0,h)$.
Let $v$ be a real-valued weak solution of the local Robin problem for $-\diver(A\nabla v)=c(x)v$ in $C(2,2)$, with $\|c\|_\infty\le C_0$ and a symmetric, uniformly elliptic coefficient matrix. Assume $\|v\|_{L^2(C(2,2))}\le1$ and that, for every admissible $w$ supported away from the top and lateral faces, we have
\begin{equation}\label{eq:weakenergy}
 \int A\nabla w\cdot\nabla w+\int_{s=0}g w^2
 \ge c_0\int|\nabla w|^2-C_0\int w^2 .
\end{equation}
There exists a constant $c_*>0$ depending only on the structural parameters such that if $0<h< c_*$, $0<a\le1$ and
\begin{equation*}
 v\ge a\ \text{on }D_1\times[h,2h],\qquad
 h(1+|\log a|+|\log h|)\le c_* ,
\end{equation*}
then $v>0$ on $C(1/2,h)$.
\end{lemma}
\begin{proof}
Set $h_j=2^{-j}h$, $a_j=\vartheta^j a$ and $R_0=1$. Suppose $v\ge a_j$ on $D_{R_j}\times[h_j,2h_j]$. For $\chi\in C_c^\infty(D_{R_j})$, we test the equation below $h_j$ with $-\chi^2v_-$, extended by zero above $h_j$. This test function is admissible because its trace vanishes at the top and the weighted trace class is stable under truncation. By \eqref{eq:weakenergy}, we obtain
\begin{equation*}
 \int_{s<h_j}|\nabla(\chi v_-)|^2
 \le C\int_{s<h_j}(|\nabla\chi|^2+\chi^2)v_-^2 .
\end{equation*}
The Poincar\'e inequality in the $s$ variable allows us to absorb the $\chi^2$ term for small $h$, giving
\begin{equation*}
 \|v_-\|_{2;C(r',h_j)}
 \le \frac{C h_j}{R'-r'}\|v_-\|_{2;C(R',h_j)}
 \qquad(r'<R'\le R_j).
\end{equation*}
After $L_j$ iterations of width $C_1h_j$, each with contraction factor at most $1/2$, the norm is at most $2^{-L_j}$. The interior boundedness estimate for the subsolution $v_-$ on balls of radius $h_j/10$, together with $v_-=0$ between $h_j$ and $2h_j$, gives
\begin{equation*}
 v\ge-E_j,\qquad E_j=C h_j^{-n/2}2^{-L_j}
 \quad\text{on }D_{R_j-(C_1L_j+2)h_j}\times[h_j/3,3h_j/2].
\end{equation*}
We apply the inhomogeneous Harnack inequality~\cite{GT} to $v+E_j$ with source term $-c(x)E_j$ along fixed vertical chains of balls starting at $s=h_j$. For $R_{j+1}=R_j-(C_1L_j+4)h_j$, this gives
\begin{equation*}
 v\ge c_1a_j-C_2E_j\quad\text{on }D_{R_{j+1}}\times[h_j/2,h_j].
\end{equation*}
Fix $0<\vartheta<\min(1/2,c_1/2)$ and set $L_j=\lceil C_3(1+|\log a|+|\log h|+j)\rceil$. For sufficiently large $C_3$, we have $C_2E_j\le c_1a_j/2$. Moreover, $\sum_j(R_j-R_{j+1})\le Ch(1+|\log a|+|\log h|)<1/2$ for sufficiently small $c_*$. The claim follows by induction.
\end{proof}

\begin{lemma}[Bounded doubling index]\label{lem:low}
For each finite $N_0$, there is a dyadic integer $m_2$ such that every sufficiently small boundary column $Q$ with $B_Q\le1$ and $I(Q)\le 2N_0$ has a subcolumn of side length $\ell/m_2$ containing no interior zero.
\end{lemma}
\begin{proof}
Otherwise, there are counterexamples with $\ell_j\downarrow0$ and dyadic subdivision factors tending to infinity. We rescale by $\ell_j$ about the center of each base and normalize as in Lemma~\ref{lem:high}. Since $B_Q\le1$, \eqref{eq:coerce} and \eqref{eq:cac} give uniform coercivity and local $H^1$ bounds up to $\{s=0\}$ in the rescaled coordinates. By \eqref{eq:vol-pull-bd} and the bound $\ell_j^2|\lambda_j|\le1$, the rescaled coefficient matrices and potentials converge locally uniformly along a subsequence to a constant block diagonal matrix $A_*$ and a constant $c'$, respectively. By compactness and interior regularity, the rescaled solutions $v_j$ converge weakly in $H^1$ and strongly in $L^2$ on a central half-ball and locally uniformly in its interior. By \eqref{eq:mass}, the limit satisfies
\begin{equation*}
 -\diver(A_*\nabla v_*)=c'v_*,\qquad v_*\not\equiv0.
\end{equation*}

If the trace is nonzero on a set of positive measure in a central disk, let $z$ be a common Lebesgue point of the trace, its square and $\int_0^{s_0}|\partial_s v_*(y,s)|^2\,ds$, with $v_*(z,0)>0$ after a change of sign if necessary. Since
\begin{equation*}
 R^{-n}\int_{D_{2R}(z)\times(0,2R)}
 |v_*(y,s)-v_*(y,0)|^2\,dy\,ds
 \le C R^{2-n}\int_{D_{2R}(z)\times(0,2R)}|\partial_s v_*|^2=O(R),
\end{equation*}
$v_*(z+Ry,Rs)$ converges to $v_*(z,0)$ in $L^2(C(2,2))$ and locally uniformly in the interior. If the trace vanishes on the disk, the odd reflection across the disk is an analytic solution because of the block structure of $A_*$. Uniqueness for the analytic Cauchy problem gives a point where the normal derivative is nonzero. Thus $v_*\ge c s$ in a smaller cylinder after a change of sign if necessary.

In either case, after rescaling to $C(2,2)$ and multiplying by a constant, we have $\|v_*\|_2\le1/2$ and $v_*\ge2c h$ on $D_1\times[h,2h]$ for some $c>0$ and arbitrarily small $h$. In the first case, we fix $h$ before choosing $R$. The coercivity and potential bounds persist under these rescalings. We choose $h$ as in Lemma~\ref{lem:thin} with $a=ch$. By convergence, the lemma applies to the normalized $v_j$ for large $j$. It gives a fixed subcylinder on which the solutions are positive. This subcylinder contains an entire subcolumn, a contradiction.
\end{proof}

\begin{proposition}\label{prop:localarea}
On every sufficiently small boundary column, we have
\begin{equation*}
 \HH^{n-1}(Z(u)\cap Q)\le C\ell^{n-1}(1+I(Q)+B_Q).
\end{equation*}
\end{proposition}
\begin{proof}
Set $I=I(Q)$ and $J_m=m^{n-1}$. Fix $m_1$ as in Lemma~\ref{lem:high}, set $\varrho=(8J_{m_1})^{-1}$ and choose $N_0\ge\max(1,N_*,8J_{m_1}C_{m_1,\varrho})$. Then fix $m_2$ as in Lemma~\ref{lem:low}.

If $I>N_0(1+B_Q)$, we subdivide by $m_1$. One subcolumn $q$ satisfies $I(q)\le I/2$, and each of the others has index at most $I+I/(4J_{m_1})$ by \eqref{eq:child}. Otherwise, we subdivide by $m_2$ when $B_Q\le1$, omitting a subcolumn that contains no zeros, and by $2$ when $B_Q>1$. In the latter two cases, \eqref{eq:child} gives $I(q)\le D_0\max(1,B_Q)$.

As in~\cite{LTY,LMNN}, we set
\begin{equation*}
 W(Q)=\ell^{n-1}(b_0+I+D_*B_Q),\quad
 b_0=1+2J_{m_2}D_0,\quad D_*=1+\frac{2D_0}{1-2^{-\delta_p}} .
\end{equation*}
Since $B_q=m^{-\delta_p}B_Q$, summing over the subcolumns that contain zeros gives
\begin{equation*}
 \frac{W(Q)-\sum_q W(q)}{\ell^{n-1}}\ge
 \begin{cases}
 I/(4J_{m_1}), & I>N_0(1+B_Q),\\
 b_0/J_{m_2}-D_0, & I\le N_0(1+B_Q),\quad B_Q\le1,\\
 \big((1-2^{-\delta_p})D_*-D_0\big)B_Q, & I\le N_0(1+B_Q),\quad B_Q>1 .
 \end{cases}
\end{equation*}
Thus $\sum_q W(q)\le(1-\eta)W(Q)$ for some fixed $\eta>0$. Every interior zero lies above the subcolumns after finitely many subdivisions. Hence Lemma~\ref{lem:row} bounds the nodal measure by $C W(Q)\sum_{j\ge0}(1-\eta)^j$.
\end{proof}

\begin{proof}[Proof of Theorem~\ref{th:multi}]
We normalize so that $\|u\|_{2;\Omega}=1$. For fixed small $r>0$, we cover $\overline\Omega$ by finitely many balls $B_{2r}(z)$ with $\dist(z,\partial\Omega)\ge r$ and $z\in\Omega$. At least one center satisfies $M_z(2r)\ge c$, so \eqref{eq:off} gives $M_z(r/4)\ge e^{-CN}$. By connectedness, iteration along fixed chains of overlapping interior balls gives the same lower bound for any fixed finite family of interior balls.

For some $d_0>0$, finitely many boundary columns cover the layer $\{x\in\Omega:\dist(x,\partial\Omega)<d_0\}$. By compactness, we choose a finite family of interior balls so that each $B_{A_0\ell}(y)$ centered on a column base contains a ball from this family. Thus $I(Q)+B_Q\le CN$ on each such column. Summing the estimate of Proposition~\ref{prop:localarea} over these columns and the interior estimate of Lemma~\ref{lem:row} over a finite cover of the remaining compact set, we obtain $\HH^{n-1}(Z(u))\le CN$.

If $Z(u)\ne\varnothing$, then $u$ cannot be a ground state, since the absolute value of a ground state is also a minimizer and is positive by Harnack's inequality. The min--max principle and the Sobolev trace inequality give, for sufficiently small $\|\mu_-\|_{n-1}$,
\begin{equation*}
 \lambda\ge(1-C\|\mu_-\|_{n-1})\lambda_2^{\mathrm N}(\Omega)-C\|\mu_-\|_{n-1}
 \ge \tfrac12\lambda_2^{\mathrm N}(\Omega)>0,
\end{equation*}
where $\lambda_2^{\mathrm N}$ is the second Neumann eigenvalue. Since $\|\mu_-\|_{n-1}\le C_{\Omega,p}\|\mu_-\|_p$, this lower bound allows us to drop the constant term in $N$, proving \eqref{eq:target}.
For $p=\infty$, \eqref{eq:weakform} with $\varphi=u$ and the multiplicative $L^2$ trace inequality give $\sqrt{\lambda_-}\le C(1+\|\mu_-\|_\infty)$.
If $\lambda<0$ and $Z(u)\ne\varnothing$, the spectral gap above forces $\|\mu_-\|_\infty\ge c_{\Omega,n}>0$, so we may omit $\sqrt{\lambda_-}$ from \eqref{eq:target}.

To prove sharpness in \eqref{eq:target}, we take $B=B_1(0)$. For $\mu=0$, the asymptotics of Bessel function zeros show that the number of nodal spheres is $\asymp\sqrt{\lambda_j}$ in $1/2<|x|<1$ for radial Neumann eigenfunctions with $\lambda_j\to\infty$. This proves that the exponent $1/2$ of $\lambda_+$ is optimal.

To prove the optimality of $\gamma_p$, fix $\lambda\in\R$ and let $m\to\infty$ through integers satisfying $m^2>2|\lambda|$. Let $W=B\cap\{0<\arg(x_1+i x_2)<\pi/m\}$ and let $F$ denote its spherical face. We choose a cap of radius $c/m$ so that the concentric cap of twice the radius lies in $F$. Let $0\le\chi\le1$ be a smooth cutoff supported in the smaller cap and equal to one on the concentric cap of half its radius. For $v\in H^1(W)$ vanishing on the flat faces, set
\begin{equation*}
 \tau_m=\min_{\int_F\chi v^2>0}\frac{\int_W(|\nabla v|^2-\lambda v^2)+\int_F v^2}{\int_F\chi v^2}.
\end{equation*}
The angular Poincar\'e inequality gives $m\|v\|_{2;W}\le\|\nabla v\|_{2;W}$. Hence $m\int_F v^2\lesssim\int_W|\nabla v|^2$ by the multiplicative trace inequality applied to the zero extension of $v$ to $B$. Thus $\tau_m\gtrsim m$. For a cutoff at scale $c/m$ about the center of the cap, the numerator is $O(m^{2-n})$ and the denominator is $\gtrsim m^{1-n}$, so $\tau_m\asymp m$.

Coercivity and compactness of the trace map give a nonnegative minimizer $v_m$, which is positive in $W$ by Harnack's inequality. Its Euler--Lagrange equation is \eqref{eq:model} in $W$ with Robin function $1-\tau_m\chi$ on $F$ and homogeneous Dirichlet data on the flat faces. Extending $v_m$ by odd reflection and $1-\tau_m\chi$ by even reflection, we obtain $u_m$ and $\mu_m$ satisfying \eqref{eq:model} in $B$. The nodal set consists of the intersections of the $m$ reflecting hyperplanes with $B$. Since $(\mu_m)_-$ is supported on $2m$ caps of total area $\asymp m^{2-n}$ and equals $\tau_m-1$ on the concentric caps of half the radius, for $n-1<p\le\infty$ we have
\begin{equation*}
 \HH^{n-1}(Z(u_m))=m\omega_{n-1},\qquad
 \|(\mu_m)_-\|_p\asymp m^{1-(n-2)/p}.
\end{equation*}
Thus $\|(\mu_m)_-\|_p^{\gamma_p}\asymp m$, and any smaller exponent gives $o(m)$ for fixed $\lambda$.
\end{proof}

\section{Proof of Theorem~\ref*{main}\textup{(i)}}\label{sec:proof2}
\begin{proposition}\label{prop:full-critical}
Suppose that
\begin{equation*}
 \mu_+\in L^1(\partial\Omega),\qquad \|\mu_-\|_{L^{n-1}(\partial\Omega)}\le M<M_n.
\end{equation*}
Then every real eigenfunction of \eqref{eq:model} satisfies
\begin{equation}\label{univ}
 \HH^{n-1}(Z(u))\le C_{\Omega,n}\sqrt{|\lambda|}+C_{\Omega,n,M},
\end{equation}
where the constants are independent of $\mu_+$.

The same estimate holds for every $M>0$ provided that $\|\mu\|_{L^{n-1}(\partial\Omega)}\le M$.
\end{proposition}

We prove Proposition~\ref{prop:full-critical} at the end of this section.

\begin{proof}[Proof of Theorem~\ref{main}\textup{(i)}]
By Proposition~\ref{prop:full-critical}, it suffices to bound $k$ in terms of $\Omega,n,M$ when $\lambda=-k^2<0$ and $Z(u)\ne\varnothing$.
The strong maximum principle implies that $u$ changes sign. Testing \eqref{eq:weakform} with $\pm u_\pm\in\mathcal V$ gives
\begin{equation*}
 0<\int_\Omega (|\nabla u_\pm|^2+k^2u_\pm^2)
 \le\int_{\partial\Omega}\mu_- u_\pm^2
 \le\|\mu_-\mathbf 1_{\{u_\pm>0\}}\|_{n-1}\|u_\pm\|_{L^{q_*}(\partial\Omega)}^2.
\end{equation*}
Here $q_*=\frac{2(n-1)}{n-2}$. By \eqref{radius} and~\cite{Esc}, the sharp constant in the homogeneous trace inequality on $\R^n_+$ is $S_n=2^{-\frac{1}{n-1}}M_n$.

Choose $\epsilon>0$ so that $(1+\epsilon)M<M_n$. For a smooth partition $\sum_i\chi_i^2=1$ subordinate to interior balls and sufficiently small boundary charts, Minkowski's inequality in $L^{q_*/2}(\partial\Omega)$ and the sharp half-space trace inequality give, for every $v\in H^1(\Omega)$,
\begin{equation*}
 S_n\|v\|_{L^{q_*}(\partial\Omega)}^2
 \le S_n\sum_i\|\chi_i v\|_{L^{q_*}(\partial\Omega)}^2
 \le (1+\epsilon)\int_\Omega|\nabla v|^2+C_\epsilon\int_\Omega v^2,
\end{equation*}
since $\sum_i|\nabla(\chi_i v)|^2=|\nabla v|^2+v^2\sum_i|\nabla\chi_i|^2$.

If $k^2\ge C_\epsilon$, applying this inequality to $u_+$ and $u_-$ and comparing with the first estimate gives
$\|\mu_-\mathbf 1_{\{u_\pm>0\}}\|_{n-1}\ge S_n/(1+\epsilon)$ for each sign.
Since the two positivity sets on $\partial\Omega$ are disjoint, we obtain
\begin{equation*}
 \|\mu_-\|_{n-1}\ge\frac{2^{\frac{1}{n-1}}S_n}{1+\epsilon}
 =\frac{M_n}{1+\epsilon}>M,
\end{equation*}
a contradiction. Thus $k^2<C_\epsilon$, and \eqref{univ} yields \eqref{below}.
\end{proof}

\medskip
We now prove Proposition~\ref{prop:full-critical}.
In a half-ball with Robin coefficient $g$ on the flat face $\Gamma$, we consider the weak equation
\begin{equation}\label{flat}
 \int A\nabla U\cdot\nabla\varphi+\int_\Gamma g U\varphi=\int WU\varphi,
 \qquad A=A^\top,\quad \frac{1}{2} I\le A\le 2I .
\end{equation}
Here $W\in L^\infty$ is real, $g_+\in L^1(\Gamma)$, and $g_-\in L^{n-1}(\Gamma)$.
Assume that $U,\varphi\in H^1$ have traces in $L^2(\Gamma,g_+\,dS)$ and that $\varphi$ is supported away from the spherical boundary.

Let $V=U$ or $U_\pm$ and take a Lipschitz cutoff $0\le\chi\le1$ supported away from the spherical boundary. With test functions $\chi^2U$ and $\pm\chi^2 U_\pm$, respectively, the weak equation and the sharp trace inequality after extension by zero give
\begin{align*}
 \int A\nabla(\chi V)\cdot\nabla(\chi V)+\int_\Gamma g(\chi V)^2
 &=\int (W\chi^2+A\nabla\chi\cdot\nabla\chi)V^2,\\
 \int_\Gamma g_-(\chi V)^2
 &\le S_n^{-1}\|g_-\mathbf1_{\{\chi V\ne0\}}\|_{n-1}\|\nabla(\chi V)\|_2^2 .
\end{align*}
If $h|\nabla\chi|+h^2\|W\|_\infty\le C$ and $\|g_-\|_{n-1;\supp\chi}$ is sufficiently small, we absorb the negative boundary term and apply the multiplicative trace inequality to obtain
\begin{equation}\label{cac}
 h\|\nabla(\chi V)\|_2+h^{\frac{1}{2}}\|\chi V\|_{2;\Gamma}
 \le C\|V\|_{2;\supp\chi}.
\end{equation}
The same estimate holds with $C=C_\eta$ if $A\ge(1-\eta/2)I$ and
$\|g_-\mathbf1_{\{\chi V\ne0\}}\|_{n-1}\le(1-\eta)S_n$ for $0<\eta<1$.

For $\|\mu\|_{n-1}\le M$ with arbitrary $M>0$, we need the following annular estimate.
Take any point of $\Gamma$ as the origin and set $r=|x|$ and $\Gamma_{\rho,8R}=\{x_n=0,\ \rho<r<8R\}$.
\begin{lemma}\label{neck}
Suppose \eqref{flat} holds in the half-annulus $\rho<r<8R$ with $0<10\rho<R$. Let $\tau=m+\frac{n-1}{2}$ for an integer $m\ge0$. There are constants $c>0$, $C$ and $L_1$ depending only on $n$ such that if $\|g\|_{L^{n-1}(\Gamma_{\rho,8R})}\le c$ and
\begin{equation}\label{smoothe}
 (1+\tau)^{L_1}\big(\|A-I\|_{L^\infty(\rho<r<8R)}+
 R^2\|W\|_{L^\infty(\rho<r<8R)}\big)\le c,
\end{equation}
then
\begin{equation}\label{neckineq}
 \|r^{\tau-1} U\|_{2;3\rho<r<4R}
 \le C(1+\tau)^{L_1}\left(
  \frac{(4\rho)^\tau}{\rho}\|U\|_{2;\frac{3\rho}{2}<r<4\rho}
 +\frac{(8R)^\tau}{R}\|U\|_{2;3R<r<8R}\right).
\end{equation}
\end{lemma}
\begin{proof}
Set $H=\Sphere^{n-1}_+$, $E=\partial H$, $X=\R\times H$ and $Y=\R\times E$. In the coordinates $t=\log r$, $\omega=x/r$, let $v=r^{\frac{n-2}{2}}U$ and $\widetilde g(t,\omega)=r g(r\omega)$ for $\omega\in E$.
Extend $\widetilde g$ by zero outside $\log\rho<t<\log(8R)$. Then $\|\widetilde g\|_{L^{n-1}(Y)}=\|g\|_{L^{n-1}(\Gamma_{\rho,8R})}\le c$. For $z$ supported in $\log\rho<t<\log(8R)$, testing \eqref{flat} with $r^{-\frac{n-2}{2}}z$ yields
\begin{equation*}
 \int_X A Dv\cdot Dz+\int_Y \widetilde g v z=\int_X r^2 W v z,\qquad
 Dv=\omega\left(\partial_t-\frac{n-2}{2}\right)v+\nabla_H v.
\end{equation*}
The cross terms in $\int_X Dv\cdot Dz$ integrate to zero in $t$. Conjugating the associated Neumann operator by $e^{\tau t}$ gives $\calL_\tau=-(\partial_t-\tau)^2-\Delta_H+\frac{(n-2)^2}{4}$.

Let $H^{-1}=(H^1(X))^*$. The trace theorem on unit slabs gives a bounded trace map $\T:H^1(X)\to L^{q_*}(Y)$. We claim the uniform estimates
\begin{align}
 \|\calL_\tau^{-1}F\|_{H^1(X)}
 &\le C(1+\tau)\|F\|_{H^{-1}},\label{hilb}\\
 \|\T\calL_\tau^{-1}\T^* f\|_{L^{q_*}(Y)}
 &\le C\|f\|_{L^{q_*'}(Y)}.\label{critical}
\end{align}
Neumann eigenfunctions on $H$ extend evenly across the equator to spherical harmonics. In degree $l$, $\calL_\tau$ has Fourier symbol $s_l^2-(i\xi-\tau)^2$, where $s_l=l+\frac{n-2}{2}$. Since $|s_l-\tau|=|l-m-\frac{1}{2}|\ge\frac{1}{2}$,
\begin{equation*}
 \frac{1+\xi^2+s_l^2}{|s_l^2-(i\xi-\tau)^2|}
 \lesssim\frac{|s_l+\tau+i\xi|}{|s_l-\tau+i\xi|}\le 1+4\tau.
\end{equation*}
This proves \eqref{hilb} by the Neumann expansion and Plancherel's theorem in $t$.

Let $R_l$ denote restriction to $E$ on the degree-$l$ Neumann eigenspace in $L^2(H)$. For $l\ge1$, ellipticity at $h=(l(l+n-2))^{-\frac{1}{2}}$ localizes the even extensions to the unit cosphere. Tacy's hypersurface estimate~\cite{T} and duality give
\begin{equation*}
 \|R_lR_l^*\|_{L^{q_*'}(E)\to L^{q_*}(E)}
 \le \|R_l\|_{2\to q_*}^2\le C(1+l)^{\frac{n-2}{n-1}},
\end{equation*}
which also holds for $l=0$.

Inverting the partial fractions of $(s_l^2-(i\xi-\tau)^2)^{-1}$ on the half-lines where their kernels decay gives a kernel $k_l$ with $|k_l(t)|\le s_l^{-1}e^{-|s_l-\tau|\,|t|}$. The truncated convolution kernel $K_N(t)=\sum_{l=0}^N k_l(t)R_lR_l^*$ of $\T\calL_\tau^{-1}\T^*$ satisfies, for $t\ne0$,
\begin{equation*}
 \|K_N(t)\|_{q_*'\to q_*}
 \lesssim\sum_{l\ge0}(1+l)^{-\frac{1}{n-1}}e^{-|s_l-\tau|\,|t|}
 \le\sum_{j\ge1}j^{-\frac{1}{n-1}}e^{-\frac{j|t|}{4}}
 \lesssim |t|^{-\frac{n-2}{n-1}}.
\end{equation*}
Each value of $|s_l-\tau|$ occurs at most twice, so decreasing rearrangement and integral comparison give the last two bounds. Since $\frac{1}{q_*'}-\frac{1}{q_*}=\frac{1}{n-1}$, the one-dimensional Hardy--Littlewood--Sobolev inequality applied to $\|f(t,\cdot)\|_{L^{q_*'}(E)}$ gives \eqref{critical} uniformly in the truncation. By \eqref{hilb}, the angular partial sums of $\calL_\tau^{-1}\T^* f$ converge in $H^1(X)$ and their traces converge in $L^{q_*}(Y)$.

For $w\in H^1(X)$, set $F=\calL_\tau w+\T^*(\widetilde g\T w)$. Then \eqref{hilb}, \eqref{critical} and H\"older's inequality give
\begin{equation*}
 \|\T w\|_{L^{q_*}(Y)}\le C(1+\tau)\|F\|_{H^{-1}}
      +C\|\widetilde g\|_{n-1}\|\T w\|_{L^{q_*}(Y)}.
\end{equation*}
For small $c$, we absorb the last term and reapply \eqref{hilb} to obtain
\begin{equation}\label{weighted}
 \|w\|_{H^1(X)}\le C(1+\tau)^2\|\calL_\tau w+\T^*(\widetilde g\T w)\|_{H^{-1}}.
\end{equation}

Choose a smooth cutoff $\chi(t)$ equal to one on $3\rho<r<4R$ and supported in $2\rho<r<6R$, with $|\chi'|\le C$. Set $w=e^{\tau t}\chi v$ and $\zeta=e^{\tau t}z$ for $z\in H^1(X)$. Testing the cylinder equation with $\chi\zeta$ and using $A=A^\top$, we obtain
\begin{equation*}
 \langle F,z\rangle
 =\int_X\big((I-A)D(\chi v)\cdot D\zeta+r^2 W\chi v\zeta\big)
 +\int_X\chi' A\omega\cdot(vD\zeta-\zeta Dv).
\end{equation*}
Since $\chi v=e^{-\tau t}w$, \eqref{smoothe} with $L_1=4$ bounds the first integral by
$Cc(1+\tau)^{-2}\|w\|_{H^1}\|z\|_{H^1}$, which can be absorbed in \eqref{weighted}.
Since $|Dv|^2\dd t\dd\omega=|\nabla U|^2\dd x$, \eqref{cac} on $2\rho<r<3\rho$ and $4R<r<6R$ bounds the second integral by $C(1+\tau)\|z\|_{H^1}$ times the sum in parentheses in \eqref{neckineq}. Taking the supremum over $\|z\|_{H^1}=1$ gives \eqref{neckineq} by \eqref{weighted}.
\end{proof}

\medskip
Fix $\delta>0$ so small that $(4\delta)^{1/(n-1)}$ is admissible in \eqref{cac} and Lemma~\ref{neck}.
The next lemma controls local $L^2$ norms away from concentration points.

\begin{lemma}\label{compact}
Let $U_j$ solve \eqref{flat} in $D=B_1^+$ with coefficients $A_j,W_j$ and Robin coefficient $g_j$ on the flat face $\Gamma$. Assume
\begin{equation}\label{seq}
 A_j\to I,\qquad W_j\to W_*\in\R\quad\text{in }L^\infty(D).
\end{equation}
Suppose also that one of the following holds.
\begin{equation*}
 \begin{aligned}
 \textup{(i)}\quad &\omega_j=|g_j|, &\qquad &\sup_j\|\omega_j\|_{n-1}<\infty,\\
 \textup{(ii)}\quad &\omega_j=(g_j)_-, &&\limsup_{j\to\infty}\|\omega_j\|_{n-1}<M_n.
 \end{aligned}
\end{equation*}
After passing to a subsequence, let
\begin{equation*}
 \sigma_j=\omega_j^{n-1}\,dx'\rightharpoonup\sigma\quad\text{on }\overline\Gamma,\qquad
 T=\{p\in\Gamma:\sigma(\{p\})\ge2\delta\}.
\end{equation*}
If $\sup_j\|U_j\|_{L^2(D\setminus B_\beta)}<\infty$ for some $0<\beta<1$, then
\begin{equation*}
 \sup_j\|U_j\|_{L^2(K\cap D)}<\infty
 \qquad\text{for every compact }K\subset (D\cup\Gamma)\setminus T.
\end{equation*}
\end{lemma}

\begin{proof} \textbf{Case (i).}
We argue by induction on the integer $N\ge1$, assuming $\sigma(\{p\})\le N\delta$ for all $p\in\Gamma$.

\smallskip
\proofstep{1}{Localization}
Suppose $\|U_j\|_{L^2(K\cap D)}\to\infty$ along a subsequence for some $K$ as above. For small $s>0$, the balls $B_{10s}(p)$, $p\in T$, are pairwise disjoint and contained in $B_1\setminus K$. Set
\begin{equation*}
 E_s=B_1^+\setminus\bigcup_{p\in T}\overline B_s(p),\qquad
 u_{j,s}=\frac{U_j}{\|U_j\|_{L^2(E_s)}}.
\end{equation*}
For fixed $s$, the denominator tends to infinity, so $\|u_{j,s}\|_{2;\beta<|x|<1}\to0$.
Each point of the open flat face of $E_s$ has a neighborhood $Q$ with $\sigma(\overline Q)<3\delta$, hence $\sigma_j(Q)<4\delta$ eventually. By \eqref{cac} and Rellich's theorem, $u_{j,s}$ is locally precompact in $L^2$ up to this face. By \eqref{seq}, each limit solves $-\Delta u=W_*u$ in $E_s$ and vanishes on the intersection of $D\setminus\overline B_\beta$ with $E_s$. Since $E_s$ is connected, unique continuation gives $u=0$. Thus
\begin{equation*}
 \|u_{j,s}\|_{2;E_{2s}}\to0,\qquad
 \sum_{p\in T}\|u_{j,s}\|_{2;s<|x-p|<2s}^2\to1 .
\end{equation*}
This excludes $T=\varnothing$ and proves the case $N=1$. Assume the result for $N-1$. Since the sum is finite, for some $p\in T$ the $\limsup_j$ of the corresponding summand is at least $1/\#T$ along a sequence $s_k\downarrow0$.

\smallskip
\proofstep{2}{Choice of scales}
Set $\alpha=\sigma(\{p\})$. Choose a closed disk $D'$ in the open base, centered at $p$ and containing no other atom of mass at least $\delta$. Let $\rho_j>0$ be the smallest radius such that
\begin{equation*}
 \max_{y\in D'}\sigma_j(B_{\rho_j}(y))
 =\sigma_j(B_{\rho_j}(p_j))=\alpha-\delta,\qquad p_j=(p_j',0)\in D'.
\end{equation*}
By continuity and $\liminf_j\sigma_j(B_s(p))\ge\alpha$ for every $s>0$, this radius exists for large $j$ and satisfies $\rho_j\to0$. Each limit point of $p_j$ has mass at least $\alpha-\delta\ge\delta$, so $p_j\to p$.

Since $\limsup_j\sigma_j(\overline B_{10s_k}(p))\le\sigma(\overline B_{10s_k}(p))\downarrow\alpha$, Step~1 gives a diagonal subsequence. Relabeling $s_k$ as $R_j$, we obtain
\begin{align*}
 \frac{\rho_j+|p_j-p|}{R_j}&\to0,
 &\sigma_j(B_{8R_j}(p_j))&\le\alpha+\frac{\delta}{2},\\
 \|u_{j,R_j}\|_{L^2(E_{2R_j})}&\to0,
 &\|u_{j,R_j}\|_{2;R_j<|x-p|<2R_j}^2&\ge\frac{1}{2\#T}.
\end{align*}
Set $r=|x-p_j|$. As $|p_j-p|=o(R_j)$, the last two bounds give
\begin{equation}\label{jump}
 \|U_j\|_{2;3R_j<r<8R_j}
 =o\left(\|U_j\|_{2;\frac{R_j}{2}<r<\frac{5R_j}{2}}\right).
\end{equation}
For fixed admissible $\tau$, \eqref{seq} implies \eqref{smoothe} for large $j$, and $\sigma_j(\{\rho_j<r<8R_j\})\le3\delta/2$ by construction. Since $r^{\tau-1}\asymp_\tau R_j^{\tau-1}$ on the inner half-annulus in \eqref{jump}, we absorb the outer term in \eqref{neckineq} to obtain
\begin{equation}\label{allmom}
 \|r^{\tau-1}U_j\|_{2;3\rho_j<r<4R_j}
 \le C_\tau\rho_j^{\tau-1}\|U_j\|_{2;\frac{3\rho_j}{2}<r<4\rho_j}.
\end{equation}

\smallskip
\proofstep{3}{Rescaling and induction}
The right-hand norm in \eqref{allmom} is positive. Set
\begin{equation*}
 V_j(x)=\frac{\rho_j^{n/2}U_j(p_j+\rho_j x)}{\|U_j\|_{2;\frac{3\rho_j}{2}<r<4\rho_j}},\qquad
 \widetilde g_j(x')=\rho_j g_j(p_j'+\rho_j x').
\end{equation*}
Then \eqref{allmom} gives
\begin{equation*}
 \|V_j\|_{2;\frac{3}{2}<|x|<4}=1,\qquad
 \||x|^{\tau-1}V_j\|_{2;3<|x|<\frac{4R_j}{\rho_j}}\le C_\tau.
\end{equation*}
On each fixed half-ball, \eqref{seq} holds with zero limiting potential. Invariance of the critical norm under rescaling gives a diagonal subsequence with
\begin{equation*}
 \widetilde g_j\rightharpoonup\widetilde g_\infty\quad\text{in }L^{n-1}_{\mathrm{loc}},\qquad
 |\widetilde g_j|^{n-1}\dd x'\rightharpoonup\widetilde\sigma.
\end{equation*}
For fixed $y\in\R^{n-1}$ and $0<t<1$, $p_j+\rho_j(y,0)\in D'$ eventually. The choice of $\rho_j$ and the annular bound in Step~2 give
\begin{align*}
 \widetilde\sigma(\{y\})&\le\liminf_j\int_{B_t(y)}|\widetilde g_j|^{n-1}\dd x'\le\alpha-\delta\le(N-1)\delta,\\
 \int_{|x'|>1}|\widetilde g_\infty|^{n-1}\dd x'&\le\widetilde\sigma(\{|x'|>1\})\le3\delta/2 .
\end{align*}
Thus all new concentration points lie in $\overline B_1$.

Let $L\to\infty$ through radii with $\widetilde\sigma(\{|x'|=L\})=0$. For each such $L>8$, the weighted estimate bounds $\|V_j\|_{2;L/2<|x|<L}$ for large $j$, so the induction hypothesis applies on $B_L^+$ by dilation. By \eqref{cac} and a diagonal argument, $V_j\rightharpoonup V$ in $H^1_{\rm loc}$ and $V_j\to V$ in $L^2_{\rm loc}$ in the upper half-space and up to the flat face for $|x'|>1$. Compactness gives strong trace convergence there in $L^{\frac{n-1}{n-2}}_{\rm loc}$. Passing to the limit in \eqref{flat} yields
\begin{equation*}
 -\Delta V=0\quad(x_n>0),\qquad
 -\partial_{x_n}V+\widetilde g_\infty V=0\quad(x_n=0,\ |x'|>1).
\end{equation*}

\smallskip
\proofstep{4}{Vanishing of the limit}
By Step~3 and exhaustion, $\|V\|_{2;\frac{3}{2}<|x|<4}=1$ and $\||x|^{\tau-1}V\|_{2;|x|>3}<\infty$ for every admissible $\tau$. In \eqref{neckineq} with $\rho=2$, the bound for $\tau+1$ makes the outer term $O_\tau(R^{-1})$. Letting $R\to\infty$ gives
\begin{equation*}
 \|V\|_{2;|x|>9}
 \le C(1+\tau)^{L_1}\left(\frac{8}{9}\right)^\tau
 \|V\|_{2;3<|x|<8}\longrightarrow0\qquad(\tau\to\infty).
\end{equation*}
Unique continuation gives $V\equiv0$, contradicting the normalization.

\medskip
\noindent\textbf{Case (ii).}
Since the positive and negative trace sets are disjoint, we may replace $U_j$ by $-U_j$ if necessary so that, for some $\eta>0$ and all large $j$,
\begin{equation*}
 \|(g_j)_-\mathbf1_{\{U_j<0\}}\|_{n-1}
 \le 2^{-\frac{1}{n-1}}\|(g_j)_-\|_{n-1}
 \le (1-\eta)S_n .
\end{equation*}
Since $A_j\to I$, \eqref{cac} holds for $(U_j)_-$ with a constant independent of $j$ and $(g_j)_+$.

\smallskip
\proofstep{1}{Interior bounds}
Set $V_j=U_j/\max\{1,\|(U_j)_-\|_{2;D}\}$.
For $B_{4r}(x)\subset D$, the interior boundedness estimate gives
$\sup_{B_{2r}(x)}(V_j)_-\le L=Cr^{-n/2}$.
Since $-\diver(A_j\nabla(V_j+L))=W_j(V_j+L)-W_jL$, the inhomogeneous Harnack inequality used in Lemma~\ref{lem:thin} gives
\begin{equation*}
 \sup_{B_r(x)}|V_j|\le C\big(\inf_{B_r(x)}|V_j|+r^{-n/2}\big).
\end{equation*}
The $L^2$ bound on $D\setminus\overline B_\beta$ controls the infimum on a fixed ball there. Finite chains of interior balls give locally uniform bounds in $D$.
For $a<1$, $|x'|\le a$ and $h$ sufficiently small relative to $1-a$, a chain of bounded length with radii comparable to $h$ gives
\begin{equation*}
 |V_j(x',h)|\le C|V_j(x',2h)|+Ch^{-n/2}.
\end{equation*}
Iteration with $N>n/2$ and $2^N>C$ yields $|V_j(x)|\le C_a x_n^{-N}$ in $B_a^+$.

\smallskip
\proofstep{2}{Control of the negative part}
If $\|(U_j)_-\|_{2;D}\to\infty$ along a subsequence, then $\|(V_j)_-\|_{2;D}=1$ and $\|V_j\|_{2;D\setminus B_\beta}\to0$.
By Step~1, the interior Caccioppoli inequality and \eqref{seq}, each local $L^2$ limit solves $-\Delta V=W_*V$ and vanishes in the half-annulus $D\setminus\overline B_\beta$, hence throughout $D$ by unique continuation. For $\chi\in C_c^\infty(B_1)$ equal to one on $\overline B_\beta$, \eqref{cac} bounds $\chi(V_j)_-$ in $H^1(D)$. Rellich's theorem gives $\|\chi(V_j)_-\|_{2;D}\to0$, contradicting $\|(V_j)_-\|_{2;D}=1$ since $\|V_j\|_{2;D\setminus B_\beta}\to0$. Thus $\sup_j\|(U_j)_-\|_{2;D}<\infty$ and $|U_j(x)|\le C_a x_n^{-N}$ in $B_a^+$.

\smallskip
\proofstep{3}{Bounds up to the flat face $\Gamma$}
For $y\in\Gamma\setminus T$, choose $\overline B_{R_0}(y)\subset B_a$ with $a<1$ and $\sigma(\overline B_{R_0}(y))<4\delta$.
Then $\sigma_j(B_{R_0}(y))<4\delta$ for large $j$.
Set $Q_r=B_r(y)\cap D$.
For $R_0/2\le r<R\le R_0$, set $h=R-r$ and choose a cutoff $\chi$ equal to one on $B_r(y)$, supported in $B_R(y)$, with $|\nabla\chi|\le C/h$.
Vertical integration and \eqref{cac} for $U_j$ give, for $0<\theta<1$,
\begin{equation*}
 \int_{Q_r\cap\{x_n<\theta h\}} U_j^2
 \le 2\theta h\|\chi U_j\|_{2;\Gamma}^2
      +(\theta h)^2\|\nabla(\chi U_j)\|_{2;D}^2
 \le C\theta \|U_j\|_{2;Q_R}^2.
\end{equation*}
Using Step~2 on $\{x_n\ge\theta h\}$ gives
\begin{equation*}
 \|U_j\|_{2;Q_r}^2\le C\theta\|U_j\|_{2;Q_R}^2+C_\theta(R-r)^{-2N}.
\end{equation*}
Choose $2^{2N}C\theta<1$ and iterate at $r_l=R_0(1-2^{-l-1})$.
Since each $U_j$ belongs to $L^2(Q_{R_0})$, summing the geometric series gives $\sup_j\|U_j\|_{2;Q_{R_0/2}}<\infty$.
A finite cover completes the proof.
\end{proof}

\begin{proof}[Proof of Proposition~\ref{prop:full-critical}]
Set $k=\sqrt{|\lambda|}$ and assume $\|\omega(\mu)\|_{n-1}\le M$, where
\begin{equation*}
 \omega(g)=g_-,\quad 0\le M<M_n,
 \qquad\text{or}\qquad
 \omega(g)=|g|,\quad M>0.
\end{equation*}
Constants $C$ depend on $\Omega,n$ and the fixed geometric parameters, while $C_M$ may also depend on $M$. In physical coordinates, bulk norms are taken over intersections with $\Omega$.

\smallskip
\proofstep{1}{Comparison on annuli and excluded balls}
Fix $\epsilon_0>0$ with $\epsilon_0^{n-1}<\delta/4$, small enough for the local estimates below. There exists a finite set $\calP\subset\partial\Omega$ such that, with $d_\calP(x)=\dist(x,\calP)$,
\begin{equation}\label{points}
 \#\calP\le (M/\epsilon_0)^{n-1},\qquad
 \|\omega(\mu)\|_{L^{n-1}(\partial\Omega\cap B_s(y))}\le\epsilon_0
 \quad (y\in\partial\Omega,\ 0<s\le s_0,\ d_\calP(y)\ge4s).
\end{equation}
Apply the disjoint ball selection preceding \eqref{eq:charge} to $\omega(\mu)$ with threshold $\epsilon_0$ and a small chart radius $s_0$. Each selected ball has mass $\epsilon_0^{n-1}$. Every omitted ball of minimal radius $s$ attaining the threshold at its center meets a selected ball of radius at most $2s$. Thus the selected centers satisfy \eqref{points} ($d_\varnothing=\infty$).

Fix $b,K_0>0$ and $0<L<L'<L''$. For $p\in\partial\Omega$ and sufficiently small $s$ with $sk\le K_0$,
\begin{equation}\label{ringcomp}
 \|u\|_{2;B_{Ls}(p)\cap\{d_\calP\ge bs\}}
 \le C_M\|u\|_{2;L's<|x-p|<L''s}.
\end{equation}
Otherwise, we take $s_j\to0$ and normalize the solutions so that the outer norm is one and the inner norm tends to infinity. Fix $0<a<\beta<1$ and $R$ with $L<aR<L'<\beta R<R<L''$. At scale $r_j=Rs_j$, we apply Lemma~\ref{lem:vol-chart} at $p_j$ in rotated coordinates and set
\begin{equation*}
 X_j(x)=p_j+r_j O_j\Phi_j(x),\qquad U_j=r_j^{n/2}u_j\circ X_j,
\end{equation*}
where $O_j$ rotates back to physical coordinates. Since $\Phi_j\to\mathrm{id}$ in $C^1(\overline{B_1^+})$, $\|U_j\|_{2;\beta<|x|<1}\le2$ and the inner set pulls back into $B_a^+$. Along a subsequence, $\lambda_jr_j^2$ converges, so $A_j$ and $W_j=\lambda_jr_j^2J_j$ satisfy \eqref{seq}. By \eqref{eq:vol-pull-bd}, on $\Gamma$ we have
\begin{equation*}
 g_j=r_jJ_j(\mu_j\circ X_j),\qquad
 \int_\Gamma \omega(g_j)^{n-1}\,dx'
 \le\|J_j\|_\infty^{n-2}M^{n-1}=(1+o(1))M^{n-1}.
\end{equation*}
Since $\#\calP_j\le N_0:=\lceil(M/\epsilon_0)^{n-1}\rceil$, we may assume the rescaled centers converge, possibly to coincident limits or to infinity. By \eqref{points}, each point of $\Gamma$ away from the finite limits has a neighborhood of limiting mass at most $\epsilon_0^{n-1}<2\delta$. The rescaled inner set stays uniformly away from these limits since $d_{\calP_j}\ge bs_j$. Thus $U_j$ is bounded in $L^2$ there by Lemma~\ref{compact}\textup{(ii)} for $\omega(g)=g_-$ and Lemma~\ref{compact}\textup{(i)} for $\omega(g)=|g|$, a contradiction.

Fix $H_M\ge1$. For $p\in\calP$ and sufficiently small $s$ with $sk\le2H_M$,
\begin{equation}\label{change}
 \|u\|_{2;B_{2s}(p)\cap\{d_\calP\ge s\}}
 \le C_1\|u\|_{2;B_{C_2s}(p)\cap\{d_\calP\ge2s\}} .
\end{equation}
For $R_j=16^{j+1}s$, $0\le j\le N_0$, one of the disjoint annuli $R_j/2<|x-p|<4R_j$ misses $\calP$. Hence $d_\calP\ge2s$ on $R_j<|x-p|<2R_j$. Using this outer annulus in \eqref{ringcomp} gives \eqref{change} with $C_2=4\cdot16^{N_0+1}$.

Cover $t\le d_\calP<2t$ by the balls in \eqref{change} and double $t$ up to $T$. For $0<t\le T$ with $T$ sufficiently small and $Tk\le H_M$, this gives
\begin{equation}\label{poly}
 \|u\|_{2;E\cap\{d_\calP\ge t\}}
 \le C_M(1+T/t)^{C_M}\|u\|_{2;E^{+C_3T}\cap\{d_\calP\ge T\}},
\end{equation}
where $E^{+h}$ is the open $h$-neighborhood of $E$. Each step enlarges the set by at most $(C_2+2)$ times the current radius and increases the norm by at most a factor depending only on $M$ and $H_M$. For $t>T$, the estimate follows by inclusion.

We keep $M_z$ and $D_z$ from Section~\ref{sec:proof1} for full balls. Tildes indicate that we exclude neighborhoods of $\calP$. For $0<r\le1$, set
\begin{equation*}
 d_*(r)=\min\left\{\zeta_0 r,\frac{H_M}{1+k}\right\},\qquad
 \widetilde M_z(r)=\|u\|_{2;B_r(z)\cap\{d_\calP\ge d_*(r)\}}.
\end{equation*}
Fix $\zeta_0>0$ below the scale threshold in \eqref{poly}. Since $d_*(a_2r)/d_*(a_1r)\le a_2/a_1$ for $0<a_1<a_2$, \eqref{poly} gives
\begin{equation}\label{almost}
 \widetilde M_z(a_1r)\le C_M \widetilde M_z(a_2r)
 \qquad\text{if } C_3\zeta_0 a_2<a_2-a_1 .
\end{equation}
For small $\zeta_0$, the interior ball condition and unique continuation give $\widetilde M_z(r)>0$ for all $z\in\overline\Omega$ and sufficiently small $r$.

\smallskip
\proofstep{2}{The Carleman weight}
We dilate by $r$ about $z$ as in Proposition~\ref{prop:growth}, with the same geometric hypotheses, cutoff $\chi$ of width $h$, weight $\varphi_0$ and values $m_1,m_*,m_3$. Take $(a_1,a_2,a_3)=(1,2,4)$ at boundary centers. Choose the parameters so that $m_1>m_*>m_3$ and, at boundary centers, $(m_1-m_*)/(m_*-m_3)<1+\epsilon$.

Set $d(x)=d_\calP(z+rx)/r$ and assume $\tau\ge Crk+C_M$. For large $K$, choose $\rho=A_*/\tau$ with $16\le A_*\le A_{\max}(K,N_0)$ so that $[\rho/100,K\rho]$ contains no distance between points of $(\calP-z)/r$. Among $N_0^2+1$ disjoint intervals, at least one has this property. Proximity within $\rho/100$ is then transitive. Choose one representative $p_i$ per cluster and retain those within $h/4$ of $\supp\chi$.

Take $A_{\max}$ uniform over the finite list of comparisons and set $H_M=6(1+A_{\max})$. With $\zeta_0$ as in Step~1, increase $C_M$ so that $30\rho\ll h$ and
\begin{equation}\label{rcond}
 3r\rho\le d_*(a_2r),\qquad r\rho k\le A_{\max}.
\end{equation}

Choose a cutoff $\chi_i$ vanishing on $B_\rho(p_i)$ and equal to one outside $B_{2\rho}(p_i)$, with $|D^j\chi_i|\le C_j\rho^{-j}$ for $j=1,2$. Set $\vartheta=\chi\prod_i\chi_i$ and $w=\vartheta U$. On $\supp\vartheta$, $d\ge0.9\rho$.

Use the corrections $F_i$ and scales in \eqref{eq:psi}--\eqref{eq:scales} with $x_i=p_i$, $\rho_i=\rho$, $\eta=1/2$, $L_0=B$ and $N=\tau$. Then $y_i=p_i+\rho\nu(p_i)$, $R_i=|x-y_i|$ and
\begin{equation*}
 \phi=\tau\varphi_0+\Psi,\qquad
 0\le\Psi\le C\sum_i B_i\le C_M\tau^\eta=o(\tau).
\end{equation*}
By the geometric estimates following \eqref{eq:scales}, the Hessian of each $F_i$ has trace $\gtrsim R_i^{\eta-2}$ on every two-plane, and $-\partial_\nu F_i\gtrsim R_i^{\eta-1}$ near $\partial G$ since the rescaled boundary has slope $O(r)$ in tangent coordinates. Hence $|\nabla\phi|\asymp P$ and $-\partial_\nu\phi\gtrsim P$ on $\partial G\cap\{a_1-2h<|x|<a_3-h\}$. Away from $\partial G$, $|\nabla\Psi|=o(\tau)$. If $Q-\tau\gg\tau$, the contribution of $D^2\Psi$ to \eqref{eq:two} dominates that of $\tau D^2\varphi_0$. Otherwise,
$|\nabla\Psi|^2\lesssim(\sum_i B_i R_i^\eta)(Q-\tau)=o(\tau^2)$,
so \eqref{eq:two} follows from the bound for $\varphi_0$.

On $\overline G$, $R_i\ge\rho$, so $P R_i,Q R_i^2\ge B$. As in \eqref{eq:scales}, for $B$ large enough in terms of $D$, the balls required in Theorem~\ref{thm:carleman} extend at most $c'\min_i R_i$ outside $G$, and $R_i\ge\rho/2$ throughout these balls. Differentiating the scales gives \eqref{eq:pq}--\eqref{eq:pqd} with $L=B$ for $\tau\ge\max(B,Crk+C_M)$. The structural constants are independent of $N_0,K,B$.

With $g(x)=r\mu(z+rx)$ on $\partial G$ as in Section~\ref{sec:carleman}, set $\widehat g=g\,\mathbf1_{\{d\ge0.8\rho\}}$.
If $d(x)<\rho/2$, the ball of radius $1/P(x)\le\rho/16$ misses $\supp\widehat g$. Otherwise, $d(x)\ge8/P(x)$, so \eqref{points} and $\mu_-\le\omega(\mu)$ imply \eqref{eq:smallballs} by critical scaling, with $\epsilon_0$ independent of $N_0,K,B$. Apply \eqref{eq:bc} to $w=\vartheta U$ with
\begin{equation}\label{bc}
 f_0=2\nabla\vartheta\cdot\nabla U+U\Delta\vartheta,\qquad
 q_0=\partial_\nu w+\widehat g w=U\partial_\nu\vartheta .
\end{equation}

\smallskip
\proofstep{3}{Growth outside the excluded balls}
For each $i$ with $B_{15\rho}(p_i)\subset\{\chi=1\}$, set
\begin{equation*}
 A_i=\{\rho<|x-p_i|<2\rho\},\qquad
 A'_i=\{10\rho<|x-p_i|<11\rho\}.
\end{equation*}
The $i$-th correction $B_i F_i$ in \eqref{eq:psi} is at most $B(1+\kappa_0)3^\eta$ on $A_i$ and at least $B(1-\kappa_0)9^\eta$ on $A'_i$. On $B_{12\rho}(p_i)$ the remaining terms oscillate by at most $C B N_0 K^{\eta-1}+C\tau\rho$. Choosing $K$ large in terms of $N_0$ and then $B$ large in terms of $A_{\max}$ gives $\inf_{A'_i}\phi-\sup_{A_i}\phi\ge cB$.

On $3\rho/4<|x-p_i|<5\rho/2$, $d(x)\ge\rho/2$. By \eqref{rcond}, we apply \eqref{ringcomp} with $s=r\rho$, $b=1/2$ and $(L,L',L'')=(5/2,10,11)$ to bound the bulk norm there by $C_M\|U\|_{2;A'_i}$. Cover $A_i\cap\overline G$ by balls of radius $c\rho$, flattening $\partial G$ where necessary. By \eqref{points}, the rescaled negative part has norm $O(\epsilon_0)$. Since $r\rho k\le A_{\max}$, the constant in \eqref{cac} is independent of $B$. Using $P\gtrsim B/\rho$ on $A_i$ and $\sqrt Q\gtrsim\sqrt B/\rho$ on $A'_i$, we bound the contribution of $\chi_i$ in \eqref{bc} to the right-hand side of \eqref{eq:bc} by
\begin{equation*}
 C_M\rho^{-1}e^{\sup_{A_i}\phi}\|U\|_{2;A'_i}
 \le C_M e^{-cB}\|\sqrt Q\,e^\phi w\|_{2;A'_i}.
\end{equation*}
Since the $A'_i$ are disjoint and $w=U$ there, we absorb these terms by increasing $B$.

The remaining errors lie in the enlarged transition regions of $\chi$ since $30\rho\ll h$. On their support, $d\ge0.9\rho$ and $|D^j\vartheta|\le C\tau^j$ for $j=1,2$. Cover the support by balls of radius $c/\tau$ whose fixed enlargements have bounded overlap and satisfy $d\ge\rho/2$. At scale $c/\tau$, the same local estimate bounds the gradient and trace norms by $C\tau$ and $C\sqrt\tau$ times the bulk norm on the enlarged balls, respectively. In physical coordinates, \eqref{poly} with $t=r\rho/2$ and $T=d_*(a_i r)$ bounds this norm by $C_M(1+\tau)^{C_M}\widetilde M_z(a_i r)$ for $i=1,3$, since $C_3\zeta_0 a_i<h/4$ keeps the enlargements inside $B_{a_i r}(z)$.

By \eqref{rcond}, $w=U$ on $a_1<|x|<a_2$ outside the balls excluded from $\widetilde M_z(a_2r)$. The region $|x|\le a_1$ contributes at most $\widetilde M_z(a_1r)$ since $d_*$ is nondecreasing. For fixed $\epsilon'>0$, both $C_M\tau^\eta$ and $\log(C_M(1+\tau)^{C_M})$ are at most $\epsilon'\tau$ if the additive constant in the lower bound for $\tau$ is large enough. Dividing \eqref{eq:bc} by $e^{\tau m_*}$ gives
\begin{equation*}
 \widetilde M_z(a_2r)\le C e^{\tau A}\widetilde M_z(a_1r)+C e^{-\tau B'} \widetilde M_z(a_3r),
\end{equation*}
where $A=m_1-m_*+2\epsilon'$ and $B'=m_*-m_3-2\epsilon'$. Choose $\epsilon'$ small enough that $B'>0$ and, at boundary centers, $A/B'<1+\epsilon$.

The terms balance at $\tau=\log(\widetilde M_z(a_3r)/\widetilde M_z(a_1r))/(A+B')$. If this is below the admissible range, take $\tau=Crk+C_M$ and use \eqref{almost}. In either case,
\begin{equation}\label{uoff}
 \widetilde M_z(a_2r)\le e^{Crk+C_M}\widetilde M_z(a_1r)^\theta \widetilde M_z(a_3r)^{1-\theta},
 \qquad \theta=\frac{B'}{A+B'}.
\end{equation}
For $z\in\partial\Omega$, set $\widetilde D_z(r)=\log^+(\widetilde M_z(2r)/\widetilde M_z(r))$, where $\log^+ t=\max\{\log t,0\}$. Taking logarithms at $r,2r,4r$ and using $(1-\theta)/\theta=A/B'$ gives
\begin{equation}\label{unear}
 \widetilde D_z(r)\le(1+\epsilon)\widetilde D_z(2r)+Crk+C_M .
\end{equation}
For a fixed list of comparisons, $C$, $\theta$ and the upper bound on $r$ are independent of $M$. The $M$-dependent smallness conditions on $r\rho$ and $d_*(a_i r)$ hold after increasing $C_M$ and decreasing $\zeta_0$.

\smallskip
\proofstep{4}{Nodal measure in a boundary column}
For the boundary columns $Q$ defined before \eqref{eq:finite}, set
\begin{equation*}
 \widetilde I(Q)=\sup_{y\in Q'}\widetilde D_{\Phi(y,0)}(A_0\ell),\qquad
 \widetilde S=\widetilde M_{z_Q}(2A_0\ell),\qquad \widetilde B_Q=D_M+\ell k .
\end{equation*}
Choose $D_M\ge1$ to dominate the additive constants in the finitely many comparisons below, including the logarithms of the factors in \eqref{poly} for fixed ratios.

Recall that $I(Q)$ in Section~\ref{sec:proof1} uses full balls. For fixed $A_1$ sufficiently large and $\epsilon_1>0$ sufficiently small,
\begin{equation}\label{smallarea}
 \HH^{n-1}(Z(u)\cap Q)\le C\ell^{n-1}(1+I(Q)+\ell k)
 \quad\text{if }\|\mu_-\|_{L^{n-1}(B_{A_1\ell}(z_Q)\cap\partial\Omega)}\le\epsilon_1 .
\end{equation}
Choose $A_1$ so that $B_{A_1\ell}(z_Q)$ contains the fixed enlargements of all subcolumns obtained by subdividing $Q$ repeatedly. Take $\epsilon_1$ small enough to absorb the negative boundary term by the Sobolev trace inequality and ensure \eqref{eq:smallballs} with $P\equiv\tau$. The proofs of Propositions~\ref{prop:growth} and~\ref{prop:localarea} then apply on full balls with $\calS(r)=1+r(1+k)$ and $B_Q=\ell(1+k)$.

Fix $\epsilon_0\le\epsilon_1$ and $A_2>4A_1+5A_0+\sup_Q\big(\operatorname{diam}(\Phi(Q'\times\{0\}))/\ell(Q)\big)$, where $\ell(Q)$ is the side length of $Q'$. Stop subdividing $Q$ when $d_\calP(z_Q)>A_2\ell$. Then \eqref{points} gives the smallness condition in \eqref{smallarea}, and the balls defining $I(Q)$ avoid the excluded balls. Hence $I(Q)=\widetilde I(Q)$.

On the remaining columns, finite dyadic iteration of \eqref{unear} with $\epsilon=1/2$ gives, for each sufficiently small fixed $c>0$,
\begin{equation}\label{umass}
 \widetilde M_{z_Q}(c\ell)\ge \widetilde S\exp\big(-C_c(\widetilde I(Q)+\widetilde B_Q)\big).
\end{equation}
For intermediate radii, apply \eqref{almost} at a smaller dyadic radius with a fixed margin. If $z\in Q$ and $\dist(z,\partial\Omega)\ge\iota\ell$, then \eqref{umass}, \eqref{poly} and \eqref{uoff} give, for sufficiently small fixed $c'>0$,
\begin{equation}\label{uinside}
 \widetilde M_z(c'\ell)\ge \widetilde S\exp\big(-C_{\iota,c'}(\widetilde I(Q)+\widetilde B_Q)\big).
\end{equation}

For fixed dyadic $m$, let $q$ range over the subcolumns of side $\ell/m$. Then
\begin{equation}\label{urow}
 \HH^{n-1}\Big(Z(u)\cap\Big(Q\setminus\bigcup_q q\Big)\Big)
 \le C_m\ell^{n-1}(\widetilde I(Q)+\widetilde B_Q).
\end{equation}
In the interior covering of Lemma~\ref{lem:row}, take $\zeta_0$ small enough that the $128$-fold enlargements lie at distance greater than $d_*(2A_0\ell)$ from $\partial\Omega$. The norms on these balls are bounded by $\widetilde S$. The lower bounds in \eqref{uinside} and the same estimate for the harmonic lift give \eqref{urow}.

\smallskip
\proofstep{5}{Reduction of $\widetilde I(Q)$}
We claim that for some dyadic integer $m$ and constant $N_*$, both independent of $M$,
\begin{equation}\label{usave}
 \widetilde I(Q)>N_* \widetilde B_Q \quad\Longrightarrow\quad \widetilde I(q)\le \widetilde I(Q)/2
 \quad\text{for some subcolumn }q\text{ of side }\ell/m.
\end{equation}
Set $I=\widetilde I(Q)$ and suppose $\widetilde I(q)>I/2$ for every subcolumn $q$. Each base contains a point $z$ with $\widetilde D_z(A_0\ell/m)>I/2$. Choose $(1+\epsilon)^{\log_2m}\le2$ in \eqref{unear}. For $I\ge C_m \widetilde B_Q$, iteration shows that the index at $z$ on every dyadic scale from $A_0\ell/m$ to $A_0\ell/2$ is at least $I/8$. Telescoping with $\widetilde M_z(A_0\ell)\le C_M \widetilde S$ from \eqref{poly} gives
\begin{equation}\label{ustrip}
 \widetilde M_z(A_0\ell/m)\le e^{D_M}m^{-c_1 I}\widetilde S,\qquad c_1=1/(8\log 2).
\end{equation}

Dilate by $\ell$ about $z_Q$ and normalize the rescaled solution so that the norm corresponding to $\widetilde S$ equals one. Take $E_m,W_m,B_*$ as in the proof of Lemma~\ref{lem:high}, with $B_*$ inside the rescaled column. If $2A_0\zeta_0<c_2/(4m)$, both $E_m$ and $W_m$ lie above the balls excluded in $\widetilde S$ and \eqref{ustrip}. The rescaled balls in \eqref{ustrip} cover $E_m$ by the choice of $A_0$. Summing the squares in \eqref{ustrip} gives
\begin{equation*}
 \|U\|_{2;W_m}\le1,\qquad
 \|U\|_{2;E_m}\le e^{D_M}m^{(n-1)/2-c_1 I}.
\end{equation*}
For $I\ge C_m \widetilde B_Q$ with $C_m$ large enough, $m^2\|U\|_{2;E_m}\le1$. Hence \eqref{uinside} and \eqref{eq:band-transfer} yield
\begin{equation*}
 c e^{-C(I+\widetilde B_Q)}\le\|U\|_{2;B_*}
 \le C e^{C\ell k+\beta D_M}m^{\beta((n+3)/2-c_1 I)} .
\end{equation*}
We fix the ball $B_*$ and take $\epsilon=1/2$ in \eqref{umass} before choosing $m$. Thus $C,\beta>0$ are independent of $m,M$. Choosing $\beta c_1\log m>2C+1$ and then $N_*$ sufficiently large gives a contradiction for $I>N_*\widetilde B_Q$.

Fix this $m$ and set $J_m=m^{n-1}$. Iterating \eqref{unear} with $(1+\epsilon)^{\log_2m}\le1+1/(8J_m)$ gives
\begin{equation*}
 \widetilde I(q)\le (1+1/(8J_m))\widetilde I(Q)+C_m \widetilde B_Q
\end{equation*}
for each subcolumn. Increase $N_*$ so that $C_m/N_*\le1/(8J_m)$. If $\widetilde I(Q)>N_*\widetilde B_Q$, \eqref{usave} gives $\sum_q \widetilde I(q)\le(J_m-1/4)\widetilde I(Q)$. Otherwise, each subcolumn satisfies $\widetilde I(q)\le C \widetilde B_Q$. Thus, for $Y(Q)=\ell^{n-1}(1+\widetilde I(Q))$ and some $\theta_0>0$ independent of $M$,
\begin{equation*}
 \sum_q Y(q)\le(1-\theta_0)Y(Q)+C\ell^{n-1} \widetilde B_Q .
\end{equation*}

\smallskip
\proofstep{6}{Estimates on the initial columns and summation}
As in the proof of Theorem~\ref{th:multi}, fix $d_0>0$ small and cover $\{x\in\Omega:\dist(x,\partial\Omega)<d_0\}$ by finitely many columns of side length $\ell$ whose bases have disjoint interiors in each chart of Lemma~\ref{lem:vol-chart}. Choose a finite family $\mathcal B$ of interior balls covering $E_0=\{x\in\Omega:\dist(x,\partial\Omega)\ge d_0\}$ so that each $B_{A_0\ell}(y)$ centered on the base of an initial column contains one of these balls. Cover $\overline\Omega$ by finitely many balls $B_{2r}(z)$ with $\dist(z,\partial\Omega)\ge r$ and $z\in\Omega$, and join each $B_{r/4}(z)$ to the balls in $\mathcal B$ by fixed chains of interior balls.

These choices are independent of $M$ by \eqref{uoff} and \eqref{unear}. With $m$ fixed, we choose $\epsilon_0$ for the finite list of comparisons, then $N_0,K,A_{\max},H_M$ in order. Once the constants in \eqref{poly} are fixed, we choose $\zeta_0$ to meet the preceding bounds and lie below the distance of each enlarged interior ball from the boundary. Finally, we choose $B$ and the additive constant in the lower bound for $\tau$.

We normalize so that $\|u\|_{2;\{d_\calP\ge d_*(1)\}}=1$. At some center, $\widetilde M_z(2r)\ge c$ since $d_*(2r)\le d_*(1)$. We also have $\widetilde M_z(4r)\le C_M$ by \eqref{poly} with $T=d_*(1)$, since $d_*(1)/d_*(4r)\le1/(4r)$. Applying \eqref{uoff} at radii $r/4,2r,4r$ gives the lower bound $e^{-Ck-C_M}$ on $B_{r/4}(z)$. The norms on the larger balls along the chains are at most one, so the same lower bound holds on each ball in $\mathcal B$ after adjusting the constants. These balls avoid the excluded balls at scale $A_0\ell$, and \eqref{poly} gives $\widetilde S\le C_M$ for each initial column $Q$. Thus $\widetilde I(Q)\le Ck+C_M$, and the harmonic lift gives $\HH^{n-1}(Z(u)\cap E_0)\le Ck+C_M$.

At side length $h$, at most $C\min(h^{1-n},1+N_0)$ columns require further subdivision. Applying the two bounds separately to the terms in $\widetilde B_Q$ gives
\begin{equation*}
 \sum_{Q\ {\rm continuing}}\ell^{n-1}\widetilde B_Q
 \le C\sum_{h\ {\rm dyadic}}\big((1+N_0)D_Mh^{n-1}+hk\big)
 \le Ck+C_M .
\end{equation*}
Summing the recurrence in Step~5 over finitely many generations and passing to the limit gives
\begin{equation*}
 \theta_0\sum_Q Y(Q)
 \le \sum_{Q\ {\rm initial}}Y(Q)
     +C\sum_{Q\ {\rm continuing}}\ell^{n-1}\widetilde B_Q
 \le Ck+C_M .
\end{equation*}
Every point of $\Omega\setminus E_0$ lies in a stopped column or above the subcolumns at some finite generation. We apply \eqref{urow} to columns requiring further subdivision and \eqref{smallarea} to stopped columns. On the latter, the terms $\ell^n k$ sum to at most $Ck$ by disjointness in each boundary chart. Adding the estimate on $E_0$ gives \eqref{univ} in both cases.
\end{proof}

\section{Proof of Theorem~\ref*{main}\textup{(ii) and (iii)}}\label{sec:annulus}

\subsection{Construction on a round annulus}\label{subsec:round-annulus}
Fix $\ell>0$ sufficiently small and set
\begin{equation*}
 \Omega_0=\{x\in\R^n:1<|x|<e^{\ell}\},\qquad
 \lambda=-k^2,\quad k\to\infty.
\end{equation*}
We write $x=e^t\xi$ with $\xi\in\Sphere^{n-1}$ and
$u=e^{-\frac{n-2}{2}t}v$.
With smooth Neumann data $f$ on the inner sphere and homogeneous Neumann data on the outer sphere, the equation $(-\Delta+k^2)u=0$ becomes
\begin{equation}\label{eq:cylinder}
 \begin{cases}
  \bigl(-\partial_t^2+k^2e^{2t}+\frac{(n-2)^2}{4}-\Delta_{\Sphere^{n-1}}\bigr)v=0,
    & 0<t<\ell,\\[3pt]
  -v_t+\frac{n-2}{2}v=f, & t=0,\\[3pt]
  v_t-\frac{n-2}{2}v=0, & t=\ell.
 \end{cases}
\end{equation}
Let $v=\calN f$ be the unique smooth solution of \eqref{eq:cylinder}.
The maximum principle gives $\calN f\ge0$ for $f\ge0$.
Comparison with the supersolution $2k^{-1}(e^{-kt}+2e^{-k(2\ell-t)})$ for unit Neumann data on the inner sphere yields
\begin{equation}\label{eq:max}
 \|\calN f\|_\infty\le C k^{-1}\|f\|_\infty .
\end{equation}

Let $(s_j^2,w_j)$ be the eigenpairs of the radial part $A_k$ of \eqref{eq:cylinder} with $f=0$, in increasing order of eigenvalue. We choose $\{w_j\}$ orthonormal with $w_j(0)>0$.
The associated quadratic form
\begin{equation*}
 \int_0^{\ell}\left(\left|w'-\frac{n-2}{2}w\right|^2+k^2e^{2t}|w|^2\right)\dd t
\end{equation*}
gives $s_j\ge k$. Set $I(t)=\int_0^t\sqrt{e^{2z}-1}\dd z$.

\begin{lemma}\label{lem:radial}
For sufficiently large $k$, we have
\begin{align}
 s_i-k&\asymp s_{i+1}-s_i\asymp w_i(0)\asymp k^{1/3}\quad(i=1,2),\label{eq:gap}\\
 s_j&\ge c(k+j),\qquad \|w_j\|_\infty\le C(1+s_j)\quad(j\ge1).\label{eq:basicrad}
\end{align}
On $[0,\ell]$, there is a constant $C_0$ independent of sufficiently small $\ell$ such that
\begin{align}
 w_1(t)&\ge c k^{1/3}e^{-kI(t)},\label{eq:radlower}\\
 |w_j(t)|&\le C(1+s_j)\exp\big(-kI(t)+C_0\sqrt t\,(s_j-k)\big)\quad(j\ge1).\label{eq:radupper}
\end{align}
\end{lemma}
\begin{proof}
The form controls $\|w'\|_2^2+k^2\|w\|_2^2$ uniformly for large $k$.
Comparing with the Neumann Laplacian and applying the one-dimensional Sobolev inequality, we obtain \eqref{eq:basicrad}.

With $y=k^{2/3}t$ and $\widetilde w_j(y)=k^{-1/3}w_j(k^{-2/3}y)$, the quadratic form of $k^{-4/3}(A_k-k^2)$ becomes
\begin{equation*}
 \int_0^{\ell k^{2/3}}\!\left(\left|W'-\frac{n-2}{2}k^{-2/3}W\right|^2+U_k|W|^2\right)\dd y,
 \qquad U_k(y)=k^{2/3}(e^{2k^{-2/3}y}-1)\ge2y .
\end{equation*}
Let $\Lambda_1<\Lambda_2<\Lambda_3$ be the first three Neumann eigenvalues of $-\partial_y^2+2y$ on the half-line.
Since $U_k\to2y$ locally uniformly, the min--max principle applied to truncated eigenfunctions gives the upper bounds.
For $j\le3$, the bound $\int(|\widetilde w_j'|^2+y|\widetilde w_j|^2)\le C$ gives locally uniform convergence along a subsequence and the tail estimate $\int_{y>R}|\widetilde w_j|^2\le C/R$.
Testing against functions whose support may meet $y=0$ identifies the limits as orthonormal Neumann eigenfunctions. Thus
$s_i=k+(\gamma_i+o(1))k^{1/3}$ with $\gamma_i=\Lambda_i/2$ for $i\le3$.
The eigenvalues are simple and the limiting eigenfunctions do not vanish at zero, which proves \eqref{eq:gap}.
The limiting ground state is positive, so $w_1(t)\ge c_B k^{1/3}$ for $t\le Bk^{-2/3}$ and each fixed $B$.

For $s=s_j$, set $p_s(t)=\sqrt{(k^2e^{2t}-s^2)_+}$ and $J_s(t)=\int_0^t p_s(z)\dd z$.
If $t_s=\log(s/k)<\ell$, then
$H=e^{\frac{n-2}{2}t}(e^{-J_s(t)}+e^{J_s(t)-2J_s(\ell)})$
satisfies the Robin condition at the right endpoint, and on $(t_s,\ell)$ we have
\begin{equation*}
 (A_k-s^2)H=e^{\frac{n-2}{2}t}\big(p_s'+(n-2)p_s\big)
 \big(e^{-J_s(t)}-e^{J_s(t)-2J_s(\ell)}\big)\ge0 .
\end{equation*}
Since $k^2e^{2t}\ge s^2$ on $[t_s,\ell]$, the quadratic form of $A_k-s^2$ on this interval is positive on nonzero functions that vanish at $t_s$.
Comparing $\pm w_j$ with $\|w_j\|_\infty H$ gives $|w_j|\le C\|w_j\|_\infty e^{-J_s}$. This bound also holds for $t\le t_s$.
For $s\le ke^t$, we have
\begin{equation*}
 kI(t)-J_s(t)\le
 \frac{s^2-k^2}{k}\int_0^t\frac{\dd z}{\sqrt{e^{2z}-1}}
 \le C\sqrt t\,(s-k).
\end{equation*}
For $s>ke^t$, the same bound follows from $I(t)\le Ct^{3/2}$ and $s-k\ge kt$. This proves \eqref{eq:radupper}.

Let $T=Bk^{-2/3}\ge t_{s_1}$ with $B$ sufficiently large. By \eqref{eq:gap} and $I''(t)\le Ct^{-1/2}$, we have on $[T,\ell]$
\begin{equation*}
 (A_k-s_1^2)e^{-kI(t)}
 =\left(k I''(t)+\frac{(n-2)^2}{4}-(s_1^2-k^2)\right)e^{-kI(t)}\le0 .
\end{equation*}
At the right endpoint, the Robin operator applied to this function is negative. Comparison with $c_B k^{1/3}e^{-kI(t)}$ and the lower bound at $T$ give \eqref{eq:radlower}.
\end{proof}

In angular coordinates, we write $\xi=(\sin\theta\,\omega,\cos\theta)$ with $\omega\in\Sphere^{n-2}$ and set $h=\sin^{n-2}\theta$ and $\kappa_m=m(m+n-3)$.
Let $\mathcal R_{s,m}$ denote the inverse of $B_{s,m}=-h^{-1}\partial_\theta(h\partial_\theta)+s^2+\kappa_m/\sin^2\theta$ with regular boundary conditions at both endpoints.
For data $f(\theta,\omega)=F(\theta)Y_m(\omega)$ with $Y_m$ a degree-$m$ spherical harmonic on $\Sphere^{n-2}$, projecting \eqref{eq:cylinder} onto $w_j$ gives
\begin{equation}\label{eq:project}
 \calN(FY_m)=Y_m(\omega)\sum_{j\ge1} w_j(t)w_j(0)
                   (\mathcal R_{s_j,m}F)(\theta).
\end{equation}
For outer boundary data $v_t(\ell)-\frac{n-2}{2}v(\ell)=FY_m$ and zero inner data, integration by parts gives the same expansion with $w_j(0)$ replaced by $w_j(\ell)$. In the original coordinates, $\partial_\nu u=e^{-\frac{n}{2}\ell}FY_m$ on the outer sphere.
The series converges in $L^2$ and, by the estimates below, absolutely and uniformly on compact angular intervals separated from $\supp F$.

For $m=0$, set $Y_0=1$. The solution of $(hW_s')'=s^2hW_s$ with $W_s(0)=1$ and $W_s'(0)=0$ is positive and increasing.
Evaluating the weighted Wronskian at $\pi/2$, we obtain the Green kernel with respect to $h(z)\dd z$,
\begin{equation}\label{eq:green}
 G_s(\theta,z)=W_s(\min\{\theta,z\})P_s(\max\{\theta,z\}),\qquad
 P_s(\theta)=\frac{W_s(\pi-\theta)}{2W_s(\pi/2)W_s'(\pi/2)} .
\end{equation}
Thus, for $\theta>\sup\supp F$, we have
\begin{equation}\label{eq:moment}
 \mathcal R_{s,0}F(\theta)=P_s(\theta)\mathcal M_s(F),\qquad
 \mathcal M_s(F)=\int_0^\pi W_s(z)F(z)h(z)\dd z .
\end{equation}

The constants $C,N$ below are uniform over the indicated ranges of $k,s,j,m$.
\begin{lemma}\label{lem:angular}
For every compact interval $J_0\Subset(0,\pi)$ and all sufficiently large $s$, we have on $J_0$
\begin{equation}\label{eq:greenestimate}
 C^{-1}s^{-N}e^{-s\theta}\le P_s(\theta)\le Cs^N e^{-s\theta},
 \qquad C^{-1}s^{-N}e^{s\theta}\le W_s(\theta)\le C s^N e^{s\theta}.
\end{equation}
Moreover, $W_s(z)\le e^{sz}$ on $[0,\pi/2]$.
For smooth $F$ supported in $J_0$ and $\theta\in J_0$, we have
\begin{align}
 |(\mathcal R_{s,m}F)(\theta)|&\le(\mathcal R_{s,m}|F|)(\theta)\le(\mathcal R_{s',0}|F|)(\theta)
 &&(m\ge1,\ s\le s'\le\sqrt{s^2+m^2}),\label{eq:resupper}\\
 (\mathcal R_{s,m}F)(\theta)&\ge
 \frac{c}{s}\int_{J_0}e^{-(s+C(1+m^2)/s)|\theta-z|}F(z)\dd z
 &&(F\ge0,\ 1\le m\le s).\label{eq:reslower}
\end{align}
\end{lemma}
\begin{proof}
Since $q=W_s'/W_s\ge0$ satisfies $q'=s^2-q^2-(n-2)\cot\theta\,q$ and $q(0)=0$, comparison gives $q\le s$ up to $\pi/2$ and $q\le s+C_\delta$ up to $\pi-\delta$.
On $[B/s,\pi-\delta]$, $s-B/\theta$ is a subsolution for any fixed $B>n$, since $\cot\theta\le1/\theta$ and $(B-n+2)s/\theta\ge B/\theta^2$.
Integrating these bounds and using \eqref{eq:green}, we obtain \eqref{eq:greenestimate}.

Since $s^2+\kappa_m/\sin^2\theta\ge s^2+m^2\ge (s')^2$, the maximum principle gives \eqref{eq:resupper}.
On an interval $[l,r]\Subset(0,\pi)$ containing $J_0$ in its interior, conjugation by $\sqrt h$ gives the potential
$s^2+(\sqrt h)''/\sqrt h+\kappa_m/\sin^2\theta\le b^2:=s^2+C_*(1+m^2)$.
The solution decreases when we replace the potential by $b^2$ and impose homogeneous Dirichlet conditions at the endpoints.
For $z\le\theta$ in $J_0$, the resulting kernel satisfies
\begin{equation*}
 K_b(\theta,z)=\frac{\sinh(b(z-l))\sinh(b(r-\theta))}{b\sinh(b(r-l))}
 \asymp b^{-1}e^{-b(\theta-z)} .
\end{equation*}
Since $h\asymp1$ there and $b\le s+C(1+m^2)/s\le Cs$ for $m\le s$, this proves \eqref{eq:reslower}.
\end{proof}

If $s_i\le2k$, $\vartheta\ge\vartheta_0>0$ and $0\le\beta\le\vartheta/2$, then \eqref{eq:basicrad} gives
\begin{equation}\label{ratesum}
 \sum_{j\ge i}(1+s_j)^N e^{-\vartheta s_j+\beta(s_j-k)+C s_j/k}
 \le C' k^{N'} e^{-\vartheta s_i+\beta(s_i-k)} .
\end{equation}

Fix $0<\theta_0<1/2$ and a nonzero function $\chi\in C_c^\infty((-1,1))$ with $\chi\ge0$.
Set $B(\theta)=\chi(k(\theta-\theta_0))$ and write $\calN(BY_m)=V_m(t,\theta)Y_m(\omega)$.
We claim that for some fixed $t_*\in(0,\ell)$ and all $1\le m\le k$,
\begin{equation}\label{transmission}
 V_m(t,\theta)\ge c k^{-N}
 \exp\left(-kI(t)-s_1(\theta-\theta_0)-C m^2/k\right)
 \quad(0\le t\le t_*,\ 1\le\theta\le5/4).
\end{equation}
Testing the equation for $V_m$ with $(V_m)_-$ gives $V_m\ge0$.
Before expanding in radial modes, we apply the Dirichlet comparison from Lemma~\ref{lem:angular} to $\sqrt h\,V_m$ on an interval $[l,r]\Subset(0,\pi)$ with $l<\theta_0<5/4<r$.
With $b_j=\sqrt{s_j^2+C_*(1+m^2)}$, this gives
\begin{equation*}
 \sqrt h\,V_m\ge\sum_{j\ge1}w_j(t)w_j(0)
 \int_l^r K_{b_j}(\theta,z)\sqrt{h(z)}B(z)\dd z .
\end{equation*}
Since $m\le k$, $b_j-b_1\ge c_*(s_j-s_1)$ and $b_1\le s_1+C m^2/k$.
By \eqref{eq:radlower}--\eqref{eq:radupper}, the sum of the absolute values of the higher modes divided by the first term is at most
\begin{equation*}
 C k^N\sum_{j\ge2}(1+s_j)^N
 e^{-c_*(1-\theta_0)(s_j-s_1)/2+C_0\sqrt{t_*}(s_j-k)}.
\end{equation*}
By \eqref{eq:gap}, $s_j-k\le C(s_j-s_1)$ for $j\ge2$.
For $t_*$ sufficiently small, \eqref{ratesum} bounds this ratio by $C k^{N'}e^{-c k^{1/3}}$.
The first term gives \eqref{transmission} since $\int B\asymp k^{-1}$.

To count sign changes, we write $\omega=(\cos\varphi,\sin\varphi\,\zeta)$ with $\zeta\in\Sphere^{n-3}$ and use the zonal harmonic
\begin{equation*}
 Y_m(\omega)=Z_m(\varphi)=\frac{1}{|\Sphere^{n-3}|}
 \int_{\Sphere^{n-3}}\re\bigl((\cos\varphi+i\sin\varphi\,\zeta\cdot\eta)^m\bigr)\dd\eta .
\end{equation*}
This average of spherical harmonics of degree $m$ is independent of $\zeta$ and satisfies $Z_m(0)=1$ and $|Z_m|\le1$.
We use counting measure on $\Sphere^0$.

Here $Z_m(\varphi)=P_m^{(\alpha,\alpha)}(\cos\varphi)/P_m^{(\alpha,\alpha)}(1)$ with $\alpha=(n-4)/2$.
Let $\varphi_1<\cdots<\varphi_{N_m}$ be the critical points of $Z_m$ in $[\pi/4,\pi/2]$.
For all sufficiently large $m$, we have $N_m\asymp m$, and the extrema $Z_m(\varphi_j)$ alternate in sign and satisfy $|Z_m(\varphi_j)|\asymp m^{-(n-3)/2}$ uniformly in $j$ (see Szeg\H{o}~\cite[Theorem~8.9.1]{Szego}).

Let $K\Subset\Omega_0$ be defined by $t_*/2\le t\le t_*$, $1\le\theta\le5/4$ and $\pi/4\le\varphi\le\pi/2$, with $\zeta$ in a compact set of positive measure in a single chart of $\Sphere^{n-3}$.
If $v$ has the sign of $Z_m(\varphi_j)$ on each slice $\varphi=\varphi_j$ of $K$, then the portion of $Z(u)\cap K$ between any two consecutive slices projects onto the entire $(t,\theta,\zeta)$ base.
The map $(t,\theta,\varphi,\zeta)\mapsto x$ is bi-Lipschitz on this set, so these disjoint pieces give $\HH^{n-1}(Z(u)\cap K)\ge cm$.

\smallskip
We choose Neumann data on the two polar caps to cancel the first radial mode of the zonal component.
This allows a small angular perturbation to determine the sign of the solution on the selected slices of $K$.

For $i\in\{0,\ell\}$, let $\chi_i\ge0$ be a smooth zonal weight supported on the cap $t=i$, $\theta\le C/k$, with $\|\chi_i\|_{L^{n-1}(\partial\Omega_0)}=1$. Set
\begin{equation}\label{eq:capquotient}
 t_i=\inf_{\substack{w\in H^1(\Omega_0)\\ \int_{\partial\Omega_0}\chi_i w^2>0}}
       \frac{\int_{\Omega_0}(|\nabla w|^2+k^2w^2)}{\int_{\partial\Omega_0}\chi_i w^2}.
\end{equation}
Assume $t_0+t_\ell\le C$. Trace compactness, the maximum principle and Hopf's lemma give positive minimizers satisfying $\partial_\nu u_i=t_i\chi_i u_i$.
After averaging about the polar axis, we normalize $u_i=e^{-\frac{n-2}{2}t}v_i$ so that the boundary data for $v_i$ at $t=i$ satisfy
\begin{equation*}
 f_i(\theta)=e^i t_i\chi_i(\theta)v_i(i,\theta),\qquad
 \int_0^\pi f_i h\dd\theta=1 .
\end{equation*}
Uniformly in the cap widths, we have
\begin{equation}\label{withincap}
 v_i(i,\theta)\ge c k^{n-2}\quad(\theta\le C/k),\qquad
 \|v_i(\ell-i,\cdot)\|_\infty\le C k^N e^{-k\ell/2}.
\end{equation}
Take $\eta=1$ on the cap with $\supp\eta\subset B_{C'/k}(e^i e_n)$, $\partial_\nu\eta=0$ and $|\Delta\eta|\le Ck^2$. Then
\begin{equation*}
 1\asymp\int_{\partial\Omega_0}\eta\,\partial_\nu u_i
 =\int_{\Omega_0}u_i(-\Delta+k^2)\eta\le Ck^2\int_{\Omega_0\cap\supp\eta}u_i .
\end{equation*}
Since $\partial_\nu u_i\ge0$, the even reflection is a supersolution, so the weak Harnack inequality at scale $1/k$~\cite{GT} gives the lower bound.
For the upper bound, we compare the spherical mean of $v_i$ with $Ck^{-1}(e^{-kr/2}+2e^{-k(2\ell-r)/2})$, $r=|t-i|$, and apply the local $L^1$-to-$L^\infty$ estimate across the opposite sphere, where $\partial_\nu u_i=0$.

Set
\begin{equation}\label{eq:cancel}
 d_k=\frac{w_1(0)\mathcal M_{s_1}(f_0)}
               {w_1(\ell)\mathcal M_{s_1}(f_\ell)},\qquad U=v_0-d_k v_\ell .
\end{equation}
Since $1\le W_s(z)\le e^{sz}$ on the caps, \eqref{eq:gap}--\eqref{eq:radlower} give $ck^{-N}\le d_k\le Ce^{kI(\ell)}$.
For small $\ell$, $I(\ell)\le C\ell^{3/2}<\ell/4$, so the cross terms on the caps are exponentially small by \eqref{withincap}.
For $\theta>C/k$, \eqref{eq:project} and \eqref{eq:moment} give
\begin{equation*}
 U=\sum_{j\ge2}A_j w_j(t)P_{s_j}(\theta),\qquad
 A_j=w_j(0)\mathcal M_{s_j}(f_0)-d_k w_j(\ell)\mathcal M_{s_j}(f_\ell).
\end{equation*}
Here $A_1=0$, and Sturm oscillation gives $w_2(\ell)<0$, hence $A_2\ge w_2(0)$.
By \eqref{eq:radupper}, $|A_j|\le C(1+s_j)^N e^{C s_j/k+C_0\sqrt{\ell}(s_j-k)}$.
On the inner band $t=0$, $|\theta-\theta_0|\le1/k$, \eqref{ratesum} bounds the tail $j\ge3$ by $Ck^N e^{-s_3\theta_0+C_0\sqrt{\ell}(s_3-k)}$.
For small $\ell$, this is exponentially smaller than the second mode by \eqref{eq:gap} and \eqref{eq:greenestimate}, giving
\begin{equation}\label{capband}
 U(0,\theta)\ge c k^{-N}e^{-s_2\theta_0}\quad (|\theta-\theta_0|\le1/k).
\end{equation}

With $m=\lfloor c_1k^{2/3}\rfloor$ and $\epsilon=e^{-s_2\theta_0-k^{1/5}}$, we add $\epsilon B(1+Y_m)$ to the inner Neumann data and replace $d_k$ by $\widetilde d_k$ to cancel the first radial mode of the zonal component. This gives
\begin{equation*}
 \widetilde d_k=d_k\frac{\mathcal M_{s_1}(f_0+\epsilon B)}{\mathcal M_{s_1}(f_0)},\qquad
 v=\underbrace{v_0-\widetilde d_k v_\ell+\epsilon\calN B}_{\widetilde U}
       +\epsilon V_mY_m .
\end{equation*}
For $\theta>\theta_0+1/k$, replacing $(f_0,d_k)$ by $(f_0+\epsilon B,\widetilde d_k)$ in the expansion of $U$ gives $\widetilde U$, whose first coefficient vanishes.
Since $\epsilon\mathcal M_s(B)\le Ce^{(s-s_2)\theta_0+s/k-k^{1/5}}$, the remaining coefficients satisfy the bound for $|A_j|$ with an extra factor $e^{(s_j-s_2)\theta_0}$.
For $0\le t\le t_*$ and $1\le\theta\le5/4$, \eqref{eq:radupper}, \eqref{eq:greenestimate} and \eqref{ratesum} with $\vartheta=\theta-\theta_0$ give
\begin{equation}\label{capobs}
 |U(t,\theta)|+|\widetilde U(t,\theta)|\le C k^N e^{-kI(t)-s_2\theta+2C_0\sqrt{\ell}(s_2-k)} .
\end{equation}
The same moment bound gives
\begin{equation}\label{dtilde}
 0\le\frac{\widetilde d_k}{d_k}-1
 =\frac{\epsilon\mathcal M_{s_1}(B)}{\mathcal M_{s_1}(f_0)}
 \le C e^{-(s_2-s_1)\theta_0-k^{1/5}} .
\end{equation}
On the inner band, $d_kv_\ell\le v_0\le Ck^N e^{-s_1\theta_0}$ by \eqref{capband} and \eqref{ratesum}. Since $B(1+Y_m)\ge0$, positivity of $\calN$ gives
\begin{equation*}
 v(0,\xi)\ge U(0,\theta)-(\widetilde d_k-d_k)v_\ell(0,\theta)
 \ge ck^{-N}e^{-s_2\theta_0}.
\end{equation*}

We choose $\ell$ and then $c_1$ sufficiently small. For $(t,\theta)\in[0,t_*]\times[1,5/4]$, \eqref{eq:gap}, \eqref{transmission} and \eqref{capobs} give
\begin{equation*}
 \frac{|\widetilde U|}{\epsilon V_m}
 \le C k^N e^{-(s_2-s_1)(\theta-\theta_0)+2C_0\sqrt{\ell}(s_2-k)+C m^2/k+k^{1/5}}
 \le e^{-c k^{1/3}} .
\end{equation*}
Thus $v$ has the sign of $Z_m(\varphi_j)$ on each slice $\varphi=\varphi_j$ of $K$, and \eqref{transmission} gives
\begin{equation}\label{roundsign}
 |u|\ge e^{-k(I(t)+\theta+o(1))}\ge e^{-1.30k},
\end{equation}
since $s_i/k\to1$ for $i=1,2$, $\theta\le5/4$ and we may take $I(\ell)<1/100$.

On the two caps, \eqref{eq:max}, \eqref{withincap} and \eqref{dtilde} give $v/v_0=1+O(e^{-ck})$ and $v/(-\widetilde d_k v_\ell)=1+O(e^{-ck})$, respectively.
Thus $\mu=-\partial_\nu u/u$, extended by zero off $\supp(\partial_\nu u)$, is smooth and satisfies
$\mu=-t_i\chi_i(1+O(e^{-ck}))$ on the caps and $-Ck^N e^{-k^{1/5}}\le\mu\le0$ on the inner band.
Projection between consecutive slices of $K$ and the normalization of $\chi_i$ give
\begin{align}
 &\lambda=-k^2,\qquad \mu\le0,\qquad
   \HH^{n-1}(Z(u)\cap K)\ge c_n k^{2/3},\label{eq:annulus-main}\\
 &\|\mu\|_{n-1}^{n-1}\le t_0^{n-1}+t_\ell^{n-1}+O(e^{-k^{1/5}/2}).\label{eq:capnorm}
\end{align}
The mass and support conditions on $f_i$ allow us to choose $\ell$, $K$ and $c_1$ independently of the weights.

\smallskip

To make the Robin coefficient strictly negative, let $u$ solve $(-\Delta+k^2)u=0$ on a fixed smooth bounded domain $\Omega$ with smooth Neumann data $f$.
For $g\in C^\infty(\partial\Omega)$ with $0\le g\le B_0$, we solve
\begin{equation}\label{eq:strict-perturb}
 (-\Delta+k^2)u[g]=0,\qquad \partial_\nu u[g]-g u[g]=f .
\end{equation}
The trace bound $\|w\|_{L^2(\partial\Omega)}^2\le C k^{-1}\|(\nabla w,kw)\|_2^2$ gives uniform coercivity for $k\ge k_0(B_0)$.
For each such $k$, $u[0]=u$ and elliptic regularity makes $g\mapsto u[g]$ continuous from $C^\infty(\partial\Omega)$ to $C^1(\overline\Omega)$.
Assume $u\ne0$ on $E_f=\supp f$ and on a compact set $\mathcal A\subset K$, with $f/u\ge0$ on $E_f$.
If $g>0$ and $u[g]$ retains the signs of $u$ on $E_f\cup\mathcal A$, then $u[g]$ has eigenvalue $-k^2$ and smooth Robin coefficient $\mu[g]=-g-f/u[g]<0$, with the quotient extended by zero off $E_f$.

\smallskip
We choose the weights $\chi_i$ in \eqref{eq:capquotient} for parts \textup{(ii)} and \textup{(iii)} of Theorem~\ref{main}.
For $i\in\{0,\ell\}$, set $R_i=e^i$, $\Sigma_i=\{|x|=R_i\}$, $r_i=|x-R_i e_n|$,
$\sigma_0=-1$, $\sigma_\ell=1$ and $\rho_0=\rho_\ell^2$ with $0<\rho_\ell\le k^{-6}$.
Then $F_i=(\rho_i/|x-(R_i+\sigma_i\rho_i)e_n|^2)^{\frac{n-2}{2}}$ is harmonic in $\Omega_0$. On $\Sigma_i$, we have
\begin{equation*}
 \partial_\nu F_i=c_iF_i^{q_*-1}-\frac{\sigma_i(n-2)}{2R_i}F_i,\quad
 c_i=(n-2)\left(1+\frac{\sigma_i\rho_i}{2R_i}\right),\quad
 c_i\|F_i\|_{L^{q_*}(\Sigma_i)}^{q_*-2}=S_n .
\end{equation*}
Inversion about the pole with squared radius $\rho_i(2R_i+\sigma_i\rho_i)$ preserves the area of $\Sigma_i$ and has surface Jacobian $(2R_i+\sigma_i\rho_i)^{n-1}F_i^{q_*}$, giving the last identity.

Fix $0\le\eta\in C_c^\infty([0,1))$ equal to one on $[0,1/2]$.
Take $w=\eta(kr_i)F_i$ and $\chi_i\propto\eta(k^2r_i/2)F_i^{q_*-2}$ with $\|\chi_i\|_{n-1}=1$.
Since $F_i^2\asymp\rho_i^{n-2}(\rho_i+r_i)^{4-2n}$, $\int_{\Sigma_i\cap\{r_i>k^{-2}\}}F_i^{q_*}\dd S=O((k^2\rho_i)^{n-1})$.
Thus $\int_{\Sigma_i}\chi_i w^2=\|F_i\|_{L^{q_*}(\Sigma_i)}^2+O((k^2\rho_i)^{n-1})\asymp1$.
Testing $-\Delta F_i=0$ with $\eta(kr_i)^2F_i$, we obtain from~\eqref{eq:capquotient}
\begin{equation}\label{eq:captest}
 (t_i-S_n)\int_{\Sigma_i}\chi_i w^2
 \le -\frac{\sigma_i(n-2)}{2R_i}\int_{\Sigma_i}w^2
 +Ck^2\int_{\Omega_0\cap\{r_i<1/k\}}F_i^2+C(k^2\rho_i)^{n-1}.
\end{equation}
With $L_i=\log(1/(k\rho_i))$, radial integration gives
\begin{equation*}
 \int_{\Sigma_i}w^2\asymp
 \begin{cases}\rho_i,& n\ge4,\\ \rho_i L_i,& n=3,\end{cases}
 \qquad
 k^2\int_{\Omega_0\cap\{r_i<1/k\}}F_i^2\le C
 \begin{cases}(k\rho_i)^2 L_i,& n\ge4,\\ k\rho_i,& n=3.\end{cases}
\end{equation*}

\subsection{Proof of Theorem~\ref*{main}\textup{(ii)}}\label{subsec:above-threshold}
Let $M>M_n$ and take $\rho_\ell=k^{-6}$ and $\rho_0=k^{-12}$.
By \eqref{eq:captest} and the integral estimates above, $t_i\le S_n+o(1)$ for $i=0,\ell$ and all $n\ge3$.
Since $2S_n^{n-1}=M_n^{n-1}$, \eqref{eq:capnorm} gives $\|\mu\|_{n-1}<M$ for large $k$.
Let $\mathcal A$ be the union of the slices in \eqref{roundsign}.
By continuity in \eqref{eq:strict-perturb}, for $g\equiv\varepsilon_k>0$ sufficiently small, $u[g]$ retains the signs of $u$ on $E_f\cup\mathcal A$ and $\|\mu[g]\|_{n-1}<M$.
Thus $\mu[g]<0$, and projection between consecutive slices gives~\eqref{eq:critical-sharp}.\qed

\subsection{Attaining the critical norm}\label{sec:exact-critical}
For Theorem~\ref{main}\textup{(iii)}, we adjust the Robin coefficient on the band $\Gamma_*=\{t=\ell,\ 2.8<\theta<2.9\}$, which is uniformly separated from $E_f\cup\mathcal A$ in both constructions.
To attain $\|\mu\|_{n-1}=M_n$ while preserving the prescribed signs, it suffices to verify
\begin{equation}\label{tunereq}
 f/u\ge0,\quad \|f/u\|_{n-1}<M_n,\quad
 \min_{E_f\cup\mathcal A}|u|\ge e^{-1.30k},\quad
 \|u\|_{L^2(\Gamma_*)}\le e^{-1.36k}.
\end{equation}
Fix $0\le\psi\in C_c^\infty(\Gamma_*)$ with $\|\psi\|_{n-1}>M_n$ and set $B_0=1+\|\psi\|_\infty$ in \eqref{eq:strict-perturb}.
For $w=u[s\psi]-u$, $0\le s\le1$, coercivity and the trace inequality give
$\|(\nabla w,kw)\|_2\le C\|\psi u\|_{L^2(\Gamma_*)}\le Ce^{-1.36k}$.
Since $\partial_\nu w=0$ near $E_f$, local estimates at scale $1/k$ yield
$\sup_{E_f\cup\mathcal A}|w|\le Ck^N e^{-1.36k}=o(e^{-1.30k})$.
Thus, for sufficiently small $\delta_k>0$, $u[g]$ with $g=s\psi+\delta_k$ retains the signs for all $s$.
Since $\|\mu[\delta_k]\|_{n-1}<M_n<\|\mu[\psi+\delta_k]\|_{n-1}$, continuity gives $\|\mu[g]\|_{n-1}=M_n$ for some $s$, with $\mu[g]<0$.

\subsection{Proof of Theorem~\ref*{main}\textup{(iii)} in the case \texorpdfstring{\boldmath$n\ge4$}{n ≥ 4}}\label{subsec:critical-higher}
We use the construction of Section~\ref{subsec:round-annulus} on $\Omega_0$ with $\rho_\ell=k^{-6}$.
The errors in \eqref{eq:captest} are $o(\rho_i)$, so $t_\ell\le S_n-ck^{-6}$ and $t_0\le S_n+o(k^{-6})$.
By \eqref{eq:capnorm} and $2S_n^{n-1}=M_n^{n-1}$, we have $\|\mu\|_{n-1}^{n-1}\le M_n^{n-1}-c'k^{-6}$.
The estimates on the caps and the band, together with \eqref{roundsign}, give the sign condition and the lower bound in \eqref{tunereq}.
Since \mbox{$|\calN(B(1+Y_m))|\le2\calN B$}, summing \eqref{eq:project} using \eqref{eq:radupper}, \eqref{eq:greenestimate} and \eqref{ratesum} gives
$\sup_{\Gamma_*}|u|\le Ck^N e^{-k(2.8-\theta_0)+C k^{1/3}}$.
Thus \eqref{tunereq} allows us to prescribe the exact norm while preserving \eqref{eq:annulus-main} for all sufficiently large $k$.\qed

\subsection{Proof of Theorem~\ref*{main}\textup{(iii)} in the case \texorpdfstring{\boldmath$n=3$}{n = 3}}\label{subsec:critical-three}
\leavevmode\par\nobreak
\proofstep{1}{Neumann data on the caps}
Take $\rho_\ell=e^{-Ak}$ with $A$ fixed and large. In \eqref{eq:captest}, the negative term for $i=\ell$ is of order $\rho_\ell(Ak-\log k)$ and dominates the $O(k\rho_\ell)$ errors.
Thus $t_\ell\le S_3-ck\rho_\ell$, $t_0\le S_3+C_Ak\rho_0$ and
\begin{equation}\label{c3margin}
 t_0^2+t_\ell^2\le M_3^2-ck\rho_\ell,\qquad M_3=\sqrt{2\pi}.
\end{equation}
Since $k\rho_\ell=o(e^{-k^{1/5}/2})$, the error bound in \eqref{eq:capnorm} is too large.
We retain only the Neumann data on the caps and deform the inner sphere to generate oscillations.

The normalized minimizers $u_i$ in \eqref{eq:capquotient} satisfy
\begin{equation}\label{c3fine}
 u_i\ge c/(\rho_i+\theta)\ \text{on }\supp\chi_i,\qquad
 \int_{\Sigma_i}\chi_i^2/u_i\dd S\le C\rho_i .
\end{equation}
Since $\int_{\Sigma_i}\partial_\nu u_i\dd S\asymp1$, testing with $T_H=\min(u_i,H)$ gives $\|T_H\|_{H^1}^2\le CH$.
The $L^4$ trace inequality yields $|\{u_i>H\}\cap\Sigma_i|\le CH^{-2}$, so
$\int_{\Sigma_i\cap\{\theta<s\}}u_i\dd S\le C\int_0^\infty\min(s^2,H^{-2})\dd H\le Cs$.
Since $\chi_i\le C\rho_i/(\rho_i+\theta)^2$, dyadic summation gives $\int_{\Sigma_i\cap\{\theta>D\rho_i\}}\partial_\nu u_i\dd S\le C/D$.
For large fixed $D$, the cutoff and Harnack argument for \eqref{withincap} at scale $s=C(D\rho_i+\theta)\ll1/k$ gives $u_i\ge c/s$.
The second bound follows from $C\int_0^\infty\rho_i^2 r(\rho_i+r)^{-3}\dd r\lesssim\rho_i$.

\smallskip
\proofstep{2}{The unperturbed solution}
Set $\theta_0=1/3$ and $\tau=k^{1/3}$. The proof of Lemma~\ref{lem:radial} gives $s_i=k+(\gamma_i+o(1))\tau$ with $\gamma_i=\Lambda_i/2$.
For $-\partial_y^2+2y$, the test function $e^{-y^2/2}$ and Neumann bracketing at $5/3$ give
$\Lambda_1\le1/2+2/\sqrt\pi$ and $\Lambda_2\ge\min\{(3\pi/5)^2,10/3\}=10/3$.
Thus $\theta_1=1$, $\theta_2=101/100$ and $\alpha=14/25$ satisfy
\begin{equation}\label{c3choice}
 \gamma_1(\theta_2-\theta_0)<\alpha<
 (\gamma_2-\gamma_1)(\theta_1-\theta_0).
\end{equation}
We choose $\delta>0$ smaller than one hundredth of each gap and then take $\ell$ sufficiently small.
Let $\varphi\in\R/(2\pi\mathbb Z)$ denote the longitude, so that $\omega=(\cos\varphi,\sin\varphi)$. Set $K=\{\ell/8\le t\le \ell/4,\ \theta_1\le\theta\le\theta_2,\ \omega\in\Sphere^1\}$.

On the round annulus, set $u_*=u_0-d_k u_\ell=e^{-t/2}U$ with $U$ from \eqref{eq:cancel}, and $T(\theta)=U(0,\theta)$.
For $u_*$ in $0\le t\le \ell$, $\theta_0/2\le\theta\le2.9$ and $T$ on the band $|\theta-\theta_0|\le1/k$, we have
\begin{align}
 |u_*|+|\nabla u_*|&\le k^C e^{-kI(t)-s_2\theta+\delta\tau},\label{c3incident}\\
 T&\ge k^{-C}e^{-s_2\theta_0},\qquad -T'/T\ge s_2-C,\qquad
 |T''|\le k^C e^{-s_2\theta_0+\delta\tau}.\label{c3der}
\end{align}
For \eqref{c3incident}, we apply \eqref{ratesum} as in \eqref{capobs} with $2C_0\sqrt{\ell}(s_2-k)\le\delta\tau$ and use local estimates at scale $1/k$.
For \eqref{c3der}, the proof of Lemma~\ref{lem:angular} gives $-P_s'/P_s=s+O(1)$ and $|P_s''|\le Cs^2P_s$ on the band. As in \eqref{capband}, the tail and its first two derivatives relative to the second mode are bounded by
$k^C e^{-(s_3-s_2)\theta_0+C_0\sqrt{\ell}(s_3-k)}\le e^{-c\tau}$.

\smallskip
\proofstep{3}{A fixed deformed annulus}
For $b>0$, an integer $P\ge3$ and large $k_1$, set
\begin{equation*}
 k_{j+1}=k_j^{12},\quad m_j=\lfloor b k_j^{2/3}\rfloor,\quad
 \epsilon_j=e^{-\alpha k_j^{1/3}},\quad h_j=k_j^{-3},\quad
 \varphi_{j,l}=\frac{2\pi l}{Pm_j}.
\end{equation*}
Choose an even cutoff $\chi$ as in Section~\ref{subsec:round-annulus}. Set $B_j=\chi(k_j(\theta-\theta_0))$ and
\begin{equation*}
 p_j(\varphi)=\sum_{l=0}^{Pm_j-1}\cos(2\pi l/P)\,
 \chi\big((\varphi-\varphi_{j,l})/h_j\big)
\end{equation*}
with each translate periodized. For $\zeta\in C_c^\infty([0,2))$ equal to one near zero, set
\begin{equation*}
 X_j=-\epsilon_j B_jp_j\zeta(k_jt)\xi,\qquad X=\sum_jX_j,\qquad
 \mathcal F=\mathrm{Id}+X,\qquad \Omega=\mathcal F(\Omega_0).
\end{equation*}
Since $\|D^qX_j\|_\infty\le C_qk_j^{3q}\epsilon_j$, $\mathcal F$ is a smooth radial diffeomorphism fixing neighborhoods of the caps, $K$ and $\Sigma_\ell$.

For fixed $j$, set $(k,m,\epsilon)=(k_j,m_j,\epsilon_j)$.
In $\Omega$, we solve $(-\Delta+k^2)u=0$ with Neumann data $f=\partial_\nu u_*$ on the caps and $f=0$ elsewhere.
For a sufficiently small $C^1$ vector field $Z$, set
\begin{equation*}
 J_Z=\det(I+DZ),\quad A_Z=J_Z(I+DZ)^{-1}(I+DZ)^{-T},\quad
 \mathcal B_Z(w,z)=\int_{\Omega_0}(A_Z\nabla w\cdot\nabla z+k^2J_Zwz).
\end{equation*}
The pullback $\widetilde u=u\circ\mathcal F$ to $\Omega_0$ satisfies $\mathcal B_X(\widetilde u,z)=\mathcal B_0(u_*,z)$.
Write $\widetilde u=u_*+y+E$, where
\begin{equation}\label{c3material}
 \mathcal B_0(y,z)=-\mathcal B'_0[X_j](u_*,z),\qquad
 J'_0[Z]=\diver Z,\quad A'_0[Z]=(\diver Z)I-DZ-(DZ)^\top.
\end{equation}

\smallskip
\proofstep{4}{The leading Fourier mode}
Set $w=y-X_j\cdot\nabla u_*$, so $w=y$ on $K$.
Since $\mathcal B_0(u_*,X_j\cdot\nabla z)=0$ for smooth $z$, integration by parts in \eqref{c3material} gives
\begin{equation*}
 \mathcal B_0(w,z)=-\int_{\partial\Omega_0}(X_j\cdot\nu)
 (\nabla u_*\cdot\nabla z+k^2u_*z).
\end{equation*}
On $\Sigma_0$, $X_j\cdot\nu=\epsilon B_jp_j$, and $\partial_\nu u_*=0$ on the band.
Tangential integration by parts gives $\partial_\nu w=0$ on $\Sigma_\ell$ and $\partial_\nu w=\epsilon p_j g_j$ on $\Sigma_0$, where
$g_j=h^{-1}(hB_jT')'-k^2B_jT$ with $h=\sin\theta$.
With $\widehat p_j(q)=(2\pi)^{-1}\int_0^{2\pi}p_j(\varphi)e^{-iq\varphi}\dd\varphi$ for $q\in\mathbb Z$, we have
\begin{equation*}
 \widehat p_j(q)=\frac{Pmh_j}{4\pi}\widehat\chi(qh_j)
 \mathbf 1_{\{q\equiv\pm m\bmod Pm\}},\qquad
 \widehat\chi(s)=\int_\R\chi(x)e^{-isx}\dd x .
\end{equation*}
Thus $\widehat p_j(m)\asymp mh_j$ and, by rapid decay, $\sum_q|\widehat p_j(q)|\le C$. All other positive frequencies are at least $(P-1)m$.

Let $W$ be the positive solution of $B_{s_1,m}W=0$ with $W(z)\sim z^m$ at zero.
Since $[h(W'W_{s_1}-WW_{s_1}')]^{\prime}=m^2WW_{s_1}/h\ge0$ and the weighted Wronskian vanishes at zero,
$W'/W\ge W_{s_1}'/W_{s_1}\ge s_1-C$ on the band.
By \eqref{c3der} and \eqref{eq:gap},
\begin{equation*}
 \int g_jWh\dd z=\int B_j(-T'W'-k^2TW)h\dd z
 \ge ck^{4/3}\int B_jTWh\dd z .
\end{equation*}
For $\theta\in[\theta_1,\theta_2]$, the Green kernel on the band is a positive multiple of $W(z)$.
Thus $\mathcal R_{s_1,m}g_j\ge ck^{4/3}\mathcal R_{s_1,m}(B_jT)$, and \eqref{eq:reslower} applies to $B_jT\ge0$.

On $K$, set $\vartheta=\theta-\theta_0$ and $Q=e^{-kI(t)-s_2\theta_0-s_1\vartheta}$.
Then \eqref{eq:project}, \eqref{eq:radlower} and $\int B_j\asymp k^{-1}$ give
\begin{equation}\label{c3principal}
 y/\epsilon=H_m\cos(m\varphi)+R,\qquad
 H_m=2\widehat p_j(m)e^{-t/2}w_1(t)w_1(0)\mathcal R_{s_1,m}g_j
 \ge k^{-C}Q e^{-C_1m^2/k}.
\end{equation}
To estimate $R$, we use $\|g_j\|_\infty\le k^C e^{-s_2\theta_0+\delta\tau}$ and apply \eqref{eq:resupper} to $\mathcal R_{s,|q|}g_j$ with $s'=s$ for higher radial modes and
$s'=\sqrt{s_1^2+(P-1)^2m^2}\ge s_1+c(P-1)^2m^2/k$ for the other frequencies in the first radial mode.
Summing with \eqref{eq:radupper}, \eqref{eq:greenestimate} and \eqref{ratesum} gives
\begin{equation}\label{c3modes}
 |R|/Q\le k^C e^{2\delta\tau}
 \left(e^{-(s_2-s_1)\vartheta}+e^{-c_1(P-1)^2m^2/k}\right),
\end{equation}
where $c_1>0$ is independent of $P$ since $\vartheta\ge\theta_1-\theta_0$.
We choose $b$ small enough that $C_1b^2<\delta$ and then take $P$ large enough that $c_1(P-1)^2 b^2>10\delta$.

\smallskip
\proofstep{5}{Estimate of the remainder $E$}
For Lipschitz $\Psi$ with $|\nabla\Psi|\le Ck$ and $k^2J_Z-A_Z\nabla\Psi\cdot\nabla\Psi\ge ck$, testing with $z=e^{2\Psi}w$ gives
\begin{equation}\label{c3weighted}
 \mathcal B_Z(w,z)=\int_{\Omega_0}(F\cdot\nabla z+k f_1z)\quad(z\in H^1)
 \ \Longrightarrow\ 
 \|e^\Psi(\nabla w,kw)\|_2\le Ck\|e^\Psi(F,f_1)\|_2 .
\end{equation}

Set $E_i=\supp X_i$, $\Psi_0=(k-1)(\theta+I(t))$ and $D_k=e^{-(s_2-k)\theta_0+\delta\tau}$.
Since $e^{-2t}(1+I'(t)^2)=1$, \eqref{c3weighted} applies to $\mathcal B_0$ with $\Psi_0$.
On $E_j$, $|\theta-\theta_0|\le1/k$, so \eqref{c3incident} and \eqref{c3material} give
\begin{equation}\label{c3local}
 \|e^{\Psi_0}(\nabla u_*,ku_*)\|_{2;E_j}
 +\epsilon^{-1}\|e^{\Psi_0}(\nabla y,ky)\|_2\le k^C D_k .
\end{equation}
Let $G_j$ be the set of angles $\varphi_*\in\R/(2\pi\mathbb Z)$ satisfying $\dist_{\Sphere^1}(\varphi_*,\varphi_{i,l})\ge2k_i^{-2}$ for all $i<j$ and all $l$.
For $\varphi_*\in G_j$, set $d_{\varphi_*}(\varphi)=1-\cos(\varphi-\varphi_*)$ and
\begin{equation*}
 \Psi=(k-1)(H+I(t)),\qquad H=\min\{\theta,3/2\}-\beta\sin\theta\,d_{\varphi_*}
\end{equation*}
with $0<\beta<1/40$ sufficiently small.
For $\theta<3/2$,
$|\nabla_{\Sphere^2}H|^2=(1-\beta\cos\theta\,d_{\varphi_*})^2+\beta^2\sin^2(\varphi-\varphi_*)\le1-c\beta d_{\varphi_*}$,
whereas beyond $3/2$ the gradient is $O(\beta)$.
On $E_i$ with $i<j$, $d_{\varphi_*}\ge ck_i^{-4}$ since $h_i=k_i^{-3}$.
Hence
\begin{equation*}
 |A_X-I|+|J_X-1|\le C|DX|
 \le Cd_{\varphi_*}\sum_{i<j}k_i^7\epsilon_i+Ck^3\epsilon .
\end{equation*}
For large $k_1$, the sum is arbitrarily small and $k^3\epsilon=o(k^{-1})$, so \eqref{c3weighted} applies to $\mathcal B_X$ with $\Psi$.

Subtracting \eqref{c3material} gives
\begin{equation*}
 \mathcal B_X(E,z)=-(\mathcal B_X-\mathcal B_0-\mathcal B'_0[X_j])(u_*,z)
                   -(\mathcal B_X-\mathcal B_0)(y,z).
\end{equation*}
By Taylor's formula, the first difference has coefficients $O(|DX_j|^2+\sum_{i\ne j}|DX_i|)$.
For $i<j$, $\Psi-\Psi_0\le-ck/k_i^4\le-ck^{2/3}$ on $E_i$, while
$\sum_{i>j}\|DX_i\|_\infty\le e^{-ck^4}$.
Since $\Psi\le\Psi_0$, \eqref{c3incident}, \eqref{c3local} and \eqref{c3weighted} yield
\begin{equation}\label{c3error}
 \|e^\Psi(\nabla E,kE)\|_2\le k^C
 \left(\epsilon^2 D_k+e^{\delta\tau}(e^{-ck^{2/3}}+e^{-ck^4})\right)
 \le k^C\epsilon^2 D_k .
\end{equation}
On $K\cap\{\varphi=\varphi_*\}$, we have $\Psi=\Psi_0$. On balls of radius $1/k$ centered there, $E$ solves the homogeneous equation and $\Psi$ varies by $O(1)$. Local boundedness gives
$|E|/Q\le k^C\epsilon^2 e^{(s_1-k)\vartheta+\delta\tau}$.

\smallskip
\proofstep{6}{Sign changes and the critical norm}
On $K\cap\{\varphi\in G_j\}$, the bound on $E$, \eqref{c3incident} and \eqref{c3principal}--\eqref{c3modes} give
\begin{align*}
 \left|\frac{\widetilde u}{\epsilon H_m}-\cos(m\varphi)\right|
 &\le k^C e^{3\delta\tau}
 \left(e^{\alpha\tau-(s_2-s_1)\vartheta}+e^{-c_1(P-1)^2m^2/k}
       +e^{-\alpha\tau+(s_1-k)\vartheta}\right)
 \le e^{-c\tau}
\end{align*}
by \eqref{c3choice} and the choice of $b,P$.
Of the $2m$ angles where $\cos(m\varphi)$ attains its extrema, at most $CP\sum_{i<j}m_i(m k_i^{-2}+1)<m/2$ lie outside $G_j$,
since $\sum_i m_i k_i^{-2}$ is small and $\sum_{i<j}m_i=o(m)$.
Thus at least $m$ intervals between consecutive extrema have both endpoints in $G_j$.
Let $\mathcal A$ be the union of the $(t,\theta)$ rectangles at these endpoints.
Since $\mathcal F$ fixes $K$, $u=\widetilde u$ there. Hence $u$ has opposite signs on each pair of rectangles, with $|u|\ge e^{-1.30k}$ by \eqref{c3principal} and $I(\ell)<1/100$.

For any such $\varphi_*$, $\Psi\ge0$ everywhere and $\Psi\ge1.45(k-1)$ on $\Gamma_*$. By \eqref{c3local} and \eqref{c3error},
$\|e^\Psi(\nabla(\widetilde u-u_*),k(\widetilde u-u_*))\|_2\le k^C\epsilon D_k\le e^{-c\tau}$.
The trace inequality and \eqref{c3incident} give $\|u\|_{L^2(\Gamma_*)}\le e^{-1.36k}$.
Near the caps, $\widetilde u-u_*$ has homogeneous Neumann data, so local boundedness gives $|\widetilde u-u_*|\le Ce^{-c\tau}$.
By \eqref{withincap} and \eqref{eq:cancel}, we have on $\supp\chi_i$
\begin{equation*}
 u=a_i(u_i+e_i),\qquad a_0=1,\quad a_\ell=-d_k,\qquad
 \|e_i\|_\infty\le Ce^{-c\tau}.
\end{equation*}
Here $k^{-C}\le d_k\le Ce^{kI(\ell)}$ and $I(\ell)<\ell/4$.
Thus $|u|\ge e^{-1.30k}$ on $E_f$ and $f/u=t_i\chi_i u_i/(u_i+e_i)\ge0$ on each cap.
Combining \eqref{c3fine} and \eqref{c3margin} gives
\begin{equation*}
 \|f/u\|_2^2\le t_0^2+t_\ell^2+
 Ce^{-c\tau}\sum_{i\in\{0,\ell\}}\int_{\Sigma_i}\chi_i^2/u_i\dd S
 \le M_3^2-ck\rho_\ell+Ce^{-c\tau}\rho_\ell<M_3^2 .
\end{equation*}
By \eqref{tunereq}, $u_k=u[g]$ retains these signs and has Robin coefficient $\mu_k<0$ with $\|\mu_k\|_2=M_3$.
In each of these disjoint sectors, the nodal set projects onto the full $(t,\theta)$ rectangle. Hence
$\HH^2(Z(u_k)\cap K)\ge cm\ge c'k^{2/3}$ for $k=k_j$.\qed

\begin{remark}
For $n=3$, the construction on a round annulus in Section~\ref{subsec:round-annulus} works for $M>M_3$. The argument leaves the case $M=M_3$ on a round annulus unresolved.
\end{remark}

\section{The supercritical construction at a prescribed eigenvalue}\label{sec:proof3}
\begin{proof}[Proof of Theorem~\ref{th:small}]
As in Section~\ref{sec:proof1}, let $W=B\cap\{0<\arg(x_1+i x_2)<\pi/m\}$ and let $F$ be its spherical face.
For $m^2>2\lambda_+$, we set
\begin{equation*}
 \eps=\frac{e^{-m}}{1+\sqrt{\lambda_-}},\qquad s=|x-e_n|,\qquad
 h_\eps(x)=\frac{\eps}{\eps^2+s^2}.
\end{equation*}
For $v\in H^1(W)$ vanishing on the flat faces, we minimize the weighted Steklov--Dirichlet quotient as in~\cite{CGGS24}
\begin{equation}\label{eq:sector-quotient}
 t_m=\min_{\int_F h_\eps v^2>0}
 \frac{\int_W(|\nabla v|^2-\lambda v^2)}{\int_F h_\eps v^2}.
\end{equation}
With $\rho=|x_1+i x_2|$, the angular Poincar\'e inequality gives $m\|v/\rho\|_2\le\|\nabla v\|_2$.
Coercivity and compactness of the trace operator yield a nonnegative minimizer $v_m$. Harnack's inequality implies that $v_m$ is positive in $W$.

Let $G_m$ be the group generated by reflections in the flat faces.
As in the Dirichlet case~\cite{ADS16}, we extend $v_m$ by odd reflection, setting $u_m(gx)=\det(g)v_m(x)$ for $x\in W$ and $g\in G_m$.
We test the Euler--Lagrange equation with
$\sum_{g\in G_m}\det(g)\varphi\circ g$, which vanishes on the flat faces. The $G_m$-invariance of $h_\eps$ gives \eqref{eq:weakform} with $\mu_m=-t_m h_\eps<0$.
Elliptic regularity gives $u_m\in C^\infty(\overline B)$. The nodal set $Z(u_m)$ consists of the $m$ reflecting hyperplanes intersected with $B$, which proves \eqref{eq:divergence}.

We choose $q\in F$ on the bisector of the sector so that $\rho(q)=\eps/2$ and $q_n=\sqrt{1-\eps^2/4}$.
For $r=c\eps/m$ with $c>0$ sufficiently small, $B_r(q)$ is disjoint from the flat faces and $h_\eps\asymp\eps^{-1}$ on $F\cap B_r(q)$.
In \eqref{eq:sector-quotient}, we use a cutoff supported in $B_r(q)$ and equal to one on $B_{r/2}(q)$ to obtain
\begin{equation*}
 t_m\lesssim\frac{r^{n-2}+\lambda_-r^n}{\eps^{-1}r^{n-1}}\lesssim m .
\end{equation*}
For $1\le p<n-1$, we choose $0<\eta<\min\{1,(n-1)/p-1\}$. Since $h_\eps\le\eps^\eta s^{-1-\eta}$, we have
\begin{equation*}
 \|\mu_m\|_{L^p(\partial B)}
 \le C_n m\eps^\eta\|s^{-1-\eta}\|_{L^p(\partial B)}\longrightarrow0.
\end{equation*}
This proves \eqref{eq:vanishing}.
\end{proof}

\appendix
\section{Proof of Proposition~\ref*{prop:slope}}\label{app:slope}
\begin{proof}
We first prove the dual estimate for Hahn--Banach separation. Let $m$ and $\sigma$ be finite nonnegative measures on $K\times\Gr$ and $K$, respectively, and $\zeta$ a signed measure on $K$ with $\|\zeta\|_{\rm TV}\le1$. Write $m(B)=m((B\cap K)\times\Gr)$. Suppose that
\begin{equation}\label{eq:dual}
 \begin{aligned}
 &\int\tr(\Pi D^2\phi(x))\dd m(x,\Pi)\\
 &\quad +\int\left(\partial_t\phi+a(x)\cdot\nabla_y\phi+
 \sum_{j=2}^4 C_j(x):D^j\phi\right)\dd\sigma(x)=\int \phi\dd\zeta
 \end{aligned}
\end{equation}
for every smooth real test function $\phi$ near $K$, with measurable coefficients satisfying
\begin{equation}\label{eq:coeff}
 |a|\le c,\qquad |C_j|\le \ell_*(\widetilde s)^{j-1}\quad(2\le j\le4).
\end{equation}
Testing with $t$ and $|x|^2$ gives $\|\sigma\|\le1$ and $\|m\|\le C_n$ for $c\le1/10$ and $c_{\ell}$ sufficiently small. Set
\begin{equation*}
 \mathcal A(y,r)=\frac{\sigma(B_r(y))}{r}+\frac{m(B_r(y))}{r^2},\qquad
 \mathcal A_{h_0}(y,\widetilde s)=\sup_{r\ge\max(\widetilde s,{h_0})} \mathcal A(y,r).
\end{equation*}
For $q=(1+a_*)/a_*$, we show that $\int_K\mathcal A_{h_0}^{q-1}\dd\sigma\le C_{n,q}$ uniformly in $h_0$.

\smallskip
\proofstep{1}{Logarithmic test functions}
For $z=(z',z_n)$ and $h\ge h_0$, set
\begin{equation*}
 V=x-Y(z')+he_n,\quad d=|V|^2+h^2,\quad L_{z,h}=\tfrac12\log d,\quad
 d_{\Pi}(x,z)=|(I-\Pi)(x-Y(z'))|.
\end{equation*}
Since $d\asymp(|y-z'|+\widetilde s+h)^2$ and $\tr \Pi=2$, Taylor's formula gives
\begin{align}
 \tr(\Pi D^2L_{z,h})&=\frac{2(|(I-\Pi)V|^2+h^2)}{d^2}
 \gtrsim\frac{d_{\Pi}(x,z)^2+h^2}{(|x-Y(z')|^2+h^2)^2},\label{eq:defect}\\
 (a,1)\cdot\nabla L_{z,h}
 &=\frac{\widetilde s+h+(a+\nabla\psi(y))\cdot(y-z')}{d}+O(\theta).\label{eq:face}
\end{align}
For $2\le j\le4$, we have $|D^j L_{z,h}|\lesssim d^{-j/2}$ and $\ell_*(\widetilde s)\le c_{\ell}(\widetilde s+h)$. For sufficiently small $c_{\ell}$, we obtain
\begin{equation}\label{eq:abs}
 \sum_{j=2}^4|C_j:D^jL_{z,h}|\le \frac{\widetilde s+h}{2d}.
\end{equation}
Set $\delta=c+\theta$, so that $|a+\nabla\psi|\le\delta$. For a measurable function $h\ge h_0$, let
\begin{align*}
 \T_h\gamma(x)&=\int\frac{y-z'}{|x-Y(z')+h(z)e_n|^2+h(z)^2}\dd\gamma(z),\\
 \D_h(\gamma;U)&=\iint_{x\in U}\tr(\Pi D^2L_{z,h(z)}(x))\dd m(x,\Pi)\dd\gamma(z).
\end{align*}

\smallskip
\proofstep{2}{Covering the high-density set}
For a density threshold $\ell>0$, we define
\begin{align*}
 E_\ell&=\{x=(y,t)\in K:\mathcal A_{h_0}(y,\widetilde s)>\ell\},\\
 r_\ell(y)&=\sup\{r\ge h_0:\mathcal A(y,r)>\ell\},\qquad
 d_\ell(y)=\sup_w\big(r_\ell(w)-|w-y|\big)_+ .
\end{align*}
We use the convention $\sup\varnothing=0$. We may approximate the radii from above by rational numbers, and $d_\ell$ is $1$-Lipschitz.

Fix $\ell\ge\ell_0$ and $H=K_0\ell$, where $K_0,\ell_0$ are large.
For each $y_0$ in the horizontal projection of $E_H$, let $R=d_\ell(y_0)/100$ and set $B_j=B_{jR}(y_0)$ for $j>0$ in Steps~2--5.
We select disjoint horizontal balls of radii $R/40$ whose fivefold dilates cover this projection.
The balls $B_8$ have bounded overlap because $92R\le d_\ell(y)\le108R$ whenever $|y-y_0|\le8R$.
Since $\mathcal A(y,\sqrt{K_0}r)\ge\mathcal A(y,r)/K_0$, we have $r_H\le d_\ell/\sqrt{K_0}$. Hence, for $|y-y_0|\le8R$, we have
\begin{equation}\label{eq:depths}
 r_H(y)\le R/100,\quad h_0\le r_H(y_0),\quad
 M:=\sigma(B_8)\lesssim\ell R,\quad m(B_8)\lesssim\ell R^2 .
\end{equation}
The mass bounds follow by taking the radius $200R$, and the bounds on the total masses give $R\le1$.
We can choose $w$ and $r>90R$ such that $|w-y|<r$ and $\mathcal A(w,r)>\ell$.
Then $B_r(w)\subset B_{3r}(y)$ and $\mathcal A(y,3r)>\ell/9$. Thus
\begin{equation*}
 E_H\subset\bigcup_{y_0}B_{1/4},\qquad B_8\cap K\subset E_{\ell/9},
\end{equation*}
where the first inclusion follows from the bound $\widetilde s\le r_H(y)$ on $E_H$.

Fix a selected ball and set $\sigma_H=\sigma|_{E_H\cap B_{1/4}}$.
Let $0\le\xi\le1$ be a cutoff supported in $B_3$ and equal to one on $B_2$, with $\operatorname{Lip}\xi\lesssim R^{-1}$. Set
\begin{align*}
 \beta_1&=\xi\sigma,\quad \gamma_1=\xi^3\sigma,\quad
 h_1(z)=\max\{h_0,\widetilde s_z,d_{20H}(z')\},\\
 \beta_2&=\gamma_2=\sigma_H,\qquad h_2(z)=r_H(z').
\end{align*}
If we shift the center of a ball of density $>20H$ horizontally by less than its radius and triple the radius, the resulting ball has density $>H$. Hence $r_{20H}\le d_{20H}\le r_H$. By \eqref{eq:depths}, for $\beta_i$-almost every $z$, we have
\begin{equation}\label{eq:depth}
 \max\{\widetilde s_z,h_0\}\le h_i(z)\le4R,\qquad
 \mathcal A(z',t)\le20H\quad(t\ge h_i(z)).
\end{equation}
For the endpoint bound, we use open balls and let $t$ decrease to $h_i(z)$.
Since $d_{20H}$ is $1$-Lipschitz, for $\dd\beta_1(x)\dd\beta_i(z)$-almost every pair we have
\begin{equation}\label{eq:cross}
 h_1(x)\le |y-z'|+\widetilde s+h_i(z).
\end{equation}
Set $D_1=\D_{h_1}(\gamma_1;B_4)$ and $D_2=\D_{h_2}(\gamma_2;B_1)$.

\smallskip
\proofstep{3}{A local $L^2$ estimate for the Riesz transform}
Let $0\le\varrho\in C_c^\infty(\R^n)$ have support in $B_{1/100}(0)$ and integral one. Set
\begin{equation*}
 \varrho_r(w)=r^{-n}\varrho(w/r),\qquad
 \dd\omega_i(w)=\left(\int\varrho_{h_i(z)}(w-Y(z'))\dd\beta_i(z)\right)\dd w .
\end{equation*}
For $\omega=\omega_1+\omega_2$ or $\omega_1$, \eqref{eq:depth} bounds the contribution to $\omega(B_t(w))$ from $h_i\le t$ by $CHt$. For $r=2^kt$, $k\ge0$, the set of $z$ with $r\le h_i(z)<2r$ and $|Y(z')-w|\le 2r$ has $\beta_i$-measure $O(Hr)$. Each corresponding mollifier has integral $O((t/r)^n)$ over $B_t(w)$. Summing over these scales gives $\omega(B_t(w))\lesssim Ht$.
Applying Girela-Sarri\'on's estimate for measures of linear growth~\cite{GS} to $\omega/(CH)$ and each component of the odd kernel, we obtain
\begin{equation}\label{eq:GS}
 \int |\Rz\omega|^2\dd\omega\le C_n\big(H^2\|\omega\|+\J(\omega)\big),
 \quad \Rz\omega(w)=\int\frac{w-z}{|w-z|^2}\dd\omega(z),
\end{equation}
where
\begin{equation*}
 \J(\omega)=\iint_0^\infty
 \frac{\omega(B_r(w))}{r}\inf_{\mathcal L}
 \int_{B_r(w)}\frac{\dist(z,\mathcal L)^2}{r^3}\dd\omega(z)
 \frac{\dd r}{r}\dd\omega(w).
\end{equation*}
Here $\mathcal L$ ranges over affine lines, and $\J$ is homogeneous of degree three in $\omega$. A cover with bounded overlap at each dyadic scale gives
\begin{equation*}
 \J(\omega)\lesssim\sum_{t,B}\left(\frac{\omega(B)}t\right)^2
 \inf_{\mathcal L}\int_B\frac{\dist(z,\mathcal L)^2}{t^2}\dd\omega(z).
\end{equation*}
Scales $t>R/100$ contribute $O(M^3/R^2)=O(H^2M)$.
Let $\omega_{>t}$ denote the part with $h_i>t$. We choose a minimizing line through the barycenter of the remaining mass, or a line through the center of the ball if this mass vanishes.
The terms involving $\omega_{>t}$ contribute at most $CH\omega(B)\omega_{>t}(B)/t$ per ball. Their sum is $O(H^2M)$ since, for $r=h_i(z)>t$,
\begin{equation*}
 \int\frac{\omega(B_{2t}(w))}{t}\varrho_r(w-Y(z'))\dd w
 \lesssim (t/r)^n\frac{\omega(B_{3r}(Y(z')))}{t}
 \lesssim H(t/r)^{n-1}.
\end{equation*}
For $h_i\le t$, replacing the mollified points by $Y(z')$ introduces a total error of $O(H^2M)$ since $\sum_{t\ge h_i}(h_i/t)^2\lesssim1$.
We recenter the balls on $\Gamma_\psi$ and enlarge them by a fixed factor. Then $\operatorname{osc}_{2B}\xi\lesssim t/R$, and $\xi=1$ on $2B$ whenever $\sigma_H(2B)>0$. On $2B$ we have $(\sup_{2B}\xi)^2\xi\lesssim\xi^3+(t/R)^2\xi$. The total error is $O(H^2M)$, so it remains to bound
\begin{equation}\label{eq:beta}
 \sum_{t\le R/100,B}\left(\frac{\sigma(2B)}t\right)^2
 \inf_{\mathcal L}\int_{2B}\frac{\dist(Y(z'),\mathcal L)^2}{t^2}\dd\gamma_B(z),\qquad
 \gamma_B=\mathbf1_{h_1\le t}\xi^3\sigma+\mathbf1_{h_2\le t}\sigma_H .
\end{equation}

For a ball $B$ centered at $b\in\Gamma_\psi$, let $H_b(x)=(b-x)\cdot\nu(b)$ and $w=|\Pi\nu(b)|+\widetilde s/t$.
Let $0\le\chi\le1$ be a cutoff equal to one on $2B$ and supported in $4B$, with $|D^j\chi|\lesssim t^{-j}$.
On $4B$, we have
\begin{equation*}
 H_b=-(\nu(b)\cdot e_n)\widetilde s+O(\theta t^2),\quad
 |\tr(\Pi D^2(H_b\chi))|\lesssim (w+\theta t)/t,\quad
 -(a,1)\cdot\nu(b)\gtrsim1 .
\end{equation*}
For each ball that contributes to the sum, \eqref{eq:depth} gives $m(4B)\lesssim Ht^2$ and $\sigma(4B)\lesssim Ht$.
Testing \eqref{eq:dual} with $H_b\chi$ and applying the Cauchy--Schwarz inequality, we obtain
\begin{equation*}
 \sigma(2B)^2\lesssim H\int_{4B}(w+\theta t)^2\dd m+t^2|\zeta|(4B)^2+
 Ht\int_{4B}\left(\frac{\widetilde s+\ell_*(\widetilde s)}{t}+\theta t\right)\dd\sigma .
\end{equation*}
In \eqref{eq:beta}, the last two terms contribute $O(HR|\zeta|(B_8)^2+H^2M)$ by bounded overlap, the bound $\gamma_B(2B)\lesssim Ht$, and the estimate
\begin{equation*}
 \sum_{\max\{h_0,\widetilde s\}\lesssim t\le R/100}
 \left(\frac{\widetilde s+\ell_*(\widetilde s)}{t}+\theta t\right)\lesssim1 .
\end{equation*}

For every $(x,\Pi)$ over $4B$, there is a line $\mathcal L_{x,\Pi}$ in the tangent plane at $b$ such that
\begin{equation}\label{eq:plane}
 w(x,\Pi)\dist(Y(z'),\mathcal L_{x,\Pi})\le C\big(d_{\Pi}(x,z)+\theta t^2\big)
 \qquad(z\in2B).
\end{equation}
To construct this line, we set $v=|\Pi\nu(b)|$. Projection onto the tangent plane moves $Y(z')$ by $O(\theta t^2)$.
If $v>0$ and $|H_b(x)|\le12tv$, we take the intersection of the tangent plane with $x+\Pi\R^n$. This line meets a fixed enlargement of $B$, and $w\lesssim v+\theta t$. Within the tangent plane, the distance to this line is at most the distance to $x+\Pi\R^n$ divided by $v$.
If $|H_b(x)|>12tv$, every point in the tangent plane within $3t$ of $b$ is at a distance $\gtrsim |H_b(x)|$ from $x+\Pi\R^n$. A line through $b$ suffices here and when $v=H_b(x)=0$.

By \eqref{eq:plane}, the contribution of the term involving $m$ to \eqref{eq:beta} is at most
\begin{equation*}
 CH\theta^2\sum_{t,B}m(4B)\gamma_B(2B)
 +CH\sum_{t,B}t^{-4}\iint_{4B\times2B}d_{\Pi}(x,z)^2\dd m\,\dd\gamma_B .
\end{equation*}
The first sum, including its prefactor, is $O(H^2M)$. In the second, each pair occurs only for $t\gtrsim |x-Y(z')|+h_i(z)$. Summing $t^{-4}$ first and using \eqref{eq:defect}, we obtain $CH(D_1+D_2)$ since $4B\subset B_4$ for the $\gamma_1$ term and $4B\subset B_1$ for the $\gamma_2$ term. By \eqref{eq:GS}, we obtain
\begin{equation}\label{eq:jones}
 \int|\Rz\omega|^2\dd\omega\lesssim H^2M+HR|\zeta|(B_8)^2+H(D_1+D_2).
\end{equation}
For $\omega_1$ alone, the term $HD_2$ is absent.

\smallskip
\proofstep{4}{Local $L^1(\sigma)$ estimates for $\T_{h_i}\gamma_i$}
Replacing $\T_{h_1}(\xi^3\sigma)$ by $\xi^2\T_{h_1}(\xi\sigma)$ introduces an error of $O(M^2/R)$ in $L^1(B_6,\dd\sigma)$, since
$|\xi^2(x)-\xi^2(z)|\lesssim |x-z|/R$ and $|x-z|\lesssim |y-z'|+\widetilde s+h_1(z)$.
We also have $\xi=1$ on $B_2$. Hence
\begin{equation*}
 \int_{B_6}|\T_{h_1}\gamma_1|\dd\sigma
 \le\int|\T_{h_1}\beta_1|\dd\beta_1+CHM,\qquad
 \int_{B_2}|\T_{h_2}\gamma_2|\dd\sigma\le\int|\T_{h_2}\beta_2|\dd\beta_1 .
\end{equation*}
Set $u=h_1(x)$, $v=h_i(z)$, and $d_0=|y-z'|$. Let $\overline K_{u,v}$ denote the horizontal component of the Riesz kernel averaged at $Y(y),Y(z')$ against $\varrho_u,\varrho_v$, respectively. Then
\begin{equation*}
 \left|\frac{y-z'}{|x-Y(z')+ve_n|^2+v^2}-\overline K_{u,v}\right|
 \lesssim\frac{u+v}{(d_0+u+v)^2}.
\end{equation*}
For $d_0>2(u+v)$, the estimate follows from the mean value theorem and $\widetilde s\le u$. Otherwise, both kernels are $O((u+v)^{-1})$ by \eqref{eq:cross} and local integrability after smoothing.
By \eqref{eq:depth}, $\beta_i\{z:d_0+v\le r\}\lesssim Hr$. Thus
\begin{equation*}
 \int\frac{u}{(d_0+u+v)^2}\dd\beta_i(z)
 \lesssim\sum_{k\ge0}\frac{uH\,2^ku}{(2^ku)^2}\lesssim H .
\end{equation*}
Interchanging the roles of $x,z$ gives the same bound with numerator $v$. With $\omega=\omega_1+\omega_2$, we obtain
\begin{align*}
 \int|\T_{h_i}\beta_i|\dd\beta_1
 &\le CHM+\int|\Rz\omega_i|\dd\omega_1,\\
 \int|\Rz\omega_2|^2\dd\omega_1
 &\le2\int|\Rz\omega|^2\dd\omega+2\int|\Rz\omega_1|^2\dd\omega_1 .
\end{align*}
The Cauchy--Schwarz inequality and \eqref{eq:jones} give
\begin{align}
 \int_{B_6}|\T_{h_1}\gamma_1|\dd\sigma
 &\lesssim HM+\sqrt{MH(R|\zeta|(B_8)^2+D_1)},\label{eq:firstdrift}\\
 \int_{B_2}|\T_{h_2}\gamma_2|\dd\sigma
 &\lesssim HM+\sqrt{MH(R|\zeta|(B_8)^2+D_1+D_2)}.\label{eq:seconddrift}
\end{align}

\smallskip
\proofstep{5}{A local level-set estimate}
We test \eqref{eq:dual} with $\chi_i V_i$, where
\begin{equation*}
 V_i(x)=\int(L_{z,h_i(z)}(x)-\log R)\dd\gamma_i(z),\qquad
 \mathbf1_{B_4}\le\chi_1\le\mathbf1_{B_6},\quad
 \mathbf1_{B_1}\le\chi_2\le\mathbf1_{B_2}.
\end{equation*}
We choose smooth cutoffs satisfying $|D^j\chi_i|\lesssim R^{-j}$. The poles lie at a distance $\gtrsim R$ from the transition regions, so \eqref{eq:depths} bounds the cutoff errors by $C\ell\|\gamma_i\|$. By \eqref{eq:depth}, $\gamma_i\{z:|x-Y(z')|+h_i(z)<r\}\lesssim Hr$. Thus
\begin{equation*}
 \|\chi_i V_i\|_\infty
 \lesssim(1+\ell)\|\gamma_i\|+\int_0^{Re^{-\ell}}Hr\,\frac{\dd r}{r}
 \lesssim(1+\ell)\|\gamma_i\|+HR e^{-\ell}.
\end{equation*}
For $\sigma_H$-almost every $z$, we have $B_{2h_2(z)}(z')\subset B_1$ and $\mathcal A(z',2h_2(z))\ge H/4$ by the definition of $r_H$.
On this ball, \eqref{eq:defect} and the positive term in \eqref{eq:face} give lower bounds of order $h_2^{-2}$ and $h_2^{-1}$, respectively.
Retaining half the Hessian term for $D_2$ and using \eqref{eq:abs} and \eqref{eq:firstdrift}--\eqref{eq:seconddrift}, we obtain
\begin{align*}
 D_1&\lesssim\ell M+HR e^{-\ell}|\zeta|(B_8)+\delta\big(HM+\sqrt{MH(R|\zeta|(B_8)^2+D_1)}\big),\\
 D_2+H\|\sigma_H\|&\lesssim\ell\|\sigma_H\|+HR e^{-\ell}|\zeta|(B_8)
 +\delta\big(HM+\sqrt{MH(R|\zeta|(B_8)^2+D_1+D_2)}\big).
\end{align*}
Young's inequality gives $D_1\lesssim HM+HR e^{-\ell}|\zeta|(B_8)+\delta R|\zeta|(B_8)^2$.
Substituting this bound into the second inequality, using $|\zeta|(B_8)\le1$, and taking $K_0$ large, we obtain
\begin{equation}\label{eq:good}
 \|\sigma_H\|\le C\delta\sigma(B_8)+C(e^{-\ell}+\delta/H)R|\zeta|(B_8).
\end{equation}

\smallskip
\proofstep{6}{An integral bound for $\mathcal A_{h_0}^{q-1}$}
Set $u=q+1$. Then $M_u=\sup_{\ell\ge1}\ell^{u-1}\sigma(E_\ell)<\infty$ for each fixed $h_0$.
For $r\ge h_0$ and $t\ge1$, we have
\begin{equation*}
 \sigma(B_r(y))\le3tr+M_u t^{1-u}.
\end{equation*}
Optimizing in $t$ for $r\le1$ and using $\|\sigma\|\le1$ for $r>1$ gives
\begin{equation}\label{eq:weak}
 \sigma(B_r(y))\le C_u(1+M_u)^{1/u}r^{1-1/u}\qquad(r\ge h_0).
\end{equation}
For $|y|\le2$, we test \eqref{eq:dual} with $L_{Y(y),r}$, where $h_0\le r\le1$.
On $B_r(y)$, the estimates \eqref{eq:defect}--\eqref{eq:abs} control $\mathcal A(y,r)$. Taking the supremum and using the total masses for $r>1$, we obtain
\begin{equation}\label{eq:global}
 \mathcal A_{h_0}(y,0)\le C+C\int\log^+\frac{2}{|x-Y(y)|+h_0}\dd|\zeta|(x)
                 +C\int\frac{\dd\sigma(z)}{|z-Y(y)|+h_0}.
\end{equation}
For $|y-y_0|<R$, Step~2 gives $\mathcal A_{h_0}(y,0)>\ell/9$.
Averaging \eqref{eq:global} over this disk gives bounds of $O(1+|\log R|)$ for the logarithmic term and $O(R^{-1})$ for the last kernel on $B_{3R}(y_0)$, since $n-1\ge2$. By \eqref{eq:weak} and dyadic summation, we obtain
\begin{equation*}
 \ell\lesssim 1+|\log R|+\sum_{k\ge0}\frac{\sigma(B_{3\cdot2^kR}(y_0))}{2^kR}
 \le C_u(1+M_u)^{1/u}R^{-1/u}.
\end{equation*}
Thus $R\le C_u(1+M_u)\ell^{-u}$. Summing \eqref{eq:good} and using bounded overlap, we obtain
\begin{equation*}
 \sigma(E_{K_0\ell})\le C\delta\sigma(E_{\ell/9})
       +C_u(e^{-\ell}+\delta/\ell)(1+M_u)\ell^{-u}.
\end{equation*}
We multiply both sides by $(K_0\ell)^{u-1}$ and take the supremum over $\ell\ge\ell_0$.
Choosing $\delta$ small and $\ell_0$ large, we obtain $M_u\le C_u+(1+M_u)/2$. Hence
\begin{equation*}
 \int_K\mathcal A_{h_0}^{q-1}\dd\sigma
 =(q-1)\int_0^\infty\ell^{q-2}\sigma(E_\ell)\dd\ell
 \le1+\frac{q-1}{u-q}M_u .
\end{equation*}

\smallskip
\proofstep{7}{Construction of $F$ by Hahn--Banach separation}
For points in $B_{r_i}(y_i)\cap K$, recentering the ball at $Y(y)$ gives
\begin{equation*}
 \mathcal A_{h_0}(y,\widetilde s)\ge\frac{\sigma(B_{r_i}(y_i))}{3r_i+h_0}.
\end{equation*} For $\sigma\ne0$, H\"older's inequality yields
\begin{equation}\label{eq:primal}
 \int f\dd\sigma
 \le\left(\int\frac{f^{1+a_*}}{\mathcal A_{h_0}}\dd\sigma\right)^{\frac{1}{1+a_*}}
     \left(\int\mathcal A_{h_0}^{q-1}\dd\sigma\right)^{\frac{1}{q}}
 \lesssim\left(\sum_i(r_i+h_0)H_i^{1+a_*}\right)^{\frac{1}{1+a_*}} .
\end{equation}
Consider the linear map with components $F$, $\tr(\Pi D^2F)$ and $\partial_t F+a\cdot\nabla_y F+\sum_{j=2}^4 C_j:D^jF$ on the compact parameter sets in \eqref{eq:coeff}. If its image misses the open set where $\|F\|_\infty<M_0$, the second component is positive and the third exceeds $f$, Hahn--Banach separation gives measures satisfying \eqref{eq:dual} and $M_0\|\zeta\|_{\rm TV}\le\int f\,\dd\sigma$. The last two components give nonnegative measures, and taking conditional means preserves \eqref{eq:coeff}. Testing \eqref{eq:dual} with $t$ and $|x|^2$ rules out $\zeta=0$. Normalizing $\|\zeta\|_{\rm TV}=1$ contradicts \eqref{eq:primal} whenever $M_0$ exceeds its upper bound. Taking $M_0$ just above this bound and adding $M_0$ to $F$ gives \eqref{eq:gradcone} and the size bound after adjusting the constant.
\end{proof}

\section{Proof of Lemma~\ref*{lem:vol-mixed}}\label{app:vol-mixed}
\begin{proof}
\textup{(i)} For fixed $y$, let $z=s^2/2$ and $\widetilde a(z)=a(y,\sqrt{2z})$. The substitution $w(s)=sW(z)$ transforms $\mathcal B$ into $\mathcal I W(z)=\int_z^{s_*^2/2}W(v)\,dv$. On $s\ge s_0>0$, the operators are bounded. Fubini's theorem gives $[\mathcal I,\widetilde a]=\mathcal I\widetilde a'\mathcal I$, so $\operatorname{ad}_{\mathcal I}^q\widetilde a=\mathcal I^q \widetilde a^{(q)}\mathcal I^q$. Expanding the conjugation, we obtain
\begin{equation*}
 K_a=\sum_{q\ge1}\frac{(-r^2\lambda/2)^q}{q!}K_{a,q},\qquad
 K_{a,q}=\frac{s}{((q-1)!)^2}
 \int_s^t (X_sX_t)^{q-1} \widetilde a^{(q)}(\rho^2/2)\,\rho\,d\rho ,
\end{equation*}
where $X_s=(\rho^2-s^2)/2$ and $X_t=(t^2-\rho^2)/2$.
For $\ell=0,1$, the chain rule and \eqref{eq:vol-analytic} give
$\big|\nabla_y^\ell\widetilde a^{(q)}(\rho^2/2)\big|\le BC_1^q q!\,\rho^{1-\ell-2q}$.

The cancellation
\begin{equation}\label{eq:vol-cancel}
 4X_sX_t/\rho^2=(t-s)^2-(\rho-st/\rho)^2\le d^2
\end{equation}
gives $|K_{a,q}|\le D_qs d^{2q-1}$ and $|\nabla_yK_{a,q}|\le D_qs d^{2q-2}\log(t/s)$, where $D_q=BC_1^q q!/((q-1)!)^2$.
For $q\ge2$, the endpoint terms vanish. We differentiate $X_s,X_t$, apply \eqref{eq:vol-cancel} to the remaining $q-2$ factors and use the identity
$s^2\int_s^t X_t\rho^{-2}\,d\rho=st\int_s^t X_s\rho^{-2}\,d\rho=sd^2/2$ to obtain
\begin{equation*}
 |\partial_sK_{a,q}|\lesssim qD_qt d^{2q-2},\qquad
 |\partial_tK_{a,q}|\lesssim qD_qs d^{2q-2}.
\end{equation*}
Set $\rho=s+ud$ and differentiate at fixed $u$. Then $\mathfrak D d=0$,
$\mathfrak D X_s/X_s=2/(\rho+s)$ and $\mathfrak D X_t/X_t=2/(t+\rho)$. Differentiating any factor introduces a multiplier of $O(q/s)$. For $\widetilde a^{(q)}$, this follows from the bound at order $q+1$. A tangential derivative introduces a factor of $O(1/s)$. We obtain
\begin{equation*}
 |\mathfrak D K_{a,q}|\lesssim qD_q d^{2q-1},\qquad
 |\mathfrak D\partial_t K_{a,q}|+|\nabla_y\partial_t K_{a,q}|
 \lesssim q^2D_q d^{2q-2}.
\end{equation*}
For $q=1$, we use $K_{a,1}=s(a(t)-a(s))$ and $s|a'(t)-a'(s)|\lesssim Bs\log(t/s)\le Bd$. Summing the series using $\sum_{j\ge0}(j+1)^2u^{2j}/(j!)^2\lesssim e^{Cu}$ gives the kernel bounds for either sign of $\lambda$. Since the integrals involve only $t\ge s$, we let $s_0\downarrow0$ to obtain \eqref{eq:vol-ident} on $L^2(0,s_*)$.

\textup{(ii)} With $I_0w(s)=\int_s^{s_*}w(t)\,dt$, we have $\mathcal B=sI_0$, $\partial_s I_0=I_0\partial_s=-I$ on functions vanishing near $s_*$, and $I_0s=sI_0+I_0^2$. Thus $[\mathcal B,\partial_s]=-I_0$, $[\mathcal B,I_0]=-I_0^3$, and induction gives
$\operatorname{ad}_{\mathcal B}^q\partial_s=(-1)^q(2q-3)!!I_0^{2q-1}$, with $(-1)!!=1$.
Since $I_0^{2q-1}$ has kernel $d^{2q-2}/(2q-2)!$, summing the series gives
\begin{equation*}
 U_T(d)=\frac{r^2\lambda}{2}\sum_{j\ge0}\frac{(r^2\lambda d^2/4)^j}{j!(j+1)!},
 \qquad |U_T(d)|\le C\kappa^2 e^{C\kappa d}.
\end{equation*}
The identity for $T\partial_s T^{-1}$ extends from smooth functions by boundedness of $\mathcal B$ on $H^2$ and $L^2$.
In $(a+\mathcal K_a)(\partial_s+\mathcal U_T)$, we integrate $\mathcal K_a\partial_s$ by parts using $K_a(s,s)=0$. This gives \eqref{eq:vol-mixed} with
\begin{equation*}
 M_a(s,t)=a(s)U_T(d)-\partial_tK_a(s,t)+\int_s^t K_a(s,\rho)U_T(t-\rho)\,d\rho .
\end{equation*}
By \eqref{eq:vol-kern}, the integral is bounded by $CB\kappa^4sd^2e^{C\kappa d}$ and its tangential derivative by $CB\kappa^4d^2e^{C\kappa d}$. For $\mathfrak D$, translating $\rho$ with the endpoints and using \eqref{eq:vol-joint} gives the latter bound. Absorbing $(\kappa d)^2$ into the exponential yields \eqref{eq:vol-mixed-bounds}.

\textup{(iii)} For $b$ as in the statement, the argument in \textup{(i)} gives $|\partial_z^q b(\sqrt{2z})|\le BC_1^q q!\rho^{-2q}$ at $z=\rho^2/2$. The extra factor $\rho^{-1}$ replaces the integral of $1$ over $[s,t]$ by $\log(t/s)$. We apply \eqref{eq:vol-cancel} to the remaining factors and sum the same factorial series to obtain \eqref{eq:weak-coefficient}.
\end{proof}

\raggedbottom

\end{document}